\documentclass[reqno,12pt]{amsart}
\usepackage[T1]{fontenc}
\usepackage{lmodern,amsmath,amssymb,amsthm,mathrsfs}
\usepackage[expansion=false]{microtype}
\usepackage{indentfirst}
\usepackage[letterpaper,left=.75in,right=.75in,textheight=8.35in,
            headsep=20pt,footskip=36pt,marginparwidth=0pt,marginparsep=0pt]{geometry}
\usepackage[colorlinks=true,linkcolor=blue,citecolor=red,urlcolor=black]{hyperref}
\usepackage{color}
\allowdisplaybreaks

\numberwithin{equation}{section}
\newtheorem{theorem}{Theorem}[section]
\newtheorem{proposition}[theorem]{Proposition}
\newtheorem{lemma}[theorem]{Lemma}
\newtheorem{corollary}[theorem]{Corollary}
\theoremstyle{definition}
\newtheorem{definition}{Definition}[section]
\theoremstyle{remark}
\newtheorem{remark}{Remark}[section]
\newcommand{\R}{\mathbb R}

\newcommand{\dd}{\,\mathrm d}

\title[Chemotaxis with signal consumption]{Global classical solutions for chemotaxis with signal consumption in bounded domains of arbitrary dimension}

\author[F. Shi, W. Wang and G. Yang]{
Fengqiang~Shi$^{1}$ \and
Wendong~Wang$^{1,*}$ \and
Guoxu~Yang$^{1}$
}

\thanks{$^{1}$School of Mathematical Sciences, Dalian University of Technology, 
Dalian 116024, China.}

\thanks{$^{*}$Author to whom correspondence should be addressed.}

\thanks{E-mail addresses:
\href{mailto:2192593228@mail.dlut.edu.cn}{2192593228@mail.dlut.edu.cn} (Fengqiang~Shi),
\href{mailto:wendong@dlut.edu.cn}{wendong@dlut.edu.cn} (Wendong~Wang), 
\href{mailto:guoxu_dlut@outlook.com}{guoxu\_dlut@outlook.com} (Guoxu~Yang)}

\date{\today}

\begin{document}
\begin{abstract}
In this paper we obtain global existence and uniqueness of classical solutions to the chemotaxis--consumption system with homogeneous Neumann boundary conditions in smooth bounded domains of $\mathbb R^d$, for every $d\ge1$ and arbitrary nonnegative compatible smooth large initial data.
This removes the smallness conditions of Tao (2011) and improves the theory of global weak solvability—as established by Winkler (2012, 2016) and Lankeit--Winkler (2025)—to one of global strong solutions. The proof builds on the approach of the authors in $\mathbb{R}^3$ with Stokes coupling, which combines terminal-time analysis, smallness of a scale-invariant density Morrey quantity, and a local $\varepsilon$-regularity criterion. Extending this approach to general bounded domains presents three main difficulties: the first is to control the logarithmic entropy flux in arbitrary dimension, which we achieve by combining the mixed density--signal dissipation with the fourth-power gradient dissipation; the second is to control nonconvex boundary terms
uniformly under spatial rescaling and density normalization, using localized curvature and trace estimates; the third is to establish strong convergence of the rescaled signal and exclude density concentration at boundary points. The Neumann heat-kernel representation yields strong convergence of the rescaled signal at every terminal point. A localized entropy estimate uniform under density normalization excludes concentration at positive terminal-signal points, while a localized weighted estimate improves density integrability at zero terminal-signal points.

\end{abstract}
\maketitle
\tableofcontents

\section{Introduction}

In 2004, Dombrowski et al.~\cite{DCCGK2004} observed self-concentration
and coherent flows in suspensions of swimming bacteria. Tuval et
al.~\cite{Tuval} subsequently introduced a continuum model coupling
bacterial density, oxygen consumption, and an incompressible fluid.
On $Q_T=(0,T)\times\Omega$, with $\Omega\subset\R^d$, a standard form is
\begin{eqnarray}\label{eq:GKS}
 \left\{
    \begin{array}{llll}
    \displaystyle \partial_t n+u\cdot \nabla n-\Delta n=-\nabla\cdot(\chi(c)n\nabla c),\\
    \displaystyle \partial_t c+ u\cdot \nabla c-  \Delta c=-\kappa(c)n, \\
    \displaystyle \partial_t u+ u\cdot \nabla u-\Delta u+\nabla P =-n\nabla \phi,~~\nabla\cdot u=0,
    \end{array}
 \right.
\end{eqnarray}
where $c(t,x):Q_T\rightarrow{\mathbb R}^{+}$, $n(t,x):Q_T\rightarrow\mathbb{R}^{+}$, $u(t,x):Q_T\rightarrow\mathbb{R}^{d}$ and $P(t,x):Q_T\rightarrow\mathbb{R}$ denote the oxygen concentration, cell concentration, the fluid velocity and the associated pressure, respectively. Moreover, the
gravitational potential $\phi$, the chemotactic sensitivity $\chi(c)\geq 0$ and the per-capita oxygen
consumption rate $\kappa(c)\geq 0$ are  given functions.  We briefly recall the existence and regularity results relevant to the present problem.

Lorz~\cite{L2010} proved local weak solvability for the coupled
chemotaxis--Stokes problem in bounded domains of dimensions two and three.
Liu--Lorz~\cite{LL2011} obtained global weak solutions in two dimensions
for large data under structural assumptions on the sensitivity and
consumption functions. Duan--Lorz--Markowich~\cite{DLM2010}
constructed global classical solutions near constant equilibria.
Chae--Kang--Lee~\cite{CKL2013} established local well-posedness and
continuation criteria under their hypotheses on $\chi$ and $\kappa$.
For $\kappa(c)=c$ and $\chi(c)=1$, global classical solvability in two
dimensions was established by Winkler~\cite[Theorem~1.1(i)]{Winkler2012}
in convex bounded domains. For the Cauchy problem in $\mathbb R^2$,
Zhang--Zheng~\cite{ZZ2014} proved global existence and uniqueness
in their class of weak solutions. In three dimensions,
Winkler~\cite[Theorem~1.1(ii)]{Winkler2012} constructed global weak
solutions for the chemotaxis--Stokes system. Related weak-solvability
results for chemotaxis--Navier--Stokes systems were obtained in
\cite{Winkler2016,HZ2017,KLW2022}. For further two-dimensional results,
see \cite{WWX2018}.
Chen--Li--Wang~\cite{CLW} studied partial regularity at the first
blow-up time and proved that the possible singular set has vanishing
$5/3$-dimensional Hausdorff measure. Chen--Li--Wang--Wang
constructed global suitable weak solutions in \cite{CLWW2023} and
obtained further estimates on the singular set in \cite{CLWW2023-2}.

Large-data classical regularity in three dimensions has remained a
central question even for Stokes coupling; see
\cite[Introduction]{Winkler2012}, \cite[Introduction]{JWZ}, and
\cite[Section~2]{LWsurvey}. For the Cauchy problem in $\mathbb R^3$,
Shi--Wang--Yang~\cite{SWY} established global classical regularity
under their hypotheses by combining terminal-time analysis, decay of
a scale-invariant density quantity, and local $\varepsilon$-regularity.
Here we consider the two-equation system without fluid coupling in
bounded domains of arbitrary dimension and prove global classical
solvability with bounds on every finite time interval.



Fix $d\ge1$ and let $\Omega\subset\R^d$ be a bounded connected domain with
smooth boundary and outward unit normal $\nu$. The cell density $n=n(t,x)$
and the concentration $c=c(t,x)$ of the consumed signal satisfy
\begin{equation}\label{eq:system}
\begin{cases}
 \partial_t n=\Delta n-\nabla\cdot(n\nabla c)&\text{in }(0,\infty)\times\Omega,\\
 \partial_t c=\Delta c-nc&\text{in }(0,\infty)\times\Omega,\\
 \partial_\nu n=\partial_\nu c=0&\text{on }(0,\infty)\times\partial\Omega,\\
 (n,c)=(n_0,c_0)&\text{on }\{0\}\times\Omega,
\end{cases}
\end{equation}
where the cells move up the signal gradient and consume the signal at rate $nc$.
The boundary conditions give $(\nabla n-n\nabla c)\cdot\nu=0$. Consequently,
for a nonnegative classical solution,
\[
 \int_\Omega n(t,x)\dd x=\int_\Omega n_0(x)\dd x,\qquad
 0\le c(t,x)\le\|c_0\|_{L^\infty(\Omega)} .
\]
The second bound follows from the sign of $-nc$. 
System \eqref{eq:system} belongs to the family of chemotaxis models
originating in the work of Patlak~\cite{Patlak1953} and Keller--Segel~\cite{KellerSegel1970}. In contrast to signal-production models,
the signal here is consumed by the cells.
For the consumption system, Tao~\cite{Tao} proved global existence
and uniform boundedness when the initial signal is sufficiently small,
in particular when $\|c_0\|_\infty\le 1/[6(d+1)]$ for $d\ge2$.
For large data in three-dimensional convex domains,
Tao--Winkler~\cite{TW} constructed global weak solutions and proved
eventual smoothness.
The convexity assumption in the two-dimensional chemotaxis--fluid
result of \cite[Theorem~1.1(i)]{Winkler2012} was removed by
Jiang--Wu--Zheng~\cite[Theorem~1.1(i)]{JWZ}.
For the three-dimensional chemotaxis--Stokes Cauchy problem,
Chae--Kang--Lee~\cite{ChaeKangLee2014} obtained classical solutions
under smallness of the initial signal and their regularity hypotheses. Jiang--Wu--Zheng obtain certain blow-up criteria for the local classical solutions in \cite{JiangWuZheng2018}.
Lankeit--Winkler~\cite{LWsurvey} survey these and related results.
Their later work~\cite[Theorem~1.2]{LW2025} establishes global weak
solvability and eventual smoothness in smooth bounded domains of
arbitrary dimension, including nonconvex domains. This does not
exclude loss of classical regularity before the eventual smoothing time.
A quadratic logistic source adds dissipation directly to the density
equation. For a related consumption model, Lankeit--Wang~\cite[Theorems~1.1 and~1.3]{LankeitWang2017} obtained bounded
classical solutions under a sufficient parameter condition and global
weak solutions for arbitrary positive damping. In \eqref{eq:system},
the mixed dissipation instead comes from combining the density
entropy with the signal gradient energy.

These results lead to the following question:
\emph{Does \eqref{eq:system} admit a global classical solution for
arbitrary compatible smooth data in every spatial dimension?}
We prove that it does, without assuming convexity of the domain or
smallness of the initial signal.


\subsection{Main results}
Let $\Delta_N$ be the Neumann Laplacian on $\Omega$ and
$G_\Omega(t,x,y)$ the integral kernel of $e^{t\Delta_N}$. For a continuous vector field $g$ on $\overline\Omega$, use the convention
\begin{equation}\label{eq:kernel-divergence}
 [e^{t\Delta_N}\nabla\cdot g](x)
 =-\int_\Omega \nabla_yG_\Omega(t,x,y)\cdot g(y)\dd y,\qquad t>0 .
\end{equation}
If $g$ is smooth and $g\cdot\nu=0$ on $\partial\Omega$,
\eqref{eq:kernel-divergence} follows by integration by parts.

\begin{definition}\label{def:mild}
Let $T>0$. A pair $(n,c)$ is a mild solution of \eqref{eq:system} on
$[0,T]$ with initial data $(n_0,c_0)$ if
\[
 n\in C([0,T];C(\overline\Omega)),\qquad
 c\in C([0,T];C^1(\overline\Omega)),
\]
$\partial_\nu c(t)=0$ on $\partial\Omega$ for $0<t\le T$, and, for
each $0\le t\le T$,
\begin{equation}\label{eq:mild}
 \begin{split}
 n(t)&=e^{t\Delta_N}n_0-\int_0^t e^{(t-s)\Delta_N}\nabla\cdot(n\nabla c)(s)\dd s,\\
 c(t)&=e^{t\Delta_N}c_0-\int_0^t e^{(t-s)\Delta_N}(nc)(s)\dd s .
 \end{split}
\end{equation}
The divergence term in $\eqref{eq:mild}_1$ is understood as in
\eqref{eq:kernel-divergence}.
\end{definition}

\begin{theorem}\label{thm:main}
Let $d\ge1$, $0<\alpha<1$, and let $\Omega\subset\R^d$ be a bounded
connected $C^\infty$ domain. Assume
\begin{equation}\label{eq:data}
 n_0,c_0\in C^{2+\alpha}(\overline\Omega),\qquad
 n_0,c_0\ge0,\qquad \partial_\nu n_0=\partial_\nu c_0=0 .
\end{equation}
Then \eqref{eq:system} has a unique global nonnegative classical solution.
For every $0<T<\infty$,
\begin{equation}\label{eq:main-bound}
 \sup_{0\le t\le T}\bigl(\|n(t)\|_{L^\infty(\Omega)}
             +\|c(t)\|_{W^{1,\infty}(\Omega)}\bigr)<\infty .
\end{equation}
On every finite interval the solution is mild in the sense of
Definition~\ref{def:mild}. It is classical up to the spatial boundary
on $[\tau,T]\times\overline\Omega$ for every $0<\tau<T<\infty$ and is
smooth at positive times for smooth compatible data.
\end{theorem}

\begin{remark} As Lankeit--Winkler said in \cite{LW2025}:
{\it ``Large initial data can be treated in the three-dimensional case in the context of weak solutions (\cite{Winkler2012}, Thm. 1.1(ii)). In higher dimensions, even global weak solvability is still unknown...", the solvability of the system \eqref{eq:system} in higher dimensions is open.} Jiang--Wu--Zheng \cite{JiangWuZheng2018}
also state that "{\it However, when d = 3, to the best of our knowledge, it is still an open problem whether
the classical solution to problem (1.1)–(1.3) exists globally or blows up in finite time with
arbitrary large regular initial data.}" Here, we provide an affirmative answer for any dimension $d\geq 3$.
For compatible smooth data,
Theorem~\ref{thm:main} establishes classical solvability for all
positive times. The mixed dissipation $n|\nabla c|^2$ is already
present in the entropy structure of \cite[Lemma~3.1]{LW2025}.
We combine it with $|\nabla c|^4$ to control the logarithmic entropy
flux at every dyadic radius. In extending the normalization argument
of \cite{SWY}, both the localized entropy estimate and the terminal
signal limit must hold at $x_0\in\partial\Omega$.
The no-flux condition removes the density boundary term, while the
signal gradient energy requires control of the second fundamental
form; see \eqref{eq:fisher-flux}.
\end{remark}


The following local criterion plays an important role in proving Theorem~\ref{thm:main}.
For $z_0=(t_0,x_0)$ with $x_0\in\overline\Omega$, let
\begin{equation}\label{eq:cylinder}
 Q_r^\Omega(z_0)=(t_0-r^2,t_0)\times(B_r(x_0)\cap\Omega),\qquad
 \mathcal A_p(r;z_0)=r^{2p-d-2}\iint_{Q_r^\Omega(z_0)}n^p .
\end{equation}
Fix
\begin{equation}\label{eq:exponents}
 q_d=1+\frac2d,\qquad p=\frac{d+2}{d+1},\qquad
 p'=\frac{p}{p-1},\qquad \gamma=d+2-2p=\frac{(d+2)(d-1)}{d+1}.
\end{equation}
Thus $1<p<q_d$, $\gamma\ge0$, and $1/p=1/2+1/(2q_d)$.

\begin{theorem}\label{thm:epsilon}
Given $A\ge0$, there are $r_*,\varepsilon_*>0$ and $C<\infty$ depending
only on $d,A,\Omega$ with the following property. Let $0<R\le r_*$ and
let $(n,c)$ be a nonnegative classical solution of \eqref{eq:system}
on $(t_0-R^2,t_0)\times\overline\Omega$ with $c\le A$. For each
$z_0=(t_0,x_0)$ with $x_0\in\overline\Omega$,
\begin{equation}\label{eq:criterion}
 \mathcal A_p(R;z_0)\le\varepsilon_*
 \quad\Longrightarrow\quad
 \sup_{Q_{R/2}^\Omega(t_0,x_0)}(n+|\nabla c|^2)\le CR^{-2}.
\end{equation}
\end{theorem}

\begin{corollary}\label{cor:strong}
The solution of Theorem~\ref{thm:main} is a global strong solution. For every $0<\tau<T<\infty$, it satisfies
\[
 (n,c)\in L^\infty(\tau,T;H^2(\Omega))\cap L^2(\tau,T;H^3(\Omega)),
 \qquad (n_t,c_t)\in L^2(\tau,T;H^1(\Omega)).
\]
For $0<T<\infty$ the solution map on compatible data is continuous in the
$C(\overline\Omega)\times C^1(\overline\Omega)$ norm, uniformly for $0\le t\le T$. For smooth compatible
data the solution is smooth at positive times.
\end{corollary}

\subsection{Key ideas in the proof}
Suppose $T=T_{\max}<\infty$. Fix $x_0\in\overline\Omega$ and write
$\Omega_r=(\Omega-x_0)/r$. In the notation of \eqref{eq:cylinder} and
\eqref{eq:exponents}, our aim is to prove
\[
 \mathcal A(r;T,x_0)=r^{-\gamma}\iint_{Q_r^\Omega(T,x_0)}n^p
 \longrightarrow0\qquad\text{as }r\downarrow0 .
\]
The global entropy estimate gives $n\in L^{q_d}((0,T)\times\Omega)$
by \eqref{eq:nq}. The following three estimates yield decay of the
scaled integral at every point of $\overline\Omega$.

\smallskip\noindent\textit{\bf i. Local entropy and the Neumann boundary term.}
Combining the density entropy with $2|\nabla\sqrt{c+1}|^2$ gives
\eqref{eq:joint} for $N=n$ and $\lambda=1$. After localization,
\eqref{eq:coerce} and \eqref{eq:local-joint} give control of
\[
 |\nabla\sqrt n|^2+|\nabla^2c|^2+n|\nabla c|^2+|\nabla c|^4 .
\]
On the unit rescaled cylinder the relative entropy
$n\log(n/\kappa)-n+\kappa$ gives a small initial bound for $E(1/2)$.
Indeed, Lemma~\ref{lem:initial-small} applies whenever $q>2$ in
\eqref{eq:S}; in particular one can take $q=2p$ for every $p>1$.
For $b=1/2$ if $d\le4$ and $b=1/(d-2)$ if $d\ge5$, factor the flux as
\[
 n|\log n|\,|\nabla c|
 =(n|\nabla c|^2)^{1/2-b}(|\nabla c|^4)^{b/2}n^{1/2+b}|\log n| .
\]
When $b=1/2$ the first factor is omitted. Using the two dissipations
in this identity, Lemma~\ref{lem:annular} gives
\[
 E(2\rho)\le m_0\le1
 \quad\Longrightarrow\quad
 \rho^{-d-1}\iint_{Q_\rho^{\Omega_r}}n|\log n|\,|\nabla c|
 \le C m_0^{1+3b/8}\rho^b .
\]
The powers $\rho^b$ are summable over the dyadic radii in
\eqref{eq:flux-sum}. The curvature of the dilated boundary satisfies
$\kappa_{\Omega_r}=r\kappa_\Omega$. Applying the trace estimate on each
annulus gives \eqref{eq:curvature-sum}, so \eqref{eq:recursion} reads
\[
 E(r_j)\le C m_0^{1+b/4}+Cr\kappa_\Omega m_0\le m_0
\]
after choosing $r$ and then $m_0$ sufficiently small. Finally, the
Neumann heat decomposition separates the caloric part of $c$ from the
potential of the localized source $-nc$. The gradient estimate
\eqref{eq:remove} recovers the signal-gradient smallness from the
density hypothesis in \eqref{eq:criterion}.

\smallskip\noindent\textit{\bf ii. An entropy estimate uniform under density normalization.}
Let $(n_r,c_r)$ be the rescaling \eqref{eq:scale} at $(T,x_0)$ and put
$\lambda_r=\max\{1,\mathcal A(r;T,x_0)^{1/p}\}$, $N_r=n_r/\lambda_r$.
Then
\[
 \partial_s c_r-\Delta c_r=-\lambda_r N_r c_r,\qquad
 \iint_{Q_1^{\Omega_r}}N_r^p
 =\frac{\mathcal A(r;T,x_0)}{\max\{1,\mathcal A(r;T,x_0)\}}\le1 .
\]
The consumption coefficient $\lambda_r$ can grow as $r\downarrow0$.
Proposition~\ref{prop:normalized} uses the entropy density
\[
 N_r\log N_r-N_r+1+\frac{|\nabla c_r|^2}{2\lambda_r(c_r+1)} .
\]
The factor $\lambda_r^{-1}$ also multiplies the boundary flux in
\eqref{eq:normalized-test}. Estimate \eqref{eq:normalized-boundary}
absorbs this flux into the weighted Hessian dissipation. Equations
\eqref{eq:normalized-output} and \eqref{eq:Nr} consequently give
\[
 \|N_r\|_{L^{q_d}(Q_{1/2}^{\Omega_r})}\le C
\]
uniformly for $\lambda_r\ge1$. An unweighted bound on $\nabla^2c_r$
is unnecessary for this estimate.

\smallskip\noindent\textit{\bf iii. Terminal signal and decay of the density integral.}
The Neumann kernel representation \eqref{eq:signal-rep} defines the
finite upper semicontinuous extension $c_*$ in \eqref{eq:cstar}.
Writing $c_\sharp=c_*(T,x_0)$, we obtain from \eqref{eq:tangent}
\[
 c_r(s,y)=c(T+r^2s,x_0+ry),\qquad
 \|c_r-c_\sharp\|_{L^a(Q_1^{\Omega_r})}\to0
 \quad(1\le a<\infty).
\]
If $c_\sharp>0$, testing the signal equation with a Neumann cutoff
first gives \eqref{eq:weak-product}. Taking $a=p'$ in the preceding
limit then yields $\|N_r\|_{L^1(Q_{1/2}^{\Omega_r})}\to0$.
Interpolating with \eqref{eq:Nr} and using \eqref{eq:ratio}, we obtain
\[
 \frac{\mathcal A(r/2;T,x_0)}{\max\{1,\mathcal A(r;T,x_0)\}}
 =2^\gamma\iint_{Q_{1/2}^{\Omega_r}}N_r^p\longrightarrow0 .
\]
Iteration on dyadic radii gives $\mathcal A(r;T,x_0)\to0$.

If $c_\sharp=0$, upper semicontinuity makes $c$ small on a fixed
relative cylinder. With $\phi(c)=(\cos(kc))^{-(s-1)}$, the two tests
\eqref{eq:weight-density} and \eqref{eq:weight-signal} give the weighted
estimate \eqref{eq:weighted-absorbed}. By \eqref{eq:gain},
\[
 n\in L^s(Q_R^\Omega(T,x_0))
 \quad\Longrightarrow\quad
 n\in L^{sq_d}(Q_{R'}^\Omega(T,x_0)),\qquad 0<R'<R ,
\]
when $k^2>s/4$ and $0\le c\le\pi/(4k)$ on the larger cylinder.
Starting with $s=q_d$, choose finitely many exponents $q_d^{j+1}$ to
reach $Q>(d+2)/2$. Proposition~\ref{prop:zero} chooses $k$ for the
largest exponent before fixing the cylinder. H\"older's inequality then gives
\[
 \mathcal A(r;T,x_0)\le C r^{p(2-(d+2)/Q)}\longrightarrow0 .
\]
Thus \eqref{eq:criterion} applies at a sufficiently small radius about
each $x_0\in\overline\Omega$. A finite covering gives a common time
interval ending at $T$ on which $n$ and $\nabla c$ are bounded, in
contradiction with the continuation criterion \eqref{eq:continuation}.

The rest of the paper is organized as follows.
Section~\ref{sec:entropy} presents the Neumann estimates and entropy
inequality. Section~\ref{sec:criterion} proves the local regularity
criterion. Section~\ref{sec:terminal} treats the terminal signal and
density normalization, and Section~\ref{sec:exclusion} excludes
density concentration. Section~\ref{sec:global} completes the global
continuation argument. Appendix~\ref{app:local} gives the local
solvability proof, and Appendix~\ref{app:neumann} contains the proofs
of Lemmas~\ref{lem:geometry}--\ref{lem:neumann-parabolic}.

\section{Neumann estimates and the entropy inequality}\label{sec:entropy}
In this section we collect the Neumann estimates needed uniformly on dilated domains
and derive the joint density--signal entropy inequality.
The main point is to control the boundary contribution without
convexity and to retain constants independent of the density
normalization. The proofs of Lemmas~\ref{lem:geometry}--\ref{lem:neumann-parabolic}
are in Appendix~\ref{app:neumann}.

\subsection{Estimates on dilated domains}

Let $\Omega\subset\mathbb R^d$ be a smooth bounded domain. For
$x_*\in\overline\Omega$ and $r>0$, let $\Omega_r={(\Omega-x_*)}/{r}$. For $s\in\mathbb R$, $y\in\overline{\Omega_r}$, and $\rho>0$, write
\[
 B_\rho^{\Omega_r}(y)=B_\rho(y)\cap\Omega_r,\qquad
 Q_\rho^{\Omega_r}(s,y)
 =(s-\rho^2,s)\times B_\rho^{\Omega_r}(y).
\]
Omit the center of a ball when $y=0$ and that of a cylinder when
$(s,y)=(0,0)$. Let $\nu^\Omega$ denote the outward unit normal to $\partial\Omega$.
For $x\in\partial\Omega$ and $X,Y\in T_x\partial\Omega$, define
\[
 \mathrm{II}^\Omega_x(X,Y)
 =\langle\nabla_X\nu^\Omega(x),Y\rangle,
 \qquad
 T_x\partial\Omega
 =\{X\in\mathbb R^d:X\cdot\nu^\Omega(x)=0\}.
\]
Here $\nabla_X\nu^\Omega(x)
=\left.\frac{\mathrm d}{\mathrm d\tau}
  \nu^\Omega(\gamma(\tau))\right|_{\tau=0}$
for any smooth curve $\gamma$ in $\partial\Omega$ with
$\gamma(0)=x$ and $\gamma'(0)=X$. For $d\ge2$, let
$\kappa_1^\Omega(x),\ldots,\kappa_{d-1}^\Omega(x)$ be the eigenvalues
of $X\mapsto\nabla_X\nu^\Omega(x)$ and let
\[
 \kappa_\Omega
 =\max_{x\in\partial\Omega}\max_{1\le i\le d-1}
    \max\{0,-\kappa_i^\Omega(x)\}.
\]
Thus $\kappa_\Omega$ gives a uniform bound on the negative part of the boundary curvature. In particular,
\[
 \mathrm{II}^\Omega_x(X,X)\ge-\kappa_\Omega|X|^2
 \qquad(x\in\partial\Omega,\ X\in T_x\partial\Omega).
\]
For $\Omega=B_R(0)$, we have $\nu^\Omega(x)=x/R$ and
$\mathrm{II}^\Omega_x(X,X)=|X|^2/R$, so $\kappa_\Omega=0$.
For $d=1$, let $\kappa_\Omega=0$.

For $z\in\partial\Omega_r$, let $x=x_*+rz$. Since
$\nu^{\Omega_r}(z)=\nu^\Omega(x)$, the tangent spaces at $z$ and
$x$ agree as subspaces of $\mathbb R^d$. Differentiating the normal
in a tangent direction gives
\begin{equation}\label{eq:geom-curvature-scaling}
 \mathrm{II}^{\Omega_r}_z(X,Y)=r\,\mathrm{II}^\Omega_x(X,Y),
 \qquad
 \kappa_i^{\Omega_r}(z)=r\kappa_i^\Omega(x),
 \qquad
 \kappa_{\Omega_r}=r\kappa_\Omega,
\end{equation}
where $1\le i\le d-1$.
If $f\in C^2(\overline{\Omega_r})$ satisfies
$\partial_{\nu^{\Omega_r}}f=0$ on $\partial\Omega_r$, then
$\nabla f(z)\in T_z\partial\Omega_r$. Differentiating
$\nabla f\cdot\nu^{\Omega_r}=0$ along $\nabla f$ at $z$ gives
\[
 0=\nabla^2f(\nabla f,\nu^{\Omega_r})
   +\mathrm{II}^{\Omega_r}_z(\nabla f,\nabla f).
\]
Hence
\begin{equation}\label{eq:boundary}
 \frac12\partial_{\nu^{\Omega_r}}|\nabla f|^2
 =-\mathrm{II}^{\Omega_r}_z(\nabla f,\nabla f)
 \le\kappa_{\Omega_r}|\nabla f|^2
 \qquad\text{on }\partial\Omega_r.
\end{equation}

The boundary inequality \eqref{eq:boundary} is standard; see
\cite[Lemma~4.2]{MS}. Its use together with trace estimates in
chemotaxis is developed in \cite[Lemma~2.4]{JWZ}.
We record the following geometric and functional estimates with
constants uniform under dilation.

\begin{lemma}\label{lem:geometry}
Let $q_d=1+2/d$. There exist $r_g\in(0,1]$ and $C>0$, depending
only on $d$ and $\Omega$, such that the following estimates hold for
every $x_*\in\overline\Omega$, $0<r\le r_g$,
$y\in\overline{\Omega_r}$, and $0<\rho\le1$:
\begin{equation}\label{eq:volume bound}
    |B_\rho^{\Omega_r}(y)|\ge c_\Omega\rho^d.
\end{equation}
For $f\in H^1(\Omega_r)$ and $\epsilon>0$,
\begin{align}
 \int_{\partial\Omega_r\cap B_\rho(y)}|f|^2
 &\le \frac C\rho\|f\|_{L^2(B_{2\rho}^{\Omega_r}(y))}^2
   +C\|f\|_{L^2(B_{2\rho}^{\Omega_r}(y))}
      \|\nabla f\|_{L^2(B_{2\rho}^{\Omega_r}(y))},
 \label{eq:trace}\\
 \int_{\partial\Omega_r}|f|^2
 &\le \epsilon\|\nabla f\|_{L^2(\Omega_r)}^2
    +(C+\epsilon^{-1})\|f\|_{L^2(\Omega_r)}^2 .
 \label{eq:trace-global}
\end{align}
For $s\in\mathbb R$ and $f\in L^\infty\bigl((s-4\rho^2,s);L^2(B_{2\rho}^{\Omega_r}(y))\bigr)
 \cap L^2\bigl((s-4\rho^2,s);H^1(B_{2\rho}^{\Omega_r}(y))\bigr)$, we have
\begin{equation}\label{eq:sob}
 \iint_{Q_\rho^{\Omega_r}(s,y)}|f|^{2q_d}
 \le C\left(
   \operatorname*{ess\,sup}_{s-4\rho^2<t<s}
   \int_{B_{2\rho}^{\Omega_r}(y)}|f(t)|^2
 \right)^{2/d}
 \iint_{Q_{2\rho}^{\Omega_r}(s,y)}
       \bigl(|\nabla f|^2+\rho^{-2}|f|^2\bigr).
\end{equation}
Moreover, for $0<a<b\le2$, there exists
$\eta\in C^\infty(\overline{\Omega_r})$ with $0\le\eta\le1$ such that
\[
 \begin{gathered}
 \eta=1\quad\text{on }\overline{\Omega_r}\cap B_a(y),\qquad
 \operatorname{supp}_{\overline{\Omega_r}}\eta
       \subset\overline{\Omega_r}\cap B_b(y),\\
 \partial_{\nu^{\Omega_r}}\eta=0\quad\text{on }\partial\Omega_r,
 \qquad
 \|\nabla^j\eta\|_{L^\infty(\Omega_r)}
       \le C(b-a)^{-j},\quad j=1,2 .
 \end{gathered}
\]
\end{lemma}

The proof is given in Appendix~\ref{app:neumann-geometry}.

Let $\Delta_N$ denote the Laplacian on $\Omega$ with homogeneous
Neumann boundary condition. Its heat kernel $G_\Omega$ is defined by
\[
 (e^{t\Delta_N}f)(x)
 =\int_\Omega G_\Omega(t,x,y)f(y)\,\mathrm{d}y,
 \qquad t>0,\quad f\in C(\overline\Omega).
\]
Here $v(t)=e^{t\Delta_N}f$ solves $\partial_t v=\Delta v$ in $\Omega$,
with $\partial_{\nu^\Omega}v=0$ on $\partial\Omega$ and $v(0)=f$.

\begin{lemma}\label{lem:neumann-kernel}
For every $t>0$ and $x,y\in\overline\Omega$, one has
\[
 G_\Omega(t,x,y)=G_\Omega(t,y,x)\ge0,\qquad
 \int_\Omega G_\Omega(t,x,z)\,\mathrm{d}z=1,
\]
and
 the kernel satisfies the semigroup identity
\begin{equation}\label{eq:kernel-semigroup}
G_\Omega(t,x,y)
=
\int_\Omega
G_\Omega(\tau,x,z)
G_\Omega(t-\tau,z,y)\,\mathrm{d}z,
\qquad
0<\tau<t,\quad x,y\in\overline{\Omega}.
\end{equation}
There exists $C=C(d,\Omega)$ such that, for $0<t\le1$ and
$x,y\in\overline\Omega$,
\begin{equation}\label{eq:kernel}
 G_\Omega(t,x,y)+\sqrt t\,|\nabla_xG_\Omega(t,x,y)|
 \le Ct^{-d/2}\exp\!\left(-\frac{|x-y|^2}{Ct}\right).
\end{equation}
After decreasing $r_g$ in Lemma~\ref{lem:geometry} if necessary,
for every $0<\sigma<1$ there exists $c_{\sigma,\Omega}>0$ such that
\begin{equation}\label{eq:lower}
 G_\Omega(t,x,y)\ge c_{\sigma,\Omega}r^{-d}
\end{equation}
whenever $x,y\in\overline\Omega$, $|x-y|\le r\le r_g$, and
$\sigma r^2\le t\le r^2$.

For $\Omega_r=(\Omega-x_*)/r$, the corresponding kernel satisfies
\begin{equation}\label{eq:kernel-scaling}
 G_{\Omega_r}(t,y,z)
 =r^dG_\Omega(r^2t,x_*+ry,x_*+rz),
 \qquad t>0,\quad y,z\in\overline{\Omega_r}.
\end{equation}
\end{lemma}


\begin{lemma}\label{lem:neumann-parabolic}
Let $0<r\le r_g$ and $1<u<\infty$, where $r_g$ is as in
Lemma~\ref{lem:geometry}. Let $I=(t_0,t_1)$ with $|I|\le1$.
For $f\in L^u(I\times\Omega_r)$, the unique solution
$w\in W^{2,1}_u(I\times\Omega_r)$ of
\[
 \begin{cases}
  \partial_t w-\Delta w=f & \text{in }I\times\Omega_r,\\
  \partial_{\nu^{\Omega_r}}w=0 & \text{on }I\times\partial\Omega_r,\\
  w(t_0,\cdot)=0 & \text{in }\Omega_r
 \end{cases}
\]
satisfies
\begin{equation}\label{eq:MR}
 \|\partial_t w\|_{L^u(I\times\Omega_r)}
 +\|\nabla^2 w\|_{L^u(I\times\Omega_r)}
 \le C_{u,\Omega}\|f\|_{L^u(I\times\Omega_r)}.
\end{equation}
Moreover, let $s\in\mathbb R$ and $y\in\overline{\Omega_r}$.
If $\partial_t a-\Delta a=0$ in $Q_{3/4}^{\Omega_r}(s,y)$ and
\[
 \partial_{\nu^{\Omega_r}}a=0
 \quad\text{on }
 \bigl(s-(3/4)^2,s\bigr)\times
 \bigl(B_{3/4}(y)\cap\partial\Omega_r\bigr),
\]
then
\begin{equation}\label{eq:caloric-gradient}
 \|\nabla a\|_{L^\infty(Q_{1/2}^{\Omega_r}(s,y))}
 \le C_\Omega\|a\|_{L^\infty(Q_{3/4}^{\Omega_r}(s,y))}.
\end{equation}
The constants are independent of $r$, $x_*$, $I$, $s$, and $y$.
\end{lemma}

See Appendices \ref{app:neumann-kernel} and
\ref{app:neumann-parabolic} for the proofs of
Lemmas \ref{lem:neumann-kernel} and
\ref{lem:neumann-parabolic}, respectively.

\subsection{The density and signal identities}

Fix $\lambda\ge1$ and let $N=n/\lambda$. Then by \eqref{eq:system},
\begin{equation}\label{eq:normalized-system}
 \partial_t N-\Delta N=-\nabla\cdot(N\nabla c),\qquad
 \partial_t c-\Delta c=-\lambda Nc,\qquad 0\le c\le A.
\end{equation}
In the first two following lemmas, $D$ denotes either $\Omega$ or $\Omega_r$, with $0<r\le r_g$, where $r_g$ is as in
Lemma~\ref{lem:geometry}.
We impose $\partial_{\nu^D}N=\partial_{\nu^D}c=0$ on $\partial D$.

\begin{lemma}\label{lem:joint-entropy}
Let $(N,c)$ be a smooth solution of \eqref{eq:normalized-system}
on $D$ with $N>0$. For every $\kappa>0$,
\begin{align}
 &(\partial_t-\Delta)
 \left(N\log(N/\kappa)-N+\kappa
       +\frac{|\nabla c|^2}{2\lambda(c+1)}\right)
 +2|\nabla\sqrt N|^2 \notag\\
 &\qquad
 +\frac{c+1}{\lambda}|\nabla^2\log(c+1)|^2
 +\frac{N|\nabla c|^2}{2(c+1)}
 \le -\nabla\cdot\bigl(N\log(N/\kappa)\nabla c\bigr).
 \label{eq:joint}
\end{align}
On $\partial D$,
\begin{equation}\label{eq:fisher-flux}
 \partial_{\nu^D}\left(\frac{|\nabla c|^2}{2\lambda(c+1)}\right)
 =-\frac{\mathrm{II}^{D}(\nabla c,\nabla c)}{\lambda(c+1)}.
\end{equation}
Both conclusions also hold when $N\equiv0$ (using $0\log0=0$).
\end{lemma}

\begin{proof}
Multiplying the density equation in \eqref{eq:normalized-system} by $\log(N/\kappa)$ and using
$\nabla\log(N/\kappa)=\nabla N/N$, we obtain
\begin{align}
 (\partial_t-\Delta)\bigl(N\log(N/\kappa)-N+\kappa\bigr)
 +\frac{|\nabla N|^2}{N} 
 =-\nabla\cdot\bigl(N\log(N/\kappa)\nabla c\bigr)
   +\nabla N\cdot\nabla c.
 \label{eq:density-id}
\end{align}
For the signal equation, the chain rule gives
\[
 \begin{aligned}
 (\partial_t-\Delta)|\nabla c|^2
 &=-2|\nabla^2c|^2
   -2\lambda c\,\nabla N\cdot\nabla c
   -2\lambda N|\nabla c|^2,\\
 (\partial_t-\Delta)(c+1)^{-1}
 &=\frac{\lambda Nc}{(c+1)^2}
   -\frac{2|\nabla c|^2}{(c+1)^3}.
 \end{aligned}
\]
Applying the product rule to $|\nabla c|^2/[2\lambda(c+1)]$ and using
\[
 \frac{|\nabla^2c|^2}{c+1}
 -\frac{2\nabla^2c:(\nabla c\otimes\nabla c)}{(c+1)^2}
 +\frac{|\nabla c|^4}{(c+1)^3}
 =(c+1)|\nabla^2\log(c+1)|^2,
\]
we find
\begin{align}
 (\partial_t-\Delta)\frac{|\nabla c|^2}{2\lambda(c+1)}
 +\frac{c+1}{\lambda}|\nabla^2\log(c+1)|^2 
 =-\frac{c}{c+1}\nabla N\cdot\nabla c
  -\frac{N|\nabla c|^2}{2(c+1)}
  -\frac{N|\nabla c|^2}{2(c+1)^2}.
 \label{eq:signal-id}
\end{align}
Adding \eqref{eq:density-id} and \eqref{eq:signal-id}, one combines
the two mixed terms as
\[
 \nabla N\cdot\nabla c-\frac{c}{c+1}\nabla N\cdot\nabla c
 =\frac{\nabla N\cdot\nabla c}{c+1}.
\]
By Young's inequality,
\[
 \frac{\nabla N\cdot\nabla c}{c+1}
 -\frac{N|\nabla c|^2}{2(c+1)^2}
 \le \frac{|\nabla N|^2}{2N}.
\]
Then, absorbing the right-hand side into the density dissipation leaves
\[
 \frac{|\nabla N|^2}{N}-\frac{|\nabla N|^2}{2N}
 =2|\nabla\sqrt N|^2,
\]
which gives \eqref{eq:joint}.
If $N\equiv0$, the same conclusion follows
directly from \eqref{eq:signal-id}. Finally,
$\partial_{\nu^D}c=0$ and \eqref{eq:boundary} give
\[
 \partial_{\nu^D}\left(\frac{|\nabla c|^2}{2\lambda(c+1)}\right)
 =\frac{\partial_{\nu^D}|\nabla c|^2}{2\lambda(c+1)}
 =-\frac{\mathrm{II}^{D}(\nabla c,\nabla c)}{\lambda(c+1)}.
 \qedhere
\]
\end{proof}

\begin{lemma}
\label{lem:signal-dissipation}
Let $c\in C^2(\overline D)$ satisfy $0\le c\le A$ in $D$ and
$\partial_{\nu^D}c=0$ on $\partial D$. For every nonnegative
$\psi\in C^1(\overline D)$,
\begin{equation}\label{eq:coerce}
 \int_D\psi\bigl(|\nabla^2c|^2+|\nabla c|^4\bigr)
 \le C_{d,A}\int_D\psi(c+1)|\nabla^2\log(c+1)|^2
     +C_{d,A}\int_D|\nabla\psi|\,|\nabla c|^3.
\end{equation}
In particular, if $\eta\in C^1(\overline D)$ and $0\le\eta\le1$, then
\begin{align}
 &\int_D\left(\eta^2|\nabla^2c|^2
       +|\nabla(\eta\nabla c)|^2+\eta^2|\nabla c|^4\right)\le C_{d,A}\int_D
 \left(\eta^2(c+1)|\nabla^2\log(c+1)|^2
       +|\nabla\eta|^2|\nabla c|^2\right).
 \label{eq:square-cutoff}
\end{align}
For a time cutoff $0\le\theta(t)\le1$, let
$\psi(t,x)=\theta(t)\eta(x)^2$. At each time,
\begin{align}
 -\int_{\partial D}\psi
       \frac{\mathrm{II}^{D}(\nabla c,\nabla c)}{c+1}
 \le \frac12\int_D\psi(c+1)|\nabla^2\log(c+1)|^2 +C_{d,A,\Omega}\int_D
       \theta(\eta^2+|\nabla\eta|^2)|\nabla c|^2.
 \label{eq:boundary-absorb}
\end{align}
\end{lemma}

\begin{proof}
Since
\[
\nabla^2c=(c+1)\nabla^2\log(c+1)
+\frac{\nabla c\otimes\nabla c}{c+1},
\qquad 1\le c+1\le1+A,
\]
we have
\[
|\nabla^2c|^2+|\nabla c|^4
\le C_A\left((c+1)|\nabla^2\log(c+1)|^2
+\frac{|\nabla c|^4}{(c+1)^3}\right).
\]
Thus it suffices to estimate the weighted quartic term.
Since $\partial_{\nu^D}c=0$ on $\partial D$, the boundary term in the integration by parts vanishes, as
\[
(c+1)|\nabla \log(c+1)|^2\nabla \log(c+1)\cdot\nu^D
=|\nabla \log(c+1)|^2\partial_{\nu^D}c=0.
\]
Using $\nabla c=(c+1)\nabla \log(c+1)$ and integrating by parts, we obtain
\begin{align*}
\int_D\psi\frac{|\nabla c|^4}{(c+1)^3}
&=\int_D\nabla c\cdot
\bigl(\psi|\nabla \log(c+1)|^2\nabla \log(c+1)\bigr)\\
&=-\int_D\psi(c+1)\nabla^2\log(c+1):
\bigl(2\nabla \log(c+1)\otimes\nabla \log(c+1)+|\nabla \log(c+1)|^2I\bigr)\\
&\qquad-\int_D\frac{|\nabla c|^2}{(c+1)^2}
\nabla c\cdot\nabla\psi.
\end{align*}
Using
$|2z\otimes z+|z|^2I|^2=(d+8)|z|^4$
and Young's inequality, we obtain
\[
\begin{aligned}
\frac12\int_D\psi\frac{|\nabla c|^4}{(c+1)^3}
\le{}&\frac{d+8}{2}\int_D\psi(c+1)|\nabla^2\log(c+1)|^2+\int_D|\nabla\psi|\frac{|\nabla c|^3}{(c+1)^2}.
\end{aligned}
\]
Since $c+1\ge1$, the last term is bounded by
$\int_D|\nabla\psi||\nabla c|^3$. Combining this estimate with the preceding Hessian identity and $1\le c+1\le1+A$ proves \eqref{eq:coerce}.

Taking $\psi=\eta^2$ in \eqref{eq:coerce} and using Young's inequality, we obtain
\[
\begin{aligned}
\int_D\eta^2\bigl(|\nabla^2c|^2+|\nabla c|^4\bigr)
&\le C_{d,A}\int_D\eta^2(c+1)|\nabla^2\log(c+1)|^2\\
&\quad+\frac12\int_D\eta^2|\nabla c|^4
+2C_{d,A}^2\int_D|\nabla\eta|^2|\nabla c|^2.
\end{aligned}
\]
Absorbing the quartic term and using
$|\nabla(\eta\nabla c)|^2\le2\eta^2|\nabla^2c|^2+2|\nabla\eta|^2|\nabla c|^2$, we obtain \eqref{eq:square-cutoff}.

To prove \eqref{eq:boundary-absorb}, fix $t$ and
$\psi=\theta(t)\eta^2$. Since $\nabla c\cdot\nu^D=0$ on $\partial D$,
the definition of $\kappa_D$ gives
$-\mathrm{II}^D(\nabla c,\nabla c)\le\kappa_D|\nabla c|^2$.
Using $c+1\ge1$, apply \eqref{eq:trace-global} when $D=\Omega_r$
and \eqref{eq:trace-original} when $D=\Omega$, componentwise to
$\eta\nabla c$. For every $\epsilon>0$, we obtain
\begin{align*}
 -\int_{\partial D}\psi\,
   \frac{\mathrm{II}^D(\nabla c,\nabla c)}{c+1}
 \le \kappa_D\theta(t)\int_{\partial D}|\eta\nabla c|^2\le \epsilon\kappa_D\theta(t)\int_D|\nabla(\eta\nabla c)|^2
   +C_{\epsilon,\Omega}\kappa_D\theta(t)\int_D\eta^2|\nabla c|^2.
\end{align*}
By \eqref{eq:square-cutoff}, the first term is bounded by
\[
 \epsilon\kappa_D C_{d,A}
 \left(
   \int_D\psi(c+1)|\nabla^2\log(c+1)|^2
   +\theta(t)\int_D|\nabla\eta|^2|\nabla c|^2
 \right).
\]
Since $\kappa_{\Omega_r}=r\kappa_\Omega$ and $r\le1$, we have
$\kappa_D\le\kappa_\Omega$ for both $D=\Omega$ and $D=\Omega_r$.
Choose $\epsilon>0$ so that
$\epsilon C_{d,A}(1+\kappa_\Omega)\le1/2$. Substituting the last
bound into the trace estimate gives
\[
 -\int_{\partial D}\psi\,
   \frac{\mathrm{II}^D(\nabla c,\nabla c)}{c+1}
 \le \frac12\int_D\psi(c+1)|\nabla^2\log(c+1)|^2
   +C_{d,A,\Omega}\theta(t)
      \int_D\bigl(\eta^2+|\nabla\eta|^2\bigr)|\nabla c|^2,
\]
which proves \eqref{eq:boundary-absorb}.
\end{proof}

\begin{lemma}\label{lem:global-energy}
Let $(n,c)$ be the solution of \eqref{eq:system} with initial data \eqref{eq:data},
and let $[0,T_{\max})$ be its maximal interval of existence.
For every $T>0$, let $T_0=\min\{T,T_{\max}\}$. Then
\begin{align}
 &\sup_{0<t<T_0}\int_\Omega
   \bigl(n\log n-n+1+|\nabla c|^2\bigr) \notag\\
 &\qquad
 +\int_0^{T_0}\!\!\int_\Omega
   \left(|\nabla\sqrt n|^2+|\nabla^2c|^2
        +|\nabla c|^4+n|\nabla c|^2\right)
 \le C_T, \label{eq:global-budget}\\
 &\int_0^{T_0}\!\!\int_\Omega n^{q_d}\le C_T,
 \qquad q_d=1+\frac2d. \label{eq:nq}
\end{align}
Here $C_T$ depends only on $d$, $\Omega$, $T$, and the data
in \eqref{eq:data}.
\end{lemma}

\begin{proof}
Take $D=\Omega$, $N=n$, and $\kappa=\lambda=1$ in
Lemma~\ref{lem:joint-entropy}. If $n_0\not\equiv0$,
Lemma~\ref{lem:local} gives $n>0$ at positive times. If
$n_0\equiv0$, then $n\equiv0$ and \eqref{eq:joint} still holds.
For simplicity, define
\[
 \mathcal E(t):=\int_\Omega
 \left(n\log n-n+1+\frac{|\nabla c|^2}{2(c+1)}\right)(t).
\]
Note that
\begin{equation}\label{eq:fisher-variable}
 \frac{|\nabla c|^2}{2(c+1)}=2|\nabla\sqrt{c+1}|^2,\qquad
 4|\nabla\sqrt{c+1}|^2\le|\nabla c|^2
 \le4(1+A)|\nabla\sqrt{c+1}|^2.
\end{equation}
Integrating \eqref{eq:joint} over $\Omega$ and using the divergence theorem, we obtain
\[
\begin{aligned}
\mathcal E'(t)+&\int_\Omega\left(2|\nabla\sqrt n|^2
+(c+1)|\nabla^2\log(c+1)|^2
+\frac{n|\nabla c|^2}{2(c+1)}\right)\\
\leq&
\int_{\partial\Omega}
\partial_{\nu^\Omega}\left(
n\log n-n+1+\frac{|\nabla c|^2}{2(c+1)}
\right)-\int_{\partial\Omega}
n\log n\,\partial_{\nu^\Omega}c.
\end{aligned}
\]
Since $\partial_{\nu^\Omega}n=\partial_{\nu^\Omega}c=0$ and \eqref{eq:fisher-flux} gives
\[
\partial_{\nu^\Omega}
\left(\frac{|\nabla c|^2}{2(c+1)}\right)
=-\frac{\mathrm{II}^\Omega(\nabla c,\nabla c)}{c+1},
\]
we conclude that
\[
\mathcal E'(t)+\int_\Omega\left(2|\nabla\sqrt n|^2
+(c+1)|\nabla^2\log(c+1)|^2
+\frac{n|\nabla c|^2}{2(c+1)}\right)
\le-\int_{\partial\Omega}
\frac{\mathrm{II}^\Omega(\nabla c,\nabla c)}{c+1}.
\]
Apply \eqref{eq:boundary-absorb} with $\theta=\eta=1$. Since
$n\log n-n+1\ge0$ and $c+1\le1+A$, we have
$\int_\Omega|\nabla c|^2\le2(1+A)\mathcal E(t)$. Hence
\begin{equation}\label{eq:global-differential}
 \mathcal E'(t)
 +\int_\Omega\left(
 2|\nabla\sqrt n|^2+\tfrac12(c+1)|\nabla^2\log(c+1)|^2
 +\frac{n|\nabla c|^2}{2(c+1)}\right)
 \le C\mathcal E(t).
\end{equation}
On one hand, integrating \eqref{eq:global-differential} from $s$ to $t$ gives
$\mathcal E(t)\le e^{C(t-s)}\mathcal E(s)$ for $0<s<t<T_0$.
By continuity at the initial time,
$\mathcal E(s)\to\mathcal E(0)$ as $s\downarrow0$. Thus
\begin{equation}\label{eq:global-slice}
 \sup_{0<t<T_0}\mathcal E(t)\le e^{CT}\mathcal E(0).
\end{equation}
On the other hand, integrating \eqref{eq:global-differential} again and using \eqref{eq:global-slice}, we have
\begin{align} \label{eq:global-slice1}
 \int_s^t\!\!\int_\Omega\left(
 2|\nabla\sqrt n|^2+\tfrac12(c+1)|\nabla^2\log(c+1)|^2
 +\frac{n|\nabla c|^2}{2(c+1)}\right) \le \mathcal E(s)+CTe^{CT}\mathcal E(0).
\end{align}
Letting $s\downarrow0$ and $t\uparrow T_0$, we obtain
\eqref{eq:global-budget} from \eqref{eq:square-cutoff} with $\eta=1$,
\eqref{eq:global-slice}, \eqref{eq:global-slice1} and $c+1\le1+A$.

Finally, mass conservation gives
$\|\sqrt{n(t)}\|_{L^2(\Omega)}^2=M$, where $M=\int_\Omega n_0$.
By the Gagliardo--Nirenberg inequality, we have
\[
 \int_\Omega n^{q_d}
 \le C_\Omega M^{2/d}
      \left(\int_\Omega|\nabla\sqrt n|^2+M\right).
\]
Then, integrating in time and applying \eqref{eq:global-budget} proves
\eqref{eq:nq}.
\end{proof}

\section{A local regularity criterion up to the boundary}\label{sec:criterion}
In this section we prove Theorem~\ref{thm:epsilon} by combining a small local entropy
bound with a dyadic backward heat-kernel argument.
The mixed dissipation controls the logarithmic flux in every fixed
dimension, while the boundary error is summable over scales.
A local heat decomposition then removes the signal-gradient
smallness hypothesis.

Fix $z_0=(t_0,x_0)$ with $0<t_0\le T_{\max}$ and
$x_0\in\overline\Omega$. Choose $0<r\le r_g$, where $r_g$ is as in Lemma \ref{lem:geometry}, such that $r^2\le t_0$. Let $\Omega_r=(\Omega-x_0)/r$ and
\begin{equation}\label{eq:scale}
 n_r(s,y)=r^2n(t_0+r^2s,x_0+ry),\qquad
 c_r(s,y)=c(t_0+r^2s,x_0+ry).
\end{equation}
Then $(n_r,c_r)$ satisfies
\begin{align} \label{eq:re-equ}
    \begin{cases}
  \partial_s n_r-\Delta_y n_r
  =-\nabla_y\cdot(n_r\nabla_y c_r)
  & \text{in }(-1,0)\times\Omega_r,\\
  \partial_s c_r-\Delta_y c_r=-n_r c_r
  & \text{in }(-1,0)\times\Omega_r,\\
  \partial_{\nu^{\Omega_r}}n_r=\partial_{\nu^{\Omega_r}}c_r=0
  & \text{on }(-1,0)\times\partial\Omega_r.
 \end{cases}
\end{align}
By \eqref{eq:cylinder}, with $\gamma=d+2-2p$,
\[
 \iint_{Q_1^{\Omega_r}}n_r^p
 =r^{-\gamma}\iint_{Q_r^\Omega(z_0)}n^p
 =\mathcal A_p(r;z_0).
\]
In the following proof on the unit cylinder, we write $(n,c)$ for $(n_r,c_r)$
and $(t,x)$ for the rescaled variables. We also write
$B_\rho^{\Omega_r}=B_\rho(0)\cap\Omega_r$ and
$Q_\rho^{\Omega_r}=(-\rho^2,0)\times B_\rho^{\Omega_r}$.

\subsection{Local entropy estimates}

\begin{lemma}\label{lem:initial-small}
Let $q>2$ and
\begin{equation}\label{eq:S}
 S:=\iint_{Q_1^{\Omega_r}}
       \left(n^{q/2}+|\nabla\sqrt{c+1}|^q\right).
\end{equation}
If $S\le1$, then
\begin{align}
 &\sup_{-1/4<t<0}\int_{B_{1/2}^{\Omega_r}}
       \left(n+n|\log n|+|\nabla c|^2\right)(t)
 \notag\\
 &\quad+\iint_{Q_{1/2}^{\Omega_r}}
       \left(|\nabla\sqrt n|^2+|\nabla^2c|^2
             +|\nabla c|^4+n|\nabla c|^2\right)
 \le C_{d,A,q,\Omega}S^{1/(2q)}.
 \label{eq:fixed-energy}
\end{align}
\end{lemma}

\begin{proof}
For $\kappa>0$, write
$h_\kappa(z)=z\log(z/\kappa)-z+\kappa$ with $h_\kappa(0)=\kappa$.
We divide the proof into three steps.

\smallskip
\noindent\textit{Step 1. Test the mass and entropy equations.} We first record the local testing formulas, which will also be used in the iteration.
Let $\psi\ge0$ be smooth, vanish near $t=-1$, have spatial support
in $B_1(0)$, and satisfy $\partial_{\nu^{\Omega_r}}\psi=0$ on
$\partial\Omega_r$.
Fix $-1<\tau<0$, multiplying $\eqref{eq:re-equ}_1$ by $\psi$ and integrating
over $(-1,\tau)\times\Omega_r$, we obtain
\begin{equation}\label{eq:local-mass}
 \int_{\Omega_r}(\psi n)(\tau)
 =\int_{-1}^{\tau}\!\!\int_{\Omega_r}
   \left[n(\partial_t\psi+\Delta\psi)
         +n\nabla c\cdot\nabla\psi\right],
\end{equation}
where the initial term vanishes because $\psi=0$ near $t=-1$ and the spatial boundary terms vanish because
$(\nabla n-n\nabla c)\cdot\nu^{\Omega_r}=0$ and
$\partial_{\nu^{\Omega_r}}\psi=0$ on $\partial\Omega_r$.

By \eqref{eq:joint} with $(N,\lambda)=(n,1)$ and
\eqref{eq:fisher-flux}, for every $\kappa>0$ and $-1<\tau<0$ we have
\begin{align}
 &\int_{\Omega_r}
   \left[\psi\left(h_\kappa(n)+\frac{|\nabla c|^2}{2(c+1)}\right)\right](\tau)
 \notag\\
 &\quad+\int_{-1}^{\tau}\!\!\int_{\Omega_r}\psi
   \left(2|\nabla\sqrt n|^2+(c+1)|\nabla^2\log(c+1)|^2
         +\frac{n|\nabla c|^2}{2(c+1)}\right)
 \notag\\
 &\le \int_{-1}^{\tau}\!\!\int_{\Omega_r}
   \left(h_\kappa(n)+\frac{|\nabla c|^2}{2(c+1)}\right)
   (\partial_t\psi+\Delta\psi)
 +\int_{-1}^{\tau}\!\!\int_{\Omega_r}
   n\log(n/\kappa)\nabla c\cdot\nabla\psi
 \notag\\
 &\quad-\int_{-1}^{\tau}\!\!\int_{\partial\Omega_r}
   \psi\,\frac{\mathrm{II}^{\Omega_r}(\nabla c,\nabla c)}{c+1}.
 \label{eq:fixed-test}
\end{align}
For $\kappa=e^{-1}$, we have $h_{e^{-1}}(n)=n\log n+e^{-1}$ and $n\log(n/e^{-1})=n(1+\log n)$. Using \eqref{eq:fixed-test} and 
\[
 \int_{-1}^{\tau}\!\!\int_{\Omega_r}(\partial_t\psi+\Delta\psi)
 =\int_{\Omega_r}\psi(\tau),
\]
we have
\begin{align}
 &\int_{\Omega_r}
   \left[\psi\left(n\log n+\frac{|\nabla c|^2}{2(c+1)}\right)\right](\tau)
 \notag\\
 &\quad+\int_{-1}^{\tau}\!\!\int_{\Omega_r}\psi
   \left(2|\nabla\sqrt n|^2+(c+1)|\nabla^2\log(c+1)|^2
         +\frac{n|\nabla c|^2}{2(c+1)}\right)
 \notag\\
 &\le \int_{-1}^{\tau}\!\!\int_{\Omega_r}
   \left(n\log n+\frac{|\nabla c|^2}{2(c+1)}\right)
   (\partial_t\psi+\Delta\psi)
 +\int_{-1}^{\tau}\!\!\int_{\Omega_r}
   n(1+\log n)\nabla c\cdot\nabla\psi
 \notag\\
 &\quad-\int_{-1}^{\tau}\!\!\int_{\partial\Omega_r}
   \psi\,\frac{\mathrm{II}^{\Omega_r}(\nabla c,\nabla c)}{c+1}.
 \label{eq:local-test}
\end{align}
By \eqref{eq:coerce},  we have
\[
 \int_{\Omega_r}\psi(c+1)|\nabla^2\log(c+1)|^2
 \ge \frac{1}{C_{d,A}}\int_{\Omega_r}
        \psi\bigl(|\nabla^2c|^2+|\nabla c|^4\bigr)
      -C_{d,A}\int_{\Omega_r}|\nabla\psi|\,|\nabla c|^3.
\]
Moreover, $0\le c\le A$ and \eqref{eq:boundary} give
\[
 \frac{n|\nabla c|^2}{2(c+1)}
 \ge\frac{n|\nabla c|^2}{2(1+A)},\qquad
 -\frac{\mathrm{II}^{\Omega_r}(\nabla c,\nabla c)}{c+1}
 \le\kappa_{\Omega_r}|\nabla c|^2
 \quad\text{on }\partial\Omega_r
\]
for the boundary estimate. Substituting these bounds into \eqref{eq:local-test}, we obtain,
for some $a=a(d,A)>0$,
\begin{align}
 &\int_{\Omega_r}
   \left[\psi\left(n\log n+\frac{|\nabla c|^2}{2(c+1)}\right)\right](\tau)
 \notag\\
 &\quad+a\int_{-1}^{\tau}\!\!\int_{\Omega_r}\psi
   \left(|\nabla\sqrt n|^2+|\nabla^2c|^2
         +|\nabla c|^4+n|\nabla c|^2\right)
 \notag\\
 &\le C\int_{-1}^{\tau}\!\!\int_{\Omega_r}
   (n|\log n|+|\nabla c|^2)|\partial_t\psi+\Delta\psi|
 \notag\\
 &\quad+C\int_{-1}^{\tau}\!\!\int_{\Omega_r}
   \bigl[(n|\log n|+n)|\nabla c|+|\nabla c|^3\bigr]|\nabla\psi|
 +\kappa_{\Omega_r}\int_{-1}^{\tau}\!\!\int_{\partial\Omega_r}
   \psi|\nabla c|^2.
 \label{eq:local-joint}
\end{align}

\smallskip
\noindent\textit{Step 2. Absorb the transport and boundary terms.}
If $S=0$, then $n=0$ and $\nabla c=0$ on $Q_1^{\Omega_r}$, so
\eqref{eq:fixed-energy} follows. Assume $0<S\le1$ and let $\kappa>0$ be arbitrary. Choose
$\psi(t,x)=\theta(t)\eta(x)^2$ with $0\le\theta,\eta\le1$,
$\theta=0$ for $t\le-9/16$, and $\theta=1$ for $t\ge-1/4$.
By Lemma~\ref{lem:geometry}, we may take $\eta=1$ on $B_{1/2}^{\Omega_r}$,
with spatial support in $B_{3/4}(0)$,
$\partial_{\nu^{\Omega_r}}\eta=0$, and
$|\theta'|+|\nabla\eta|+|\nabla^2\eta|\le C_\Omega$.

Since $\nabla\psi=2\theta\eta\nabla\eta$, Young's inequality gives
\[
 |n\log(n/\kappa)\nabla c\cdot\nabla\psi|
 \le\frac{\psi n|\nabla c|^2}{4(c+1)}
     +4\theta n(c+1)\log^2(n/\kappa)|\nabla\eta|^2.
\]
Absorb the first term into the mixed dissipation in \eqref{eq:fixed-test}.
For the boundary term, \eqref{eq:boundary-absorb} gives
\begin{align*}
 -\int_{-1}^{\tau}\!\!\int_{\partial\Omega_r}
   \psi\,\frac{\mathrm{II}^{\Omega_r}(\nabla c,\nabla c)}{c+1}
 &\le \frac12\int_{-1}^{\tau}\!\!\int_{\Omega_r}
       \psi(c+1)|\nabla^2\log(c+1)|^2
       +C\iint_{Q_1^{\Omega_r}}|\nabla c|^2 .
\end{align*}
Apply \eqref{eq:square-cutoff}, multiplying by $\theta(t)$ before integrating in time, to obtain
\[
\begin{aligned}
&\iint_{(-1,\tau)\times\Omega_r}
\psi\left(|\nabla^2c|^2+|\nabla c|^4\right)\le C_{d,A}\iint_{(-1,\tau)\times\Omega_r}
\psi(c+1)|\nabla^2\log(c+1)|^2
+C\iint_{Q_1^{\Omega_r}}|\nabla c|^2.
\end{aligned}
\]
Moreover, the cutoff bounds give
$|\partial_t\psi+\Delta\psi|
\le |\theta'|+2|\nabla\eta|^2
+2\sqrt d\,|\nabla^2\eta|
\le C_\Omega$, so the corresponding term in \eqref{eq:fixed-test} is bounded by
\[
C\iint_{Q_1^{\Omega_r}}
\left(h_\kappa(n)+|\nabla c|^2\right).
\]
Combining these estimates with the transport and boundary estimates above, and using $c+1\le1+A$, we obtain, after decreasing $a>0$ if necessary,
\begin{align}
&\int_{\Omega_r}
  \left[\psi\left(h_\kappa(n)+\frac{|\nabla c|^2}{2(c+1)}\right)\right](\tau)
\notag\\
&\quad+a\int_{-1}^{\tau}\!\!\int_{\Omega_r}\psi
  \left(|\nabla\sqrt n|^2+|\nabla^2c|^2
        +|\nabla c|^4+n|\nabla c|^2\right)
\notag\\
&\le C\iint_{Q_1^{\Omega_r}}
  \left(h_\kappa(n)+n\log^2(n/\kappa)+|\nabla c|^2\right).
\label{eq:rel}
\end{align}


\smallskip
\noindent\textit{Step 3. Estimate the relative entropy and take the time supremum.}
Set $\kappa=S^{1/q}$. Since $q/2>1$, for $v\ge0$ we have
\[
v\log v-v+1+v\log^2v\le C_q(1+v^{q/2}).
\]
Taking $v=n/\kappa$ and using $\iint_{Q_1^{\Omega_r}}n^{q/2}\le S=\kappa^q$, we obtain
\[
\begin{aligned}
&\iint_{Q_1^{\Omega_r}}
\left(h_\kappa(n)+n\log^2(n/\kappa)\right)\le C_q\left(\kappa+\kappa^{1-q/2}S\right)
\le C_q\kappa.
\end{aligned}
\]
Moreover, by \eqref{eq:fisher-variable} and H\"older's inequality,
$\iint_{Q_1^{\Omega_r}}|\nabla c|^2\le CS^{2/q}=C\kappa^2$. Thus the right-hand side of \eqref{eq:rel} is bounded by $C\kappa$.

Since the time integral in \eqref{eq:rel} is nonnegative and $\psi=1$ on $Q_{1/2}^{\Omega_r}$, we first discard this term to obtain, for every $-1/4<\tau<0$,
\[
\int_{B_{1/2}^{\Omega_r}}
\left(h_\kappa(n)+|\nabla c|^2\right)(\tau)
\le C\kappa,
\]
where we used $1\le c+1\le1+A$. For $z\ge0$, by
$z\le h_\kappa(z)+(e-1)\kappa,~
(z\log(z/\kappa))_-\le\kappa/e$,
we have
\[
z|\log z|
\le h_\kappa(z)+(1+|\log\kappa|)z+2\kappa/e.
\]
Integrating these inequalities and taking the supremum in $\tau$ yields
\[
\sup_{-1/4<\tau<0}
\int_{B_{1/2}^{\Omega_r}}
\left(n+n|\log n|+|\nabla c|^2\right)(\tau)
\le C\kappa(1+|\log\kappa|).
\]

Next, discard the nonnegative time-slice term in \eqref{eq:rel}
and restrict the dissipation integral to $(-1/4,\tau)\times B_{1/2}^{\Omega_r}$.
Letting $\tau\uparrow0$ and applying monotone convergence, we obtain
\[
\iint_{Q_{1/2}^{\Omega_r}}
\left(|\nabla\sqrt n|^2+|\nabla^2c|^2
+|\nabla c|^4+n|\nabla c|^2\right)
\le C\kappa.
\]
Finally, since $0<\kappa\le1$, we have
$\kappa(1+|\log\kappa|)\le C\kappa^{1/2}$. Combining the last two estimates and recalling $\kappa=S^{1/q}$ proves \eqref{eq:fixed-energy}.
\end{proof}

\subsection{Dyadic flux estimates and the center estimate}

For $0<\rho\le1/2$, set
\begin{equation}\label{eq:E}
 \begin{aligned}
 E(\rho)={}&\rho^{-d}\sup_{-\rho^2<t<0}
 \int_{B_\rho^{\Omega_r}}
       \left(n+n|\log n|+|\nabla\sqrt{c+1}|^2\right)(t)\\
 &+\rho^{-d}\iint_{Q_\rho^{\Omega_r}}
       \left(|\nabla\sqrt n|^2+|\nabla^2c|^2
             +|\nabla c|^4+n|\nabla c|^2\right).
 \end{aligned}
\end{equation}

\begin{lemma}\label{lem:annular}
Let $b=1/2$ for $d\le4$ and $b=1/(d-2)$ for $d\ge5$.
If $0<\rho\le1/4$ and $E(2\rho)\le m_0\le1$, then
\begin{align}
 \rho^{-d-1}\iint_{Q_\rho^{\Omega_r}}n|\log n|\,|\nabla c|
 &\le C m_0^{1+3b/8}\rho^b, \label{eq:flux1}\\
 \rho^{-d-1}\iint_{Q_\rho^{\Omega_r}}n|\nabla c|
 &\le C m_0^{1+b/2}\rho^b, \label{eq:flux2}\\
 \rho^{-d-1}\iint_{Q_\rho^{\Omega_r}}|\nabla c|^3
 &\le C m_0^{1+b}\rho^{2b}, \label{eq:flux3}\\
 \int_{-\rho^2}^{0}\!\!\int_{\partial\Omega_r\cap B_\rho}
       |\nabla c|^2
 &\le C m_0\rho^{d+1}. \label{eq:criterion-trace}
\end{align}
The constant depends only on $d,A,\Omega$.
\end{lemma}

\begin{proof}
By \eqref{eq:fisher-variable} and \eqref{eq:E},
\begin{align*}
 &\sup_{-4\rho^2<t<0}\int_{B_{2\rho}^{\Omega_r}}
       (n+|\nabla c|^2)(t)
 +\iint_{Q_{2\rho}^{\Omega_r}}
       (|\nabla\sqrt n|^2+|\nabla^2c|^2)
 \le C m_0\rho^d,\\
 &\iint_{Q_{2\rho}^{\Omega_r}}(n+|\nabla c|^2)
 \le C m_0\rho^{d+2}.
\end{align*}
Apply \eqref{eq:sob} to $\sqrt n$ and to each component of $\nabla c$.
With $q_d=1+2/d$, we obtain
\[
 \iint_{Q_\rho^{\Omega_r}}\left(n^{q_d}+|\nabla c|^{2q_d}\right)
 \le C(m_0\rho^d)^{2/d}m_0\rho^d
 =C m_0^{q_d}\rho^{d+2}.
\]
Together with \eqref{eq:E}, this gives, on $Q_\rho^{\Omega_r}$,
\begin{equation}\label{eq:iter-norm}
\begin{aligned}
&\|n\|_{L^{q_d}(Q_\rho^{\Omega_r})}
 \le C m_0\rho^d,\qquad
 \|\nabla c\|_{L^{2q_d}(Q_\rho^{\Omega_r})}
 \le C m_0^{1/2}\rho^{d/2},\\
&\iint_{Q_\rho^{\Omega_r}}
\left(n|\nabla c|^2+|\nabla c|^4\right)
\le C m_0\rho^d.
\end{aligned}
\end{equation}

For \eqref{eq:flux1} and \eqref{eq:flux2}, take $\alpha=1/2+b$ and $s=2/(1+b)$. We use the factorization
\begin{align}\label{eq:n nabla c}
n|\nabla c|=(n|\nabla c|^2)^{1/2-b}
(|\nabla c|^4)^{b/2}n^\alpha,
\qquad \frac12-b+\frac b2+\frac1s=1.
\end{align}
When $b=1/2$, the first factor is omitted. Since
\[
\frac{q_d}{s}-\alpha-\frac b8
=\begin{cases}
\dfrac{6-d}{4d}-\dfrac1{16},&d\le4,\\[2mm]
\dfrac{3d-8}{8d(d-2)},&d\ge5,
\end{cases}
>0,
\]
we have $(\alpha+b/8)s<q_d$. Thus, by H\"older's inequality, \eqref{eq:iter-norm}, and $|Q_\rho^{\Omega_r}|\le C\rho^{d+2}$, we have
\begin{align}\label{ineq:n^k_L^s}
\|n^k\|_{L^s(Q_\rho^{\Omega_r})}
&\le \|n\|_{L^{q_d}(Q_\rho^{\Omega_r})}^k
|Q_\rho^{\Omega_r}|^{1/s-k/q_d}\le Cm_0^k\rho^{(d+2)/s},
\end{align}
where $(d+2)/q_d=d$ and $0<k\le\frac{q_d}{s}$.
Using $z^\alpha|\log z|\le C_b(z^{\alpha-b/8}+z^{\alpha+b/8})$, \eqref{eq:n nabla c} and \eqref{ineq:n^k_L^s}, we obtain
\[
\begin{aligned}
\iint_{Q_\rho^{\Omega_r}}n|\log n||\nabla c|
&\le C\iint_{Q_\rho^{\Omega_r}}
(n|\nabla c|^2)^{1/2-b}(|\nabla c|^4)^{b/2}
\left(n^{\alpha-b/8}+n^{\alpha+b/8}\right)\\
&\le C(m_0\rho^d)^{1/2-b}(m_0\rho^d)^{b/2}
\left(m_0^{\alpha-b/8}+m_0^{\alpha+b/8}\right)
\rho^{(d+2)/s}\\
&\le Cm_0^{1+3b/8}\rho^{d+1+b},
\end{aligned}
\]
where we used $\alpha=1/2+b$, $1/s=(1+b)/2$ and $m_0\le1$.
 Similarly,
\[
\begin{aligned}
\iint_{Q_\rho^{\Omega_r}}n|\nabla c|
&\le C(m_0\rho^d)^{1/2-b/2}
m_0^\alpha\rho^{(d+2)/s}=Cm_0^{1+b/2}\rho^{d+1+b}.
\end{aligned}
\]
These prove \eqref{eq:flux1} and \eqref{eq:flux2}.

Next we estimate \eqref{eq:flux3}. For $d\le4$, we have $2q_d\ge3$. By H\"older's inequality, \eqref{eq:iter-norm}, and $|Q_\rho^{\Omega_r}|\le C\rho^{d+2}$, we obtain
\[
\begin{aligned}
\iint_{Q_\rho^{\Omega_r}}|\nabla c|^3
&\le \|\nabla c\|_{L^{2q_d}(Q_\rho^{\Omega_r})}^3
|Q_\rho^{\Omega_r}|^{1-\frac{3}{2q_d}}\leq Cm_0^{3/2}\rho^{d+2},
\end{aligned}
\]
where we used $(d+2)/q_d=d$.
For $d\ge5$, take $\delta=(d+2)/(3(d-2))$. Since
\[
\frac13=\frac{\delta}{2q_d}+\frac{1-\delta}{4},
\]
interpolation between $L^{2q_d}$ and $L^4$, together with \eqref{eq:iter-norm}, gives
\[
\begin{aligned}
\iint_{Q_\rho^{\Omega_r}}|\nabla c|^3
&\le C(m_0^{1/2}\rho^{d/2})^{3\delta}
(m_0^{1/4}\rho^{d/4})^{3(1-\delta)}=Cm_0^{1+b}\rho^{d+1+2b},
\end{aligned}
\]
where $b=1/(d-2)$. This proves \eqref{eq:flux3}.

Finally, applying the local trace inequality \eqref{eq:trace} to each component of $\nabla c$, summing, and using Cauchy--Schwarz in time, we obtain
\[
\begin{aligned}
&\int_{-\rho^2}^{0}\int_{\partial\Omega_r\cap B_\rho}
|\nabla c|^2\\
&\le C\rho^{-1}\iint_{Q_{2\rho}^{\Omega_r}}|\nabla c|^2
+C\left(\iint_{Q_{2\rho}^{\Omega_r}}|\nabla c|^2\right)^{1/2}
\left(\iint_{Q_{2\rho}^{\Omega_r}}|\nabla^2c|^2\right)^{1/2}\\
&\le C\rho^{-1}m_0\rho^{d+2}
+C(m_0\rho^{d+2})^{1/2}(m_0\rho^d)^{1/2}\\
&\le Cm_0\rho^{d+1}.
\end{aligned}
\]
This proves \eqref{eq:criterion-trace}.
\end{proof}

\begin{proposition}\label{prop:criterion-center}
Let $p>1$ and take $q=2p$ in \eqref{eq:S}. There exist
$0<r_*\le r_g$, $\delta_*>0$, and $C>0$, depending only on
$d,A,p,\Omega$, such that if $r\le r_*$, $S\le\delta_*$, and
$(n,\nabla c)$ extends continuously to $(0,0)$, then
\begin{equation}\label{eq:point}
 n(0,0)+|\nabla c(0,0)|^2\le C S^{1/(8p)}.
\end{equation}
\end{proposition}

\begin{proof}
By Lemma~\ref{lem:initial-small} and \eqref{eq:fisher-variable},
\[
 E(1/2)\le C_0S^{1/(4p)}=:d_0.
\]
The conclusion is immediate if $S=0$. For $S>0$, put
$m_0=\sqrt{d_0}$ and $r_k=2^{-k-3}$ for $k\ge-2$.
Since $r_{-2}=1/2$, $r_{-1}=1/4$, and $r_0=1/8$, restriction in
\eqref{eq:E} gives $E(\rho)\le2^dE(2\rho)$, and hence
$E(r_k)\le4^dd_0$ for $k=-2,-1,0$.
Taking $S$ sufficiently small, we may assume
$4^dd_0\le m_0\le1$. Fix $j\ge1$ and assume that
\[
 E(r_k)\le m_0,\qquad -2\le k\le j-1.
\]

\smallskip
\noindent\textit{Step 1. Estimate the backward heat kernel and the fluxes.}
Choose a smooth time cutoff $0\le\theta\le1$ such that $\theta=0$ for $t\le-1/16$ and $\theta=1$ for $t\ge-1/64$, with $|\theta'|\le C$. By Lemma~\ref{lem:geometry}, choose a spatial cutoff $0\le\eta\le1$ such that $\eta=1$ on $B_{1/8}^{\Omega_r}$, $\operatorname{supp}_{\Omega_r}\eta\subset B_{1/4}^{\Omega_r}$, $\partial_{\nu^{\Omega_r}}\eta=0$, and $|\nabla\eta|+|\nabla^2\eta|\le C_\Omega$. Set $\xi(t,x)=\theta(t)\eta(x)$. Then $\xi=1$ on $Q_{1/8}^{\Omega_r}$, $\xi=0$ for $t\le-1/16$, and
\[
\partial_{\nu^{\Omega_r}}\xi=0,\qquad
|\partial_t\xi|+|\nabla\xi|+|\nabla^2\xi|\le C_\Omega.
\]
Set
\begin{equation*}\label{eq:backward-test}
 \Psi_j(t,x)=G_{\Omega_r}(r_j^2-t,0,x),\qquad
 \psi_j(t,x)=\Psi_j(t,x)\xi(t,x),
\end{equation*}
where $G_{\Omega_r}$ is the Neumann heat kernel from Lemma~\ref{lem:neumann-kernel}. By the symmetry, conservation, and Neumann boundary condition of the heat kernel, we have
\[
(\partial_t+\Delta)\Psi_j=0,\qquad
\partial_{\nu^{\Omega_r}}\Psi_j=0,\qquad
\int_{\Omega_r}\psi_j(t)\le1.
\]
In particular, $\psi_j\ge0$ and $\partial_{\nu^{\Omega_r}}\psi_j=0$, so it is admissible in \eqref{eq:local-mass} and \eqref{eq:local-joint}.

For $(t,x)\in Q_{r_j}^{\Omega_r}$, we have $\xi=1$, the physical kernel time $r^2(r_j^2-t)$ lies between $(rr_j)^2$ and $2(rr_j)^2$, and the physical distance from the pole is at most $rr_j$. Applying \eqref{eq:lower} with radius $\sqrt2\,rr_j$ and $\sigma=1/2$, and using \eqref{eq:kernel-scaling}, we obtain
\[
 \psi_j(t,x)\ge c r_j^{-d}
 \qquad\text{on }Q_{r_j}^{\Omega_r}.
\]
For $0\le k\le j-2$, we have $\xi=1$ on $Q_{r_k}^{\Omega_r}$. Moreover, on $Q_{r_k}^{\Omega_r}\setminus Q_{r_{k+1}}^{\Omega_r}$, either $-t\ge r_k^2/4$ or $|x|\ge r_k/2$. In the first case, $r_j^2-t\ge r_k^2/4$, so the time singularity in the Gaussian upper bounds \eqref{eq:kernel} is directly controlled. In the second case, the Gaussian exponential controls the time singularity through
\[
 (r_j^2-t)^{-(d+\ell)/2}
 \exp\left(-\frac{r_k^2}{C(r_j^2-t)}\right)
 \le C r_k^{-d-\ell},\qquad \ell=0,1.
\]
Consequently, \eqref{eq:kernel} yields
\begin{equation}\label{eq:dyadic-kernel}
 |\psi_j|+r_k|\nabla\psi_j|\le C r_k^{-d}.
\end{equation}
On the whole cylinder $Q_{r_{j-1}}^{\Omega_r}$, we have $\xi=1$ and $r_j^2-t\ge r_j^2=r_{j-1}^2/4$. Thus, the Gaussian upper bounds in \eqref{eq:kernel} directly give
\[
 |\psi_j|+r_{j-1}|\nabla\psi_j|\le Cr_{j-1}^{-d}.
\]
Since the estimates in \eqref{eq:kernel} hold up to $\partial\Omega_r$, the above bounds also hold on the physical boundary.
Finally, the derivatives of $\xi$ are supported in $Q_{1/4}^{\Omega_r}\setminus Q_{1/8}^{\Omega_r}$. On this fixed annular region, either $-t\ge1/64$ or $|x|\ge1/8$. Thus the same Gaussian upper bounds give
\[
 |\Psi_j|+|\nabla\Psi_j|\le C
 \qquad\text{on }Q_{1/4}^{\Omega_r}\setminus Q_{1/8}^{\Omega_r}.
\]
Using $(\partial_t+\Delta)\Psi_j=0$ and the product rule, we obtain
\begin{align}\label{eq:partial_t psi}
 |(\partial_t+\Delta)\psi_j|
 &=|\Psi_j(\partial_t+\Delta)\xi
       +2\nabla\Psi_j\cdot\nabla\xi|\le C\mathbf 1_{Q_{1/4}^{\Omega_r}\setminus Q_{1/8}^{\Omega_r}}.
\end{align}
By \eqref{eq:partial_t psi}, the terms containing
$(\partial_t+\Delta)\psi_j$ are supported in
$Q_{1/4}^{\Omega_r}\setminus Q_{1/8}^{\Omega_r}
\subset(-1/16,0)\times B_{1/2}^{\Omega_r}$.
Since $0\le c\le A$, we have
$|\nabla c|^2\le4(1+A)|\nabla\sqrt{c+1}|^2$. 
Therefore, by \eqref{eq:E} and $E(1/2)\le d_0$, we have
\[
\begin{aligned}
&\iint_{Q_{1/4}^{\Omega_r}\setminus Q_{1/8}^{\Omega_r}}
(n+n|\log n|+|\nabla c|^2)\\
&\le C_A\int_{-1/16}^{0}\int_{B_{1/2}^{\Omega_r}}
(n+n|\log n|+|\nabla\sqrt{c+1}|^2)\,dx\,dt\\
&\le C_A\sup_{-1/4<t<0}\int_{B_{1/2}^{\Omega_r}}
(n+n|\log n|+|\nabla\sqrt{c+1}|^2)(t)\,dx\\
&\le C_A E(1/2)\le Cd_0.
\end{aligned}
\]
Thus, the terms containing $(\partial_t+\Delta)\psi_j$
in \eqref{eq:local-mass} and \eqref{eq:local-joint}
are bounded by $Cd_0$.

We next estimate the flux terms. Decompose $Q_{1/4}^{\Omega_r}$
into the outer region $Q_{1/4}^{\Omega_r}\setminus Q_{1/8}^{\Omega_r}$,
the dyadic regions
$Q_{r_k}^{\Omega_r}\setminus Q_{r_{k+1}}^{\Omega_r}$,
$0\le k\le j-2$, and the innermost cylinder
$Q_{r_{j-1}}^{\Omega_r}$. For the outer region, apply
Lemma~\ref{lem:annular} at $\rho=1/4$ with $E(1/2)\le d_0$.
On each inner region, take $\rho=r_k$, $0\le k\le j-1$.
Its parent satisfies $E(2r_k)=E(r_{k-1})\le m_0$ by the
induction hypothesis. Consequently, \eqref{eq:flux1}--\eqref{eq:flux3}
and \eqref{eq:dyadic-kernel} give
\begin{align}
&\iint_{Q_{1/4}^{\Omega_r}}
\bigl[(n|\log n|+n)|\nabla c|+|\nabla c|^3\bigr]
|\nabla\psi_j|\notag\\
&\le C\iint_{Q_{1/4}^{\Omega_r}\setminus Q_{1/8}^{\Omega_r}}
\bigl[(n|\log n|+n)|\nabla c|+|\nabla c|^3\bigr]\notag+C\sum_{k=0}^{j-2}r_k^{-d-1}
\iint_{Q_{r_k}^{\Omega_r}\setminus Q_{r_{k+1}}^{\Omega_r}}
\bigl[(n|\log n|+n)|\nabla c|+|\nabla c|^3\bigr]\notag\\
&\quad+Cr_{j-1}^{-d-1}
\iint_{Q_{r_{j-1}}^{\Omega_r}}
\bigl[(n|\log n|+n)|\nabla c|+|\nabla c|^3\bigr]\notag\\
&\le C\iint_{Q_{1/4}^{\Omega_r}}
\bigl[(n|\log n|+n)|\nabla c|+|\nabla c|^3\bigr]\notag+C\sum_{k=0}^{j-1}r_k^{-d-1}
\iint_{Q_{r_k}^{\Omega_r}}
\bigl[(n|\log n|+n)|\nabla c|+|\nabla c|^3\bigr]\notag\\
&\le C\left(d_0^{1+3b/8}+d_0^{1+b/2}+d_0^{1+b}\right)\notag+C\sum_{k=0}^{j-1}
\left[(m_0^{1+3b/8}+m_0^{1+b/2})r_k^b
+m_0^{1+b}r_k^{2b}\right]\notag\\
&\le Cd_0+C m_0^{1+3b/8}
\sum_{k=0}^{j-1}r_k^b
\le C(d_0+m_0^{1+3b/8}).
\label{eq:flux-sum}
\end{align}
Here $b>0$, $m_0\le1$, and
$\sum_{k\ge0}r_k^b=2^{-3b}/(1-2^{-b})<\infty$.
For the mass flux alone, the same argument using
\eqref{eq:flux2} gives 
\begin{align}
&\iint_{Q_{1/4}^{\Omega_r}}
n|\nabla c|\,|\nabla\psi_j|\notag\\
&\le C\iint_{Q_{1/4}^{\Omega_r}\setminus Q_{1/8}^{\Omega_r}}
n|\nabla c|
+C\sum_{k=0}^{j-2}r_k^{-d-1}
\iint_{Q_{r_k}^{\Omega_r}\setminus Q_{r_{k+1}}^{\Omega_r}}
n|\nabla c|\notag+Cr_{j-1}^{-d-1}
\iint_{Q_{r_{j-1}}^{\Omega_r}}n|\nabla c|\notag\\
&\le Cd_0^{1+b/2}
+Cm_0^{1+b/2}\sum_{k=0}^{j-1}r_k^b\le C(d_0+m_0^{1+b/2}).
\label{eq:mass-flux}
\end{align}
For the boundary decomposition, write
\[
 \Sigma_\rho=(-\rho^2,0)\times(\partial\Omega_r\cap B_\rho).
\]
The trace of $\psi_j$ is supported in $\Sigma_{1/4}$.
Decompose it into $\Sigma_{1/4}\setminus\Sigma_{1/8}$,
$\Sigma_{r_k}\setminus\Sigma_{r_{k+1}}$ for $0\le k\le j-2$,
and $\Sigma_{r_{j-1}}$. By \eqref{eq:dyadic-kernel},
the corresponding kernel bounds are $C$, $Cr_k^{-d}$, and
$Cr_{j-1}^{-d}$. Applying \eqref{eq:criterion-trace} with
$E(1/2)\le d_0$ on the outer region and $E(2r_k)\le m_0$ on
the inner regions gives
\begin{align}
 \kappa_{\Omega_r}\int_{-1}^{0}\int_{\partial\Omega_r}
       \psi_j|\nabla c|^2\,\dd S\,\dd t
 &\le C\kappa_{\Omega_r}
       \iint_{\Sigma_{1/4}\setminus\Sigma_{1/8}}|\nabla c|^2\,\dd S\,\dd t
       \notag\\
 &\quad+C\kappa_{\Omega_r}\sum_{k=0}^{j-2}r_k^{-d}
       \iint_{\Sigma_{r_k}\setminus\Sigma_{r_{k+1}}}|\nabla c|^2\,\dd S\,\dd t
       \notag\\
 &\quad+C\kappa_{\Omega_r}r_{j-1}^{-d}
       \iint_{\Sigma_{r_{j-1}}}|\nabla c|^2\,\dd S\,\dd t
       \notag\\
 &\le C\kappa_{\Omega_r}d_0+
       C\kappa_{\Omega_r}m_0\sum_{k=0}^{j-1}r_k
 \le Cd_0+Cr\kappa_\Omega m_0.
 \label{eq:curvature-sum}
\end{align}
Here we used $\sum_{k=0}^{\infty}r_k<\infty$ and
$\kappa_{\Omega_r}=r\kappa_\Omega$.

\smallskip
\noindent\textit{Step 2. Control the entropy at a fixed time.}
Fix $-r_j^2<\tau<0$. Inserting $\psi_j$ in \eqref{eq:local-mass} and using \eqref{eq:partial_t psi}, the outer-region energy bound, and \eqref{eq:mass-flux}, we obtain
\begin{align}
0\le&\int_{\Omega_r}(n\psi_j)(\tau)\notag\\
=&\int_{-1}^{\tau}\int_{\Omega_r}\left[n(\partial_t+\Delta)\psi_j+n\nabla c\cdot\nabla\psi_j\right]\notag\\
\le&\int_{-1}^{\tau}\int_{\Omega_r}n|(\partial_t+\Delta)\psi_j|+\int_{-1}^{\tau}\int_{\Omega_r}n|\nabla c||\nabla\psi_j|\notag\\
\le&Cd_0+C(d_0+m_0^{1+b/2})\le C(d_0+m_0^{1+b/2}).
\label{eq:weighted-mass}
\end{align}
Set $\beta=(1+b/4)/(1+b/2)$. Since $0<\beta<1$, $(z\log z)_-\le C_\beta z^\beta$ for $z\ge0$, and $\int_{\Omega_r}\psi_j(\tau)\le1$, Hölder's inequality gives
\begin{align}
\int_{\Omega_r}[\psi_j(n\log n)_-](\tau)
&\le C_\beta\int_{\Omega_r}\psi_j n^\beta(\tau)\notag\\
&\le C_\beta\left(\int_{\Omega_r}(n\psi_j)(\tau)\right)^\beta\left(\int_{\Omega_r}\psi_j(\tau)\right)^{1-\beta}\notag\\
&\le C(d_0+m_0^{1+b/2})^\beta.
\label{eq:negative-slice}
\end{align}
Test \eqref{eq:local-joint} with $\psi_j$ and add $\int_{\Omega_r}[\psi_j(n+2(n\log n)_-)](\tau)$ to both sides. Since $n\log n+2(n\log n)_-=n|\log n|$, the terminal term becomes the desired nonnegative entropy. By \eqref{eq:partial_t psi} to \eqref{eq:flux-sum} and \eqref{eq:curvature-sum} to \eqref{eq:negative-slice}, we obtain
\begin{align}
&\int_{\Omega_r}\left[\psi_j\left(n+n|\log n|+\frac{|\nabla c|^2}{2(c+1)}\right)\right](\tau)+a\int_{-1}^{\tau}\int_{\Omega_r}\psi_j\left(|\nabla\sqrt n|^2+|\nabla^2c|^2+|\nabla c|^4+n|\nabla c|^2\right)\notag\\
&\le C\iint_{Q_{1/4}^{\Omega_r}}(n|\log n|+|\nabla c|^2)|(\partial_t+\Delta)\psi_j|+C\iint_{Q_{1/4}^{\Omega_r}}\bigl[(n|\log n|+n)|\nabla c|+|\nabla c|^3\bigr]|\nabla\psi_j|\notag\\
&\quad+\kappa_{\Omega_r}\int_{-1}^{0}\int_{\partial\Omega_r}\psi_j|\nabla c|^2+\int_{\Omega_r}[\psi_j(n+2(n\log n)_-)](\tau)\notag\\
&\le Cd_0+C(d_0+m_0^{1+3b/8})+Cd_0+Cr\kappa_\Omega m_0\notag+C(d_0+m_0^{1+b/2})+C(d_0+m_0^{1+b/2})^\beta\notag\\
&\le C\left[d_0+m_0^{1+3b/8}+m_0^{1+b/2}+(d_0+m_0^{1+b/2})^\beta\right]+Cr\kappa_\Omega m_0.
\end{align}
Indeed, since $d_0=m_0^2$, $b\le1/2$, and $m_0\le1$, we have
\[
d_0\le m_0^{1+b/2},\qquad (d_0+m_0^{1+b/2})^\beta\le 2^\beta m_0^{\beta(1+b/2)}=2^\beta m_0^{1+b/4},
\]
and
\[
d_0+m_0^{1+3b/8}+m_0^{1+b/2}\le3m_0^{1+b/4}.
\]
Consequently, the preceding estimate becomes
\begin{align}
&\int_{\Omega_r}\left[\psi_j\left(n+n|\log n|+\frac{|\nabla c|^2}{2(c+1)}\right)\right](\tau)\notag\\
&\quad+a\int_{-1}^{\tau}\int_{\Omega_r}\psi_j\left(|\nabla\sqrt n|^2+|\nabla^2c|^2+|\nabla c|^4+n|\nabla c|^2\right)\notag\\
&\le C m_0^{1+b/4}+Cr\kappa_\Omega m_0.
\label{eq:iteration-fixed-time}
\end{align}

\smallskip
\noindent\textit{Step 3. Close the induction.}
First discard the nonnegative dissipation term in \eqref{eq:iteration-fixed-time}. Since $\psi_j\ge c r_j^{-d}$ on $Q_{r_j}^{\Omega_r}$ and $c+1\le1+A$, we obtain
\begin{align}
r_j^{-d}\sup_{-r_j^2<\tau<0}\int_{B_{r_j}^{\Omega_r}}(n+n|\log n|+|\nabla c|^2)(\tau)
\le C m_0^{1+b/4}+Cr\kappa_\Omega m_0.
\label{eq:iteration-slice}
\end{align}
Next discard the nonnegative time-slice term in \eqref{eq:iteration-fixed-time}. For $-r_j^2<\tau<0$, restricting the remaining integral to $(-r_j^2,\tau)\times B_{r_j}^{\Omega_r}$ and using $\psi_j\ge c r_j^{-d}$, we obtain
\[
r_j^{-d}\int_{-r_j^2}^{\tau}\int_{B_{r_j}^{\Omega_r}}\left(|\nabla\sqrt n|^2+|\nabla^2c|^2+|\nabla c|^4+n|\nabla c|^2\right)\le C m_0^{1+b/4}+Cr\kappa_\Omega m_0.
\]
Letting $\tau\uparrow0$ and using monotone convergence gives
\begin{align}
r_j^{-d}\iint_{Q_{r_j}^{\Omega_r}}\left(|\nabla\sqrt n|^2+|\nabla^2c|^2+|\nabla c|^4+n|\nabla c|^2\right)
\le C m_0^{1+b/4}+Cr\kappa_\Omega m_0.
\label{eq:iteration-diss}
\end{align}
Since $|\nabla\sqrt{c+1}|^2=|\nabla c|^2/[4(c+1)]\le|\nabla c|^2/4$, combining \eqref{eq:E}, \eqref{eq:iteration-slice}, and \eqref{eq:iteration-diss} yields
\begin{equation}\label{eq:recursion}
E(r_j)\le C m_0^{1+b/4}+Cr\kappa_\Omega m_0.
\end{equation}
Choose $r_*\le r_g$ so that $Cr_*\kappa_\Omega\le1/4$. Then choose $\delta_*>0$ sufficiently small that $S\le\delta_*$ implies $4^dd_0\le m_0\le1$ and $Cm_0^{b/4}\le1/2$. It follows that
\[
E(r_j)\le Cm_0^{b/4}m_0+Cr_*\kappa_\Omega m_0\le\frac34m_0\le m_0,
\]
closing the induction.

At time $-r_j^2/2$, the volume bound in Lemma~\ref{lem:geometry}, together with $|\nabla c|^2\le4(1+A)|\nabla\sqrt{c+1}|^2$ and \eqref{eq:E}, gives
\[
\begin{aligned}
\frac{1}{|B_{r_j}^{\Omega_r}|}\int_{B_{r_j}^{\Omega_r}}(n+|\nabla c|^2)(-r_j^2/2,x)\,\mathrm{d}x
&\le C r_j^{-d}\int_{B_{r_j}^{\Omega_r}}\left(n+|\nabla\sqrt{c+1}|^2\right)(-r_j^2/2,x)\,\mathrm{d}x\\
&\le C E(r_j)\le C m_0.
\end{aligned}
\]
Letting $j\to\infty$ and using continuity at $(0,0)$, we obtain \eqref{eq:point} because $m_0=C_0^{1/2}S^{1/(8p)}$.
\end{proof}

\subsection{Proof of the local regularity criterion}

\begin{proof}[Proof of Theorem~\ref{thm:epsilon}]
We first estimate the signal gradient on a smaller cylinder in terms
of the density on $Q_1^{\Omega_r}$. We then apply
Proposition~\ref{prop:criterion-center} at each point of
$Q_{R/2}^\Omega(z_0)$.

\smallskip
\noindent\textit{Step 1. Remove the signal gradient hypothesis.}
Set $s_b=-7/8$. Choose $0\le\chi\le1$ smooth, supported in $B_1(0)$,
and equal to one on $B_{3/4}(0)$. On $(s_b,0)\times\Omega_r$, write
\[
 w(t)=-\int_{s_b}^{t}
       e^{(t-s)\Delta_N^{\Omega_r}}(\chi nc)(s)\,\mathrm{d}s,
 \qquad a=c-w.
\]
By Lemma~\ref{lem:neumann-kernel} and \eqref{eq:kernel-scaling}, the Neumann heat semigroup on $\Omega_r$ is positivity preserving. Moreover, by the signal equation \eqref{eq:system} (after parabolic rescaling to $\Omega_r$), its time-shifted Duhamel formula (cf. $\eqref{eq:mild}_2$) gives
\[
\begin{aligned}
0\le-w(t)
\le\int_{s_b}^{t}e^{(t-s)\Delta_N^{\Omega_r}}(nc)(s)\,\mathrm{d}s=e^{(t-s_b)\Delta_N^{\Omega_r}}c(s_b)-c(t).
\end{aligned}
\]
Since $0\le c\le A$ and the semigroup preserves constants, we have
$\|w\|_\infty\le A$ and $0\le a\le A$. Moreover,
\[
 (\partial_t-\Delta)a=-(1-\chi)nc=0
 \quad\text{in }Q_{3/4}^{\Omega_r},\qquad
 \partial_{\nu^{\Omega_r}}a=0
 \quad\text{on }(-9/16,0)\times(B_{3/4}(0)\cap\partial\Omega_r).
\]
By \eqref{eq:caloric-gradient},
$\|\nabla a\|_{L^\infty(Q_{1/2}^{\Omega_r})}\le C_\Omega A$.

For $w$, integration by parts at each time and
$\partial_{\nu^{\Omega_r}}w=0$ give
\begin{align*}
 \int_{\Omega_r}|\nabla w|^{2p}
 &=-\int_{\Omega_r}w\,\nabla\cdot(|\nabla w|^{2p-2}\nabla w)\\
 &\le C_{d,p}\|w\|_{L^\infty(\Omega_r)}
       \|\nabla w\|_{L^{2p}(\Omega_r)}^{2p-2}
       \|\nabla^2w\|_{L^p(\Omega_r)} .
\end{align*}
Dividing when $\|\nabla w\|_{L^{2p}(\Omega_r)}>0$ and including
the case $\nabla w=0$, we obtain
\begin{equation}\label{eq:heat-interp}
 \int_{\Omega_r}|\nabla w(t)|^{2p}
 \le C_{d,p}\|w(t)\|_{L^\infty(\Omega_r)}^p
             \int_{\Omega_r}|\nabla^2w(t)|^p .
\end{equation}
Since $w(s_b)=0$ and $(\partial_t-\Delta)w=-\chi nc$,
\eqref{eq:MR} yields, for $s_b<\tau<0$,
\begin{equation}\label{eq:potential-MR}
 \int_{s_b}^{\tau}\!\!\int_{\Omega_r}|\nabla^2w|^p
 \le C\int_{s_b}^{\tau}\!\!\int_{\Omega_r}|\chi nc|^p
 \le CA^p\iint_{Q_1^{\Omega_r}}n^p .
\end{equation}
Integrating \eqref{eq:heat-interp}, using \eqref{eq:potential-MR}
and $\|w\|_\infty\le A$, and letting $\tau\uparrow0$, we find
\[
 \int_{s_b}^{0}\!\!\int_{\Omega_r}|\nabla w|^{2p}
 \le CA^{2p}\iint_{Q_1^{\Omega_r}}n^p .
\]
Now use $\nabla c=\nabla a+\nabla w$ on $Q_\vartheta^{\Omega_r}$,
where $0<\vartheta\le1/2$. Since
$|\nabla\sqrt{c+1}|\le|\nabla c|/2$ and
$|Q_\vartheta^{\Omega_r}|\le |B_1|\vartheta^{d+2}$, we have
\begin{equation}\label{eq:remove}
 \vartheta^{-\gamma}\iint_{Q_\vartheta^{\Omega_r}}
       \left(n^p+|\nabla\sqrt{c+1}|^{2p}\right)
 \le C\vartheta^{-\gamma}\iint_{Q_1^{\Omega_r}}n^p
      +C\vartheta^{2p},
 \qquad \gamma=d+2-2p .
\end{equation}

\smallskip
\noindent\textit{Step 2. Apply the center estimate.}
Let $r_*$ and $\delta_*$ be as in
Proposition~\ref{prop:criterion-center}. At a fixed physical center,
\eqref{eq:scale} gives
\[
 \iint_{Q_1^{\Omega_{r\vartheta}}}
       \left(n_{r\vartheta}^p+
             |\nabla\sqrt{c_{r\vartheta}+1}|^{2p}\right)
 =\vartheta^{-\gamma}\iint_{Q_\vartheta^{\Omega_r}}
       \left(n_r^p+|\nabla\sqrt{c_r+1}|^{2p}\right).
\]
Choose $0<\vartheta<1/2$ so that
$\vartheta r_g\le r_*$ and $C\vartheta^{2p}\le\delta_*/2$
in \eqref{eq:remove}. Then choose $\varepsilon_*>0$ so that
\[
 C\vartheta^{-\gamma}4^\gamma\varepsilon_*\le\delta_*/2 .
\]
Suppose $\mathcal A_p(R;z_0)\le\varepsilon_*$ at an admissible
radius $R\le r_g$. Fix $t_0-R^2/4<s<t_0$ and
$y\in B_{R/2}(x_0)\cap\overline\Omega$. For $r=R/4$, the inclusion
$Q_r^\Omega(s,y)\subset Q_R^\Omega(z_0)$ gives
\begin{align}
\mathcal A_p(r;(s,y))
&=r^{-\gamma}\iint_{Q_r^\Omega(s,y)}n^p
\le r^{-\gamma}\iint_{Q_R^\Omega(t_0,x_0)}n^p\notag\\
&=\left(\frac Rr\right)^\gamma\mathcal A_p(R;z_0)
\le4^\gamma\varepsilon_*.
\label{eq:shifted-density}
\end{align}
By the scaling identity and \eqref{eq:remove} applied at radius $r$, the quantity $S$ in \eqref{eq:S}, evaluated for the solution rescaled at center $(s,y)$ with physical radius $\vartheta r$, satisfies
\begin{align}
S&\le C\vartheta^{-\gamma}\mathcal A_p(r;(s,y))+C\vartheta^{2p}\le C4^\gamma\vartheta^{-\gamma}\varepsilon_*+C\vartheta^{2p}\le\delta_*,
\label{eq:shifted-S}
\end{align}
where the last inequality follows from our choices of $\vartheta$ and $\varepsilon_*$.
Since $\vartheta r\le\vartheta r_g\le r_*$ and $s<t_0$, $(n,\nabla c)$ is continuous at $(s,y)$ up to the physical boundary. Applying Proposition~\ref{prop:criterion-center} to the solution rescaled at center $(s,y)$ with physical radius $\vartheta r$ and $q=2p$, we obtain
\[
n_{\vartheta r}(0,0)+|\nabla_z c_{\vartheta r}(0,0)|^2\le CS^{1/(8p)}\le C\delta_*^{1/(8p)}.
\]
By the scaling \eqref{eq:scale}, $n_{\vartheta r}(0,0)=(\vartheta r)^2n(s,y)$ and $\nabla_z c_{\vartheta r}(0,0)=\vartheta r\nabla_x c(s,y)$. Hence
\[
(\vartheta r)^2\left(n(s,y)+|\nabla c(s,y)|^2\right)\le C S^{1/(8p)}\le C.
\]
Substituting $r=R/4$ and recalling that $\vartheta$ is fixed, we obtain
\[
n(s,y)+|\nabla c(s,y)|^2\le C(\vartheta r)^{-2}=16C\vartheta^{-2}R^{-2}\le CR^{-2}.
\]
Taking the supremum over $(s,y)\in Q_{R/2}^\Omega(t_0,x_0)$ proves \eqref{eq:criterion}.
\end{proof}

\section{Terminal signal and entropy under normalization}\label{sec:terminal}

We follow the terminal-signal and density-normalization strategy of \cite{SWY}. At a hypothetical finite maximal time, we first construct a terminal representative of the signal and prove strong convergence of its backward parabolic rescalings. We then establish a localized entropy estimate that is uniform under density normalization, even when the resulting consumption coefficient becomes arbitrarily large. In the bounded-domain setting, the Neumann heat kernel replaces the whole-space fundamental solution, while the boundary curvature term is controlled by \eqref{eq:boundary-absorb}.

Suppose $T=T_{\max}<\infty$. By Lemmas~\ref{lem:local} and \ref{lem:global-energy}, we have $0\le c\le A=\|c_0\|_\infty$ and $n\in L^1((0,T)\times\Omega)\cap L^{q_d}((0,T)\times\Omega)$.

\subsection{The terminal signal and its backward limit}

\begin{proposition}\label{prop:terminal}
There exists an upper semicontinuous function $c_*:(0,T]\times\overline\Omega\to[0,A]$ such that $c_*=c$ for $t<T$. For every $x_0\in\overline\Omega$ and $1\le a<\infty$,
\begin{equation}\label{eq:tangent}
 \lim_{r\downarrow0}\|c_r-c_*(T,x_0)\|_{L^a(Q_1^{\Omega_r})}=0,\qquad c_r(s,y)=c(T+r^2s,x_0+ry),\quad \Omega_r=(\Omega-x_0)/r.
\end{equation}
If $c_*(T,x_0)=0$, then $\sup_{Q_r^\Omega(T,x_0)}c\to0$ as $r\downarrow0$.
\end{proposition}

\begin{proof}
\emph{Step 1. The Neumann heat-kernel representation.}
Let $t_b=T/2$ and $f:=nc$. For $t_b<t\le T$ and $x\in\overline\Omega$, define
\begin{equation}\label{eq:V0}
 H_0(t,x):=[e^{(t-t_b)\Delta_N}c(t_b)](x),\qquad V_0(t,x):=\int_{t_b}^t\int_\Omega G_\Omega(t-s,x,y)f(s,y)\,\dd y\,\dd s.
\end{equation}
By mass conservation and $0\le c\le A$, we have
\[
0\le f,\qquad \int_{t_b}^T\int_\Omega f\,\dd y\,\dd s\le A(T-t_b)\int_\Omega n_0\,\dd x<\infty.
\]
By the semigroup property and the second identity in \eqref{eq:mild}, for $t_b<t<T$ we have
\begin{equation}\label{eq:signal-rep}
 c(t,x)=H_0(t,x)-V_0(t,x),\qquad 0\le V_0(t,x)\le H_0(t,x)\le A.
\end{equation}
Extend $G_\Omega(t-s,x,y)$ by zero for $t\le s$. By Lemma~\ref{lem:neumann-kernel}, the extended kernel is lower semicontinuous in $(t,x)$ for each fixed $(s,y)$. Fatou's lemma and \eqref{eq:signal-rep} therefore give
\begin{align}\label{V_0 H_0}
    0\le V_0(T,x)\le\liminf_{t\uparrow T}V_0(t,x)\le H_0(T,x)\le A.
\end{align}
Moreover, $H_0$ is continuous on $(t_b,T]\times\overline\Omega$, while $V_0$ is lower semicontinuous. Hence $H_0-V_0$ is upper semicontinuous. By \eqref{eq:signal-rep}, $H_0(t,x)-V_0(t,x)=c(t,x)$ for $t_b<t<T$, we therefore define the terminal extension by
\begin{equation}\label{eq:cstar}
 c_*(t,x)=
 \begin{cases}
 c(t,x),&0<t<T,\\
 H_0(T,x)-V_0(T,x),&t=T.
 \end{cases}
\end{equation}
Consequently, $c_*=H_0-V_0$ on $(t_b,T]\times\overline\Omega$. Since \eqref{V_0 H_0} and $0\le c\le A$, we have $0\le c_*\le A$. Moreover, $c_*$ is upper semicontinuous on $(0,T]\times\overline\Omega$. In particular, if $c_*(T,x_0)=0$, upper semicontinuity and nonnegativity imply
\[
\sup_{Q_r^\Omega(T,x_0)}c\longrightarrow0
\qquad\text{as }r\downarrow0.
\]

\emph{Step 2. Convergence in the heat-kernel average.}
Fix $x_0\in\overline\Omega$ and write $c_\sharp=c_*(T,x_0)$. For $0<\tau<T-t_b$, splitting the integral in \eqref{eq:V0} at $T-\tau$ and using the semigroup property of the Neumann heat kernel, we obtain
\begin{align*}
V_0(T,x_0)
&=\int_{t_b}^{T-\tau}\int_\Omega G_\Omega(T-s,x_0,y)f(s,y)\,\dd y\,\dd s+\int_{T-\tau}^T\int_\Omega G_\Omega(T-s,x_0,y)f(s,y)\,\dd y\,\dd s\\
&=\int_{t_b}^{T-\tau}\int_\Omega\int_\Omega G_\Omega(\tau,x_0,z)G_\Omega(T-\tau-s,z,y)f(s,y)\,\dd z\,\dd y\,\dd s\\
&\quad+\int_{T-\tau}^T\int_\Omega G_\Omega(T-s,x_0,y)f(s,y)\,\dd y\,\dd s\\
&=\int_\Omega G_\Omega(\tau,x_0,z)\left[\int_{t_b}^{T-\tau}\int_\Omega G_\Omega(T-\tau-s,z,y)f(s,y)\,\dd y\,\dd s\right]\dd z\\
&\quad+\int_{T-\tau}^T\int_\Omega G_\Omega(T-s,x_0,y)f(s,y)\,\dd y\,\dd s\\
&=[e^{\tau\Delta_N}V_0(T-\tau)](x_0)+\int_{T-\tau}^T\int_\Omega G_\Omega(T-s,x_0,y)f(s,y)\,\dd y\,\dd s.
\end{align*}
Here we used the semigroup identity  \eqref{eq:kernel-semigroup} $G_\Omega(T-s,x_0,y)=\int_\Omega G_\Omega(\tau,x_0,z)G_\Omega(T-\tau-s,z,y)\,\dd z$ for $t_b<s<T-\tau$, and Tonelli's theorem to interchange the integrals, which is justified by $G_\Omega\ge0$ and $f=nc\ge0$.
Applying $e^{\tau\Delta_N}$ to \eqref{eq:signal-rep} at time $T-\tau$ and using the semigroup property again, we have
\begin{align*}
[e^{\tau\Delta_N}c(T-\tau)](x_0)
&=[e^{\tau\Delta_N}H_0(T-\tau)](x_0)-[e^{\tau\Delta_N}V_0(T-\tau)](x_0)\\
&=H_0(T,x_0)-[e^{\tau\Delta_N}V_0(T-\tau)](x_0).
\end{align*}
By \eqref{eq:cstar}, $c_\sharp=H_0(T,x_0)-V_0(T,x_0)$. Combining this identity with the preceding representation of $V_0(T,x_0)$, we obtain
\begin{equation}\label{eq:remainder}
\begin{aligned}
[e^{\tau\Delta_N}c(T-\tau)](x_0)-c_\sharp
&=V_0(T,x_0)-[e^{\tau\Delta_N}V_0(T-\tau)](x_0)\\
&=\int_{T-\tau}^T\int_\Omega G_\Omega(T-s,x_0,y)f(s,y)\,\dd y\,\dd s
\longrightarrow0
\end{aligned}
\end{equation}
as $\tau\downarrow0$, since $V_0(T,x_0)<\infty$ and the last integral is the tail of the nonnegative integrable function defining $V_0(T,x_0)$.

Given $\epsilon>0$, upper semicontinuity of $c_*$ and $c_*(T,x_0)=c_\sharp$ give a sufficiently small $\ell>0$ such that $(c-c_\sharp)_+\le\epsilon$ on $Q_\ell^\Omega(T,x_0)$. Decreasing $\ell$ if necessary, we may assume $\ell\le1$. By the Neumann heat-kernel conservation property and the Gaussian upper bound \eqref{eq:kernel}, for $0<\tau<\ell^2$ we have
\begin{align*}
[e^{\tau\Delta_N}(c(T-\tau)-c_\sharp)_+](x_0)
&=\int_{B_\ell(x_0)\cap\Omega}G_\Omega(\tau,x_0,y)(c(T-\tau,y)-c_\sharp)_+\,\dd y\\
&\quad+\int_{\Omega\setminus B_\ell(x_0)}G_\Omega(\tau,x_0,y)(c(T-\tau,y)-c_\sharp)_+\,\dd y\\
&\le\epsilon\int_{B_\ell(x_0)\cap\Omega}G_\Omega(\tau,x_0,y)\,\dd y
+A\int_{\Omega\setminus B_\ell(x_0)}G_\Omega(\tau,x_0,y)\,\dd y\\
&\le\epsilon+CAe^{-\ell^2/(C\tau)}.
\end{align*}
Finally, using $|z|=2z_+-z$, the conservation identity $e^{\tau\Delta_N}1=1$ from Lemma~\ref{lem:neumann-kernel}, and \eqref{eq:remainder}, we obtain
\begin{align*}
0\le\omega(\tau)
&=[e^{\tau\Delta_N}|c(T-\tau)-c_\sharp|](x_0)\\
&=2[e^{\tau\Delta_N}(c(T-\tau)-c_\sharp)_+](x_0)
-[e^{\tau\Delta_N}c(T-\tau)](x_0)+c_\sharp\\
&\le2\epsilon+2CAe^{-\ell^2/(C\tau)}
+\left|[e^{\tau\Delta_N}c(T-\tau)](x_0)-c_\sharp\right|.
\end{align*}
Letting $\tau\downarrow0$ and then $\epsilon\downarrow0$, we conclude that
\begin{equation}\label{eq:omega}
\omega(\tau):=[e^{\tau\Delta_N}|c(T-\tau)-c_\sharp|](x_0)\longrightarrow0.
\end{equation}

\emph{Step 3. Convergence on relative cylinders.}
Fix $0<\sigma<1$. For $\sigma r^2\le\tau\le r^2$, the local lower bound \eqref{eq:lower} gives $G_\Omega(\tau,x_0,y)\ge c_{\sigma,\Omega}r^{-d}$ for $y\in B_r(x_0)\cap\Omega$. Consequently,
\begin{align}
c_{\sigma,\Omega}r^{-d}\int_{B_r(x_0)\cap\Omega}|c(T-\tau,y)-c_\sharp|\,\dd y
\le\int_{B_r(x_0)\cap\Omega}G_\Omega(\tau,x_0,y)|c(T-\tau,y)-c_\sharp|\,\dd y\le\omega(\tau),
\end{align}
and hence
\[
\int_{B_r(x_0)\cap\Omega}|c(T-\tau,y)-c_\sharp|\,\dd y\le C_{\sigma,\Omega}r^d\omega(\tau).
\]
For $0<\tau<\sigma r^2$, we use $|c-c_\sharp|\le A$ and $|B_r(x_0)\cap\Omega|\le |B_1|r^d$. Splitting the time integral at $\sigma r^2$ and changing variables $\tau=T-t$, we obtain
\begin{align}
\|c_r-c_\sharp\|_{L^1(Q_1^{\Omega_r})}
&=r^{-d-2}\int_0^{r^2}\int_{B_r(x_0)\cap\Omega}|c(T-\tau,y)-c_\sharp|\,\dd y\,\dd\tau\notag\\
&\le Ar^{-d-2}\int_0^{\sigma r^2}|B_r(x_0)\cap\Omega|\,\dd\tau+C_{\sigma,\Omega}r^{-2}\int_{\sigma r^2}^{r^2}\omega(\tau)\,\dd\tau\notag\\
&\le A|B_1|\sigma+C_{\sigma,\Omega}\sup_{0<\tau\le r^2}\omega(\tau).
\label{eq:L1-cylinder}
\end{align}
For each fixed $\sigma\in(0,1)$, letting $r\downarrow0$ and using \eqref{eq:omega}, we obtain
\[
\limsup_{r\downarrow0}\|c_r-c_\sharp\|_{L^1(Q_1^{\Omega_r})}\le A|B_1|\sigma.
\]
Letting $\sigma\downarrow0$ proves
\[
\|c_r-c_\sharp\|_{L^1(Q_1^{\Omega_r})}\longrightarrow0.
\]
Finally, since $0\le c_r,c_\sharp\le A$, for every $1<a<\infty$ we have
\[
\|c_r-c_\sharp\|_{L^a(Q_1^{\Omega_r})}^a
\le A^{a-1}\|c_r-c_\sharp\|_{L^1(Q_1^{\Omega_r})}
\longrightarrow0.
\]
Thus \eqref{eq:tangent} holds for every $1\le a<\infty$.
\end{proof}

\subsection{The estimate after density normalization}

\begin{proposition}\label{prop:normalized}
Let $(N,c)$ solve \eqref{eq:normalized-system} classically on $Q_1^{\Omega_r}$ with $N>0$, $0\le c\le A$, and homogeneous Neumann conditions on the physical boundary. Suppose $N\in L^{p_0}(Q_1^{\Omega_r})$ for some $p_0>1$. Then
\begin{align}
 &\sup_{-1/4<t<0}\int_{B_{1/2}^{\Omega_r}}\left(N\log N+1+\lambda^{-1}|\nabla c|^2\right)\notag\\
 &\quad+\iint_{Q_{1/2}^{\Omega_r}}\left(|\nabla\sqrt N|^2+N^{q_d}+N|\nabla c|^2+\lambda^{-1}(|\nabla^2c|^2+|\nabla c|^4)\right)\notag\\
 &\le C\left(d,A,p_0,\|N\|_{L^{p_0}(Q_1^{\Omega_r})},\Omega\right),\label{eq:normalized-output}\\
 &\iint_{Q_{1/2}^{\Omega_r}}(|\nabla c|^2+\lambda Nc^2)\le C_\Omega A^2.\label{eq:normalized-signal}
\end{align}
The constants are uniform for $0<r\le r_g$ and $\lambda\ge1$.
\end{proposition}

\begin{proof}
\emph{Step 1. Testing by the signal.}
By Lemma~\ref{lem:geometry}, choose a smooth cutoff $0\le\zeta\le1$ equal to one on $Q_{7/8}^{\Omega_r}$, vanishing near the lower and artificial lateral faces of $Q_1^{\Omega_r}$, and satisfying $\partial_\nu\zeta=0$ on the physical boundary and $|\zeta_t|+|\Delta\zeta|\le C$. For $-1<\tau<0$, all double integrals without specified limits in this proof are over $(-1,\tau)\times\Omega_r$. Multiplying the second equation in \eqref{eq:normalized-system} by $c\zeta$ and integrating by parts, we obtain
\[
 \frac12\int_{\Omega_r}(\zeta c^2)(\tau)+\iint\zeta(|\nabla c|^2+\lambda Nc^2)=\frac12\iint c^2(\zeta_t+\Delta\zeta)\le\frac{A^2}{2}\iint_{Q_1^{\Omega_r}}|\zeta_t+\Delta\zeta|.
\]
Here the boundary terms vanish because $\partial_\nu c=\partial_\nu\zeta=0$, and the initial time-slice vanishes by the choice of $\zeta$. Dropping the nonnegative terminal slice and letting $\tau\uparrow0$, we obtain
\begin{equation}\label{eq:signal-test}
 \iint_{Q_{7/8}^{\Omega_r}}(|\nabla c|^2+\lambda Nc^2)\le C_\Omega A^2.
\end{equation}

\emph{Step 2. Testing the joint entropy inequality.}
By Lemma~\ref{lem:geometry}, choose $\eta\in C^\infty(\overline{\Omega_r})$ with $0\le\eta\le1$, $\eta=1$ on $B_{3/4}^{\Omega_r}$, $\operatorname{supp}\eta\subset B_{7/8}$, $\partial_\nu\eta=0$, and $|\nabla\eta|+|\Delta\eta|\le C$. Choose a smooth time cutoff $0\le\theta\le1$ that vanishes near $t=-(7/8)^2$ and equals one for $t\ge-(3/4)^2$, and set $\psi=\theta\eta^2$. Thus $\psi=1$ on $Q_{3/4}^{\Omega_r}$ and is supported in $Q_{7/8}^{\Omega_r}$ up to the top face. In \eqref{eq:joint}, take $\kappa=1$. Integrating against $\psi$ up to $\tau$ and using \eqref{eq:fisher-flux}, we obtain
\begin{align}
 &\int_{\Omega_r}\left[\psi\left(N\log N-N+1+\frac{|\nabla c|^2}{2\lambda(c+1)}\right)\right](\tau)
 +2\iint\psi|\nabla\sqrt N|^2\notag\\
 &\quad+\iint\psi\frac{c+1}{\lambda}|\nabla^2\log(c+1)|^2
 +\iint\psi\frac{N|\nabla c|^2}{2(c+1)}\notag\\
 &\le\iint\left(N\log N-N+1+\frac{|\nabla c|^2}{2\lambda(c+1)}\right)(\psi_t+\Delta\psi)
 +\iint N\log N\,\nabla c\cdot\nabla\psi\notag\\
 &\quad-\int_{-1}^{\tau}\int_{\partial\Omega_r}\psi\frac{\mathrm{II}_{\Omega_r}(\nabla c,\nabla c)}{\lambda(c+1)}.
 \label{eq:normalized-test}
\end{align}

The first integral on the right is bounded by
\[
\begin{aligned}
&\left|\iint\left(N\log N-N+1+\frac{|\nabla c|^2}{2\lambda(c+1)}\right)(\psi_t+\Delta\psi)\right|\\
&\qquad\le C\left(1+\iint_{Q_1^{\Omega_r}}N^{p_0}+\iint_{Q_{7/8}^{\Omega_r}}|\nabla c|^2\right)
\le C\left(1+\|N\|_{L^{p_0}(Q_1^{\Omega_r})}^{p_0}+A^2\right),
\end{aligned}
\]
where we used $z\log z-z+1\le C_{p_0}(1+z^{p_0})$, $\lambda\ge1$, and \eqref{eq:signal-test}.

For the second integral, use $\nabla\psi=2\theta\eta\nabla\eta$ and Young's inequality:
\begin{align*}
 \left|\iint N\log N\,\nabla c\cdot\nabla\psi\right|
 &\le2\iint\left(\sqrt{\frac{\psi N}{c+1}}|\nabla c|\right)
                  \left(\sqrt{\theta N(c+1)}|\log N|\,|\nabla\eta|\right)\\
 &\le\frac14\iint\psi\frac{N|\nabla c|^2}{c+1}
       +4\iint\theta(c+1)N|\log N|^2|\nabla\eta|^2.
\end{align*}
Since $c+1\le A+1$ and $z|\log z|^2\le C_{p_0}(1+z^{p_0})$, the second term is bounded by $C(1+\iint_{Q_1^{\Omega_r}}N^{p_0})$. Moving the first term to the left of \eqref{eq:normalized-test} leaves a positive coefficient $1/4$ for the mixed dissipation.

For the boundary term, divide \eqref{eq:boundary-absorb} by $\lambda$ and integrate in time. Since $\operatorname{supp}\psi\subset\overline{Q}_{7/8}^{\Omega_r}$, \eqref{eq:signal-test} gives
\begin{align}
 -\int_{-1}^{\tau}\int_{\partial\Omega_r}\psi\frac{\mathrm{II}_{\Omega_r}(\nabla c,\nabla c)}{\lambda(c+1)}
 &\le\frac1{2\lambda}\iint\psi(c+1)|\nabla^2\log(c+1)|^2
 +\frac C\lambda\iint_{Q_{7/8}^{\Omega_r}}|\nabla c|^2\notag\\
 &\le\frac1{2\lambda}\iint\psi(c+1)|\nabla^2\log(c+1)|^2+\frac{CA^2}{\lambda}.
 \label{eq:normalized-boundary}
\end{align}
The first term is absorbed by the Hessian dissipation in \eqref{eq:normalized-test}. Thus, after the two absorptions, we obtain, for every $-1<\tau<0$,
\begin{align}
 &\int_{\Omega_r}\left[\psi\left(N\log N-N+1+\frac{|\nabla c|^2}{2\lambda(c+1)}\right)\right](\tau)\notag\\
 &\quad+\iint\psi\left(2|\nabla\sqrt N|^2+\frac{c+1}{2\lambda}|\nabla^2\log(c+1)|^2+\frac{N|\nabla c|^2}{4(c+1)}\right)\le C.
 \label{eq:normalized-absorbed}
\end{align}
Here and below, $C$ depends only on $d,A,p_0,\|N\|_{L^{p_0}(Q_1^{\Omega_r})}$ and $\Omega$, and is independent of $\lambda$, $r$, and $\tau$.

\emph{Step 3. The time slice and the dissipation.}
First discard the nonnegative space--time integral in \eqref{eq:normalized-absorbed}. Since $N\log N-N+1\ge0$ and
\[
 N\le N\log N-N+1+e-1,\qquad
 N\log N+1\le2(N\log N-N+1)+e-1,
\]
while $c+1\le A+1$, restriction of the time slice to $B_{3/4}^{\Omega_r}$ gives
\begin{equation}\label{eq:normalized-slice}
 \sup_{-(3/4)^2<\tau<0}\int_{B_{3/4}^{\Omega_r}}\left(N\log N+1+\frac{|\nabla c|^2}{\lambda}\right)(\tau)\le C.
\end{equation}
Next discard the nonnegative time-slice term in \eqref{eq:normalized-absorbed}. Since $\psi=1$ on $Q_{3/4}^{\Omega_r}$, $1\le c+1\le A+1$, and $\tau\uparrow0$, monotone convergence gives
\begin{equation}\label{eq:normalized-diss}
 \iint_{Q_{3/4}^{\Omega_r}}\left(|\nabla\sqrt N|^2+\lambda^{-1}(c+1)|\nabla^2\log(c+1)|^2+N|\nabla c|^2\right)\le C.
\end{equation}

Choose $\xi\in C^\infty(\overline{\Omega_r})$ with $0\le\xi\le1$, $\xi=1$ on $B_{1/2}^{\Omega_r}$, $\operatorname{supp}\xi\subset B_{3/4}$, and $\partial_\nu\xi=0$. The uniform spatial Gagliardo--Nirenberg inequality on $\Omega_r$, applied to $\xi\sqrt N$ at each time, gives
\[
 \int_{B_{1/2}^{\Omega_r}}N^{q_d}(t)\le C\left(\int_{B_{3/4}^{\Omega_r}}N(t)\right)^{2/d}\int_{B_{3/4}^{\Omega_r}}\left(|\nabla\sqrt N|^2+N\right)(t).
\]
Integrating over $-1/4<t<0$ and using \eqref{eq:normalized-slice}--\eqref{eq:normalized-diss}, we obtain
\[
 \iint_{Q_{1/2}^{\Omega_r}}N^{q_d}\le C\left(\sup_{-(3/4)^2<t<0}\int_{B_{3/4}^{\Omega_r}}N(t)\right)^{2/d}\iint_{Q_{3/4}^{\Omega_r}}\left(|\nabla\sqrt N|^2+N\right)\le C.
\]

Finally, divide \eqref{eq:square-cutoff} with $\eta=\xi$ by $\lambda$ and integrate in time. By \eqref{eq:normalized-diss} and \eqref{eq:signal-test}, the Hessian term and cutoff error are bounded by
\[
 \frac C\lambda\iint_{Q_{3/4}^{\Omega_r}}(c+1)|\nabla^2\log(c+1)|^2
 \quad\text{and}\quad
 \frac C\lambda\iint_{Q_{7/8}^{\Omega_r}}|\nabla c|^2.
\]
Consequently, it follows that
\[
 \frac1\lambda\iint_{Q_{1/2}^{\Omega_r}}\left(|\nabla^2c|^2+|\nabla c|^4\right)\le C.
\]
Combining these estimates with \eqref{eq:normalized-slice} and \eqref{eq:normalized-diss} proves \eqref{eq:normalized-output}. The second estimate \eqref{eq:normalized-signal} follows directly by restricting \eqref{eq:signal-test} to $Q_{1/2}^{\Omega_r}$.
\end{proof}

\section{Exclusion of density concentration}\label{sec:exclusion}

We prove the decay of the scale-invariant density integral at every terminal point. Following the two-case strategy used in the whole-space problem, we distinguish between positive and zero terminal signal values. At positive terminal-signal points, density normalization and the signal equation exclude concentration. At zero terminal-signal points, a localized weighted estimate improves the density integrability beyond the critical exponent.

Fix $x_0\in\overline\Omega$, set $z_0=(T,x_0)$, and use $p$ from \eqref{eq:exponents}. Throughout this section, write
\begin{equation}\label{eq:Ap}
 \mathcal A(r;T,x_0)=\mathcal A_p(r;T,x_0)=r^{-\gamma}\int_{T-r^2}^T\int_{B_r(x_0)\cap\Omega}n^p\,\dd x\,\dd t,\qquad 0<r<\sqrt T.
\end{equation}
By \eqref{eq:nq}, $\mathcal A(r;T,x_0)$ is finite for every such $r$. If $n_0\equiv0$, then $n\equiv0$ and $c$ solves the Neumann heat equation. If $c_0\equiv0$, then $c\equiv0$ and $n$ solves the Neumann heat equation. In either case, $n$ is bounded up to $T$, and hence $\mathcal A(r;T,x_0)\le Cr^{d+2-\gamma}=Cr^{2p}\to0$. Thus, we may assume that $n_0\not\equiv0$ and $c_0\not\equiv0$. By Lemma~\ref{lem:local}, $n>0$ for $t>0$.

\subsection{Positive terminal signal}

\begin{proposition}\label{prop:positive}
If $c_*(T,x_0)>0$, then $\mathcal A(r;T,x_0)\to0$ as $r\downarrow0$.
\end{proposition}

\begin{proof}
\emph{Step 1. Normalization and uniform integrability.}
Let $(n_r,c_r)$ be the rescaling \eqref{eq:scale} at $(T,x_0)$ and define
\begin{equation}\label{eq:normalization}
 \lambda_r=\max\{1,\mathcal A(r;T,x_0)^{1/p}\},\qquad N_r=\frac{n_r}{\lambda_r}.
\end{equation}
By \eqref{eq:scale} and \eqref{eq:normalization}, $(N_r,c_r)$ satisfies \eqref{eq:normalized-system} with consumption coefficient $\lambda_r$. Moreover, a change of variables gives
\begin{equation}\label{eq:Nr}
 \iint_{Q_1^{\Omega_r}}N_r^p=\lambda_r^{-p}r^{-\gamma}\iint_{Q_r^\Omega(T,x_0)}n^p=\frac{\mathcal A(r;T,x_0)}{\max\{1,\mathcal A(r;T,x_0)\}}\le1,\qquad \|N_r\|_{L^{q_d}(Q_{1/2}^{\Omega_r})}\le C.
\end{equation}
The second estimate follows from Proposition~\ref{prop:normalized} with $p_0=p$ and the first bound in \eqref{eq:Nr}. In particular, the $L^{q_d}$ bound is uniform in $r$ and in the possibly unbounded coefficient $\lambda_r$.

\emph{Step 2. Convergence of the normalized density.}
By \eqref{eq:tangent}, with $p'=p/(p-1)$, we have
\begin{equation}\label{eq:strong-cr}
 \|c_r-c_\sharp\|_{L^{p'}(Q_1^{\Omega_r})}\longrightarrow0.
\end{equation}
Fix $0<\delta<1/8$. By Lemma~\ref{lem:geometry}, choose $0\le\eta_r\le1$ such that $\eta_r=1$ on $B_{1/2}\cap\Omega_r$, $\operatorname{supp}\eta_r\subset B_{3/4}$, $\partial_\nu\eta_r=0$, and $\|\Delta\eta_r\|_\infty\le C_\Omega$. Take $0\le\theta\le1$ in $C_c^\infty(-1,0)$ with $\theta=1$ on $[-1/4,-\delta]$, and set $\varphi(s,y)=\theta(s)\eta_r(y)$. Then $\varphi=1$ on $(-1/4,-\delta)\times(B_{1/2}\cap\Omega_r)$ and $\partial_\nu\varphi=0$ on the physical boundary. Moreover,
\begin{align}
\iint_{Q_1^{\Omega_r}}(\partial_s\varphi+\Delta\varphi)
&=\left(\int_{-1}^0\theta'(s)\,\dd s\right)\left(\int_{\Omega_r}\eta_r\,\dd y\right)
+\left(\int_{-1}^0\theta(s)\,\dd s\right)\left(\int_{\Omega_r}\Delta\eta_r\,\dd y\right)=0,
\label{eq:phi-zero}
\end{align}
because $\theta$ is compactly supported in $(-1,0)$ and $\int_{\Omega_r}\Delta\eta_r\,\dd y=\int_{\partial\Omega_r}\partial_\nu\eta_r\,\dd S=0$.

We first show that the consumption term vanishes. Multiplying the signal equation in \eqref{eq:normalized-system} by $\varphi$ and integrating by parts in time and space, we obtain
\begin{align}
\lambda_r\iint_{Q_1^{\Omega_r}}N_rc_r\varphi
&=-\iint_{Q_1^{\Omega_r}}(\partial_sc_r-\Delta c_r)\varphi=\iint_{Q_1^{\Omega_r}}c_r(\partial_s\varphi+\Delta\varphi)=\iint_{Q_1^{\Omega_r}}(c_r-c_\sharp)(\partial_s\varphi+\Delta\varphi),
\label{eq:weak-product-identity}
\end{align}
where the boundary terms vanish by $\partial_\nu c_r=\partial_\nu\varphi=0$, the time boundary terms vanish by $\varphi=0$ near $s=-1,0$, and the last equality follows from \eqref{eq:phi-zero}. Since $\|\partial_s\varphi+\Delta\varphi\|_{L^\infty(Q_1^{\Omega_r})}\le C_{\delta,\Omega}$, \eqref{eq:strong-cr} gives
\begin{align}
0\le\lambda_r\iint_{Q_1^{\Omega_r}}N_rc_r\varphi
&\le C_{\delta,\Omega}\|c_r-c_\sharp\|_{L^1(Q_1^{\Omega_r})}\longrightarrow0.
\label{eq:weak-product}
\end{align}

Next, by \eqref{eq:Nr} and \eqref{eq:strong-cr}, H\"older's inequality yields
\begin{equation}\label{eq:product-error}
\left|\iint_{Q_1^{\Omega_r}}N_r(c_r-c_\sharp)\varphi\right|
\le\|N_r\|_{L^p(Q_1^{\Omega_r})}\|c_r-c_\sharp\|_{L^{p'}(Q_1^{\Omega_r})}
\longrightarrow0.
\end{equation}
Since $\lambda_r\ge1$ and $N_rc_r\varphi\ge0$, \eqref{eq:weak-product} implies
\[
0\le\iint_{Q_1^{\Omega_r}}N_rc_r\varphi
\le\lambda_r\iint_{Q_1^{\Omega_r}}N_rc_r\varphi\longrightarrow0.
\]
Combining this with \eqref{eq:product-error}, we conclude that
\begin{equation}\label{eq:weighted-N}
0\le c_\sharp\iint_{Q_1^{\Omega_r}}N_r\varphi
=\iint_{Q_1^{\Omega_r}}N_rc_r\varphi-\iint_{Q_1^{\Omega_r}}N_r(c_r-c_\sharp)\varphi
\longrightarrow0.
\end{equation}
Since $c_\sharp>0$, it follows that
\begin{align}\label{eq:N psi limit}
    \iint_{Q_1^{\Omega_r}}N_r\varphi\longrightarrow0
\qquad\text{for each fixed }\delta>0.
\end{align}

It remains to control the terminal time strip $(-\delta,0)\times(B_{1/2}\cap\Omega_r)$, where $\varphi$ need not equal one. Since $\varphi=1$ on $(-1/4,-\delta)\times(B_{1/2}\cap\Omega_r)$, nonnegativity of $N_r$ and H\"older's inequality give
\begin{align}
\iint_{Q_{1/2}^{\Omega_r}}N_r
&\le\iint_{Q_1^{\Omega_r}}N_r\varphi+\iint_{(-\delta,0)\times(B_{1/2}\cap\Omega_r)}N_r\notag\\
&\le\iint_{Q_1^{\Omega_r}}N_r\varphi
+\left(\delta|B_{1/2}|\right)^{1/p'}\|N_r\|_{L^p(Q_1^{\Omega_r})}\notag\\
&\le\iint_{Q_1^{\Omega_r}}N_r\varphi+\left(\delta|B_{1/2}|\right)^{1/p'},
\label{eq:normalized-L1}
\end{align}
where we used $\|N_r\|_{L^p(Q_1^{\Omega_r})}\le1$ from \eqref{eq:Nr}. Taking $r\downarrow0$ in \eqref{eq:normalized-L1} and using \eqref{eq:N psi limit}, we obtain
\[
\limsup_{r\downarrow0}\|N_r\|_{L^1(Q_{1/2}^{\Omega_r})}
\le\left(\delta|B_{1/2}|\right)^{1/p'}.
\]
Finally, letting $\delta\downarrow0$ proves
\begin{equation}\label{eq:normalized-L1-limit}
\|N_r\|_{L^1(Q_{1/2}^{\Omega_r})}\longrightarrow0.
\end{equation}

\emph{Step 3. Decay of the density quantity.}
By the exponent relation in \eqref{eq:exponents}, $1/p=1/2+1/(2q_d)$. Thus, interpolation between $L^1$ and $L^{q_d}$, together with \eqref{eq:Nr} and \eqref{eq:normalized-L1-limit}, gives
\[
 \|N_r\|_{L^p(Q_{1/2}^{\Omega_r})}\le\|N_r\|_{L^1(Q_{1/2}^{\Omega_r})}^{1/2}\|N_r\|_{L^{q_d}(Q_{1/2}^{\Omega_r})}^{1/2}\longrightarrow0.
\]
Undoing the normalization and using \eqref{eq:scale}, we obtain
\begin{equation}\label{eq:ratio}
 \frac{\mathcal A(r/2;T,x_0)}{\max\{1,\mathcal A(r;T,x_0)\}}=2^\gamma\iint_{Q_{1/2}^{\Omega_r}}N_r^p\longrightarrow0.
\end{equation}
Choose $r_0>0$ sufficiently small such that the ratio in \eqref{eq:ratio} is at most $1/2$ for every $0<r\le r_0$. Set $r_j=2^{-j}r_0$ and $A_j=\mathcal A(r_j;T,x_0)$. Then
\[
 A_{j+1}\le\frac12\max\{1,A_j\}.
\]
By induction,
\[
 A_j\le\max\{1,2^{-j}A_0\}\le\max\{1,A_0\},\qquad j\ge0.
\]
Consequently, applying \eqref{eq:ratio} at $r=r_j$ gives
\begin{align}
0\le A_{j+1}
\le\max\{1,A_0\}\frac{A_{j+1}}{\max\{1,A_j\}}
\longrightarrow0.
\end{align}
Hence $A_j\to0$. For $r_{j+1}\le r\le r_j$, the inclusion $Q_r^\Omega(T,x_0)\subset Q_{r_j}^\Omega(T,x_0)$ gives
\[
 \mathcal A(r;T,x_0)\le\left(\frac{r_j}{r}\right)^\gamma A_j\le2^\gamma A_j\longrightarrow0.
\]
This proves the proposition.
\end{proof}

\subsection{Zero terminal signal}

\begin{lemma}\label{lem:small-signal}
Fix $s>1$ and $k>0$ with $k^2>s/4$. Write $Q_R=Q_R^\Omega(T,x_0)$ and suppose that $n>0$, $R\le r_g$, $T-R^2>0$, and $0\le c\le\pi/(4k)$ on $Q_R$. Then, for every $0<R'<R$,
\begin{equation}\label{eq:gain}
 \iint_{Q_{R'}}n^{sq_d}\le C_{d,s,k,R,R',\Omega}\left(\iint_{Q_R}n^s\right)^{q_d}.
\end{equation}
\end{lemma}

\begin{proof}
For unit diffusion and sensitivity, the weight below at $k^2=s/4$
agrees with that of Baghaei--Khelghati~\cite[Lemma~2.3]{BaghaeiKhelghati2017}.
The choice $s=19/12$ and $k=1$ was used in
\cite[Proposition~5.2]{SWY}. Here, let
\[
 \phi(c)=(\cos(kc))^{-(s-1)},\qquad b_s=\frac12-k\tan(kc),\qquad \delta_s=(s-1)\left(k^2-\frac s4\right)>0.
\]
Then $1\le\phi\le2^{(s-1)/2}$, $\phi'\ge0$, and $|b_s|\le1/2+k$. Writing $w=\phi'/\phi=(s-1)k\tan(kc)$, where $w'$ denotes differentiation with respect to $c$, we have
\[
 w'-\frac{w^2}{s-1}-\frac{s(s-1)}4=\delta_s.
\]
Multiplying $\eqref{eq:system}_1$ by $sn^{s-1}\phi(c)$ and using the chain rule yields
\begin{equation}\label{eq:weight-density}
 \phi(c)(\partial_t-\Delta)n^s=-sn^s\phi\Delta c-sn^{s-1}\phi\,\nabla n\cdot\nabla c-s(s-1)n^{s-2}\phi|\nabla n|^2.
\end{equation}
Next, multiplying $\eqref{eq:system}_2$ by $n^s\phi'(c)$ and using $\Delta\phi(c)=\phi'(c)\Delta c+\phi''(c)|\nabla c|^2$, we obtain
\begin{equation}\label{eq:weight-signal}
 n^s(\partial_t-\Delta)\phi(c)=-n^{s+1}c\phi'(c)-n^s\phi''(c)|\nabla c|^2.
\end{equation}
Adding \eqref{eq:weight-density} and \eqref{eq:weight-signal}, and using the product rule, gives
\begin{align*}
 (\partial_t-\Delta)(n^s\phi(c))
 ={}&-sn^s\phi\Delta c-sn^{s-1}\phi\,\nabla n\cdot\nabla c-s(s-1)n^{s-2}\phi|\nabla n|^2\\
 &-2sn^{s-1}\phi'\nabla n\cdot\nabla c-n^s\phi''|\nabla c|^2-n^{s+1}c\phi'.
\end{align*}
For the Laplacian of the signal, we use
\[
 -sn^s\phi\Delta c=-\nabla\cdot(sn^s\phi\nabla c)+s^2n^{s-1}\phi\nabla n\cdot\nabla c+sn^s\phi'|\nabla c|^2.
\]
The resulting coefficients of $n^{s-2}|\nabla n|^2$, $n^{s-1}\nabla n\cdot\nabla c$, and $n^s|\nabla c|^2$ are respectively $-s(s-1)\phi$, $s((s-1)\phi-2\phi')$, and $s\phi'-\phi''$. By the definitions of $b_s$ and $\delta_s$,
\[
 s((s-1)\phi-2\phi')=2s(s-1)\phi b_s,\qquad \phi''-s\phi'-s(s-1)\phi b_s^2=\delta_s\phi.
\]
Completing the square, we obtain
\begin{equation}\label{eq:weight}
 (\partial_t-\Delta)(n^s\phi)+s(s-1)\phi n^{s-2}|\nabla n-b_sn\nabla c|^2+\delta_s\phi n^s|\nabla c|^2+n^{s+1}c\phi'=-\nabla\cdot(sn^s\phi\nabla c).
\end{equation}

Let $R''=(R+R')/2$. By Lemma~\ref{lem:geometry}, choose $0\le\eta\le1$ such that $\eta=1$ on $B_{R''}(x_0)\cap\Omega$, $\operatorname{supp}\eta\subset B_R(x_0)$, $\partial_\nu\eta=0$, and $|\nabla\eta|+|\Delta\eta|\le C_{R,R',\Omega}$. Choose a smooth nondecreasing $0\le\theta\le1$ such that $\theta=0$ near $T-R^2$ and $\theta=1$ for $t\ge T-(R'')^2$, and set $\psi=\theta\eta^2$. Then $\psi=1$ on $Q_{R''}$ and $\partial_\nu\psi=0$.
By the Neumann conditions,
\[
\partial_\nu(n^s\phi(c))=sn^{s-1}\phi(c)\partial_\nu n+n^s\phi'(c)\partial_\nu c=0,\qquad n^s\phi(c)\partial_\nu c=0.
\]
Thus, all spatial boundary terms vanish. Multiplying \eqref{eq:weight} by $\psi$ and integrating over $(T-R^2,\tau)\times\Omega$, we obtain
\begin{align}
 &\int_\Omega(\psi n^s\phi)(\tau)+s(s-1)\iint\psi\phi n^{s-2}|\nabla n-b_sn\nabla c|^2+\delta_s\iint\psi\phi n^s|\nabla c|^2+\iint\psi n^{s+1}c\phi'\notag\\
 &=\iint n^s\phi(\psi_t+\Delta\psi)+s\iint n^s\phi\nabla c\cdot\nabla\psi.
 \label{eq:weighted-test}
\end{align}
Here the lower time-slice vanishes since $\psi=0$ near $t=T-R^2$. Since $\phi$ and the cutoff derivatives are bounded, using $\nabla\psi=2\theta\eta\nabla\eta$ and Young's inequality gives
\begin{align}
\left|\iint n^s\phi(\psi_t+\Delta\psi)\right|&\le C\iint_{Q_R}n^s,\notag\\
s\left|\iint n^s\phi\nabla c\cdot\nabla\psi\right|
&\le\frac{\delta_s}{2}\iint\psi\phi n^s|\nabla c|^2+C\iint_{Q_R}n^s.
\label{eq:weighted-errors}
\end{align}
Since $c\ge0$ and $\phi'\ge0$, the consumption term is nonnegative. Absorbing the first term in \eqref{eq:weighted-errors} into \eqref{eq:weighted-test}, we obtain
\begin{align}
 &\int_\Omega(\psi n^s\phi)(\tau)+s(s-1)\iint\psi\phi n^{s-2}|\nabla n-b_sn\nabla c|^2+\frac{\delta_s}{2}\iint\psi\phi n^s|\nabla c|^2\le C\iint_{Q_R}n^s.
 \label{eq:weighted-absorbed}
\end{align}
Moreover, since $|b_s|\le\frac12+k$,
\[
|\nabla n^{s/2}|^2\le\frac{s^2}{2}n^{s-2}|\nabla n-b_sn\nabla c|^2+\frac{s^2}{2}\left(\frac12+k\right)^2n^s|\nabla c|^2.
\]
Using $\phi\ge1$ and $\delta_s>0$, we conclude that, for some $a_{s,k}>0$,
\begin{equation}\label{eq:weighted-final}
\int_\Omega(\psi n^s\phi)(\tau)+a_{s,k}\iint_{Q_R\cap\{t<\tau\}}\psi\left(|\nabla n^{s/2}|^2+n^s|\nabla c|^2\right)\le C\iint_{Q_R}n^s.
\end{equation}
Since $\psi=1$ on $Q_{R''}$ and $\phi\ge1$, discarding the nonnegative terms in \eqref{eq:weighted-final}, taking the supremum in the time-slice estimate, and letting $\tau\uparrow T$ in the dissipation estimate, we obtain
\begin{align}
&\sup_{T-(R'')^2<\tau<T}\int_{\Omega\cap B_{R''}(x_0)}n^s(\tau)
+\iint_{Q_{R''}}\left(|\nabla n^{s/2}|^2+n^s|\nabla c|^2\right)\le C\iint_{Q_R}n^s.
\label{eq:weight-slice-diss}
\end{align}

Choose $0\le\xi\le1$ such that $\xi=1$ on $B_{R'}(x_0)\cap\Omega$, $\operatorname{supp}\xi\subset B_{R''}(x_0)$, and $|\nabla\xi|\le C_{R,R',\Omega}$. Applying the spatial Gagliardo--Nirenberg inequality to $f=\xi n^{s/2}$ and using $2q_d=2+4/d$, we obtain
\[
\begin{aligned}
\int_{B_{R'}\cap\Omega}n^{sq_d}
&\le C\left(\int_{B_{R''}\cap\Omega}n^s\right)^{2/d}
\left(\int_\Omega|\nabla(\xi n^{s/2})|^2+\int_\Omega|\xi n^{s/2}|^2\right)\\
&\le C\left(\int_{B_{R''}\cap\Omega}n^s\right)^{2/d}
\int_{B_{R''}\cap\Omega}\left(|\nabla n^{s/2}|^2+(1+\|\nabla\xi\|_\infty^2)n^s\right).
\end{aligned}
\]
Integrating in time and using \eqref{eq:weight-slice-diss}, we obtain
\begin{align*}
\iint_{Q_{R'}}n^{sq_d}
&\le C\left(\sup_{T-(R'')^2<t<T}\int_{\Omega\cap B_{R''}(x_0)}n^s(t)\right)^{2/d}\times\iint_{Q_{R''}}\left(|\nabla n^{s/2}|^2+(1+\|\nabla\xi\|_\infty^2)n^s\right)\notag\\
&\le C\left(\iint_{Q_R}n^s\right)^{2/d}\iint_{Q_R}n^s\notag\\
&=C\left(\iint_{Q_R}n^s\right)^{1+2/d}
=C\left(\iint_{Q_R}n^s\right)^{q_d}.
\end{align*}
This proves \eqref{eq:gain}.
\end{proof}

\begin{proposition}\label{prop:zero}
If $c_*(T,x_0)=0$, then $\lim_{r\downarrow0}\mathcal A(r;T,x_0)=0$.
\end{proposition}

\begin{proof}
Let $\sigma_j=q_d^{j+1}$. Choose an integer $J\ge0$ such that $P:=\sigma_J>(d+2)/2$, and fix $k=\sqrt{P+1}$. Then
\[
k^2=P+1>\frac{\sigma_j}{4},\qquad 0\le j<J.
\]
Since $c_*(T,x_0)=0$, Proposition~\ref{prop:terminal} allows us to choose $0<R<\min\{r_g,\sqrt{T/2}\}$ sufficiently small such that
\[
0\le c\le\frac{\pi}{4k}\qquad\text{on }Q_R^\Omega(T,x_0).
\]
Set $R_j=R(1/2+2^{-j-1})$ for $0\le j\le J$. Then
\[
R=R_0>R_1>\cdots>R_J>\frac R2.
\]
By \eqref{eq:nq}, $n\in L^{\sigma_0}(Q_{R_0})$. Moreover, $k^2>\sigma_j/4$ and the small-signal condition holds on each $Q_{R_j}$. Thus, applying Lemma~\ref{lem:small-signal} successively with $s=\sigma_j$ and radii $R_j>R_{j+1}$, we obtain
\[
\iint_{Q_{R_{j+1}}}n^{\sigma_{j+1}}
\le C_j\left(\iint_{Q_{R_j}}n^{\sigma_j}\right)^{q_d},
\qquad 0\le j<J.
\]
Consequently, since the number of iterations is finite,
\[
\iint_{Q_{R_J}}n^P<\infty.
\]
For $J=0$, this follows directly from \eqref{eq:nq}.

Now, for $0<r<R_J$, we have $Q_r^\Omega(T,x_0)\subset Q_{R_J}$. By H\"older's inequality and the volume bound $|Q_r^\Omega(T,x_0)|\le Cr^{d+2}$, we obtain
\begin{align}
\mathcal A(r;T,x_0)
&\le r^{-\gamma}\left(\iint_{Q_r^\Omega(T,x_0)}n^P\right)^{p/P}|Q_r^\Omega(T,x_0)|^{1-p/P}\notag\\
&\le C\|n\|_{L^P(Q_{R_J})}^p r^{-\gamma+(d+2)(1-p/P)}\notag\\
&=C\|n\|_{L^P(Q_{R_J})}^p r^{p(2-(d+2)/P)}
\longrightarrow0,
\label{eq:zero-decay}
\end{align}
where we used $\gamma=d+2-2p$ and $P>(d+2)/2$. This completes the proof.
\end{proof}

\section{Global continuation and strong regularity}\label{sec:global}
In this section, we prove Theorem~\ref{thm:main} and Corollary~\ref{cor:strong}.

\begin{proof}[Proof of Theorem~\ref{thm:main}]
Let $(n,c)$ be the solution given by Lemma~\ref{lem:local}, and let $T_{\max}$ denote its maximal existence time. Suppose that $T=T_{\max}<\infty$. When $n_0\equiv0$ or $c_0\equiv0$ the
Neumann heat evolution gives \eqref{eq:main-bound} directly. Otherwise,
for each $x\in\overline\Omega$, \eqref{eq:cstar} and Propositions~\ref{prop:positive}
and~\ref{prop:zero} give
\[
 \lim_{R\downarrow0}\mathcal A(R;T,x)=0 .
\]
Choose $0<R_x\le\min\{r_*,\sqrt{T/2}\}$ such that
$\mathcal A(R_x;T,x)\le\varepsilon_*$. Then, applying \eqref{eq:criterion}, we have
\begin{equation}\label{eq:cover-local}
 \sup_{Q_{R_x/2}^{\Omega}(T,x)}(n+|\nabla c|^2)\le C R_x^{-2}.
\end{equation}
By compactness, there are $x_1,\ldots,x_J\in\overline\Omega$ such that,
with $R_i=R_{x_i}$ and $\sigma=\min_i R_i^2/16$,
\[
 \overline\Omega\subset\bigcup_{i=1}^JB_{R_i/4}(x_i),\qquad
 (T-\sigma,T)\times\Omega\subset\bigcup_{i=1}^JQ_{R_i/2}^\Omega(T,x_i).
\]
By \eqref{eq:cover-local} and $0\le c\le A$, we have
\[
 \limsup_{t\uparrow T}\bigl(\|n(t)\|_\infty+\|c(t)\|_{C^1}\bigr)
 \le A+C\max_{1\le i\le J}(R_i^{-2}+R_i^{-1})<\infty .
\]
This contradicts \eqref{eq:continuation}, so $T_{\max}=\infty$.
Uniqueness follows from Lemma~\ref{lem:local}. Now fix any $0<T<\infty$. Continuity into
$C(\overline\Omega)\times C^1(\overline\Omega)$ on $[0,T]$ gives
\eqref{eq:main-bound}.
\end{proof}

\begin{proof}[Proof of Corollary~\ref{cor:strong}]
Fix $0<\tau<T$ and $0<\ell<\min(1,\tau/4)$. By Theorem~\ref{thm:main}, for each $f\in\{n,c\}$, the functions
$f$, $\nabla f$, $\nabla^2 f$, and $\partial_t f$ are continuous
on $[\tau/2,T+1]\times\overline\Omega$ and hence bounded there.
Write $\delta_\ell f(t)=(f(t+\ell)-f(t))/\ell$. For $f\in\{n,c\}$ and $\tau/2\le t\le T$, we have
\[
 \|\delta_\ell f(t)\|_\infty
 \le \frac{1}{\ell}\int_t^{t+\ell}\|\partial_s f(s)\|_\infty\dd s
 \le \sup_{\tau/2\le s\le T+1}\|\partial_s f(s)\|_\infty .
\]
Thus the bound is independent of $\ell$. Moreover,
$\partial_\nu\delta_\ell f=\delta_\ell(\partial_\nu f)=0$
on $\partial\Omega$. Applying $\delta_\ell$ to $\eqref{eq:system}_2$, we obtain
\[
 (\partial_t-\Delta)\delta_\ell c
 =-\delta_\ell(nc)
 =-c(t+\ell)\delta_\ell n-n(t)\delta_\ell c .
\]
Testing with $\delta_\ell c$ and integrating by parts over $\Omega$,
we obtain
\[
 \frac{1}{2}\frac{\mathrm d}{\mathrm dt}\|\delta_\ell c\|_2^2
 +\|\nabla\delta_\ell c\|_2^2
 +\int_\Omega n(t)|\delta_\ell c|^2\dd x
 =-\int_\Omega c(t+\ell)\,\delta_\ell n\,\delta_\ell c\dd x .
\]
Integrating the identity above over $(\tau/2,T)$ and using
$n\ge0$ and $0\le c\le\|c_0\|_\infty$, we obtain
\begin{equation}\label{eq:strong-signal}
\begin{aligned}
 \int_{\tau/2}^{T}\|\nabla\delta_\ell c(t)\|_2^2\dd t
 &\le \frac{1}{2}\|\delta_\ell c(\tau/2)\|_2^2
 +\int_{\tau/2}^{T}\!\!\int_\Omega
   |c(t+\ell)\,\delta_\ell n(t)\,\delta_\ell c(t)|\dd x\dd t \\
 &\le \frac{|\Omega|}{2}\|\delta_\ell c(\tau/2)\|_\infty^2
 +|\Omega|\,\|c_0\|_\infty
   \int_{\tau/2}^{T}
   \|\delta_\ell n(t)\|_\infty\,\|\delta_\ell c(t)\|_\infty\dd t
 \le C,
\end{aligned}
\end{equation}
where the constant $C$ is independent of $\ell$ by the uniform bounds
for $\delta_\ell n$ and $\delta_\ell c$.

Applying $\delta_\ell$ to $\eqref{eq:system}_1$,
we obtain
\[
 (\partial_t-\Delta)\delta_\ell n
 =-\nabla\cdot\bigl(\delta_\ell n\,\nabla c(t+\ell)
                     +n(t)\nabla\delta_\ell c\bigr).
\]
Testing with $\delta_\ell n$ and using the homogeneous Neumann
boundary conditions, we have
\[
\begin{aligned}
 \frac{1}{2}\frac{\mathrm d}{\mathrm dt}\|\delta_\ell n\|_2^2
 +\|\nabla\delta_\ell n\|_2^2
 &=\int_\Omega
   \bigl(\delta_\ell n\,\nabla c(t+\ell)+n(t)\nabla\delta_\ell c\bigr)
   \cdot\nabla\delta_\ell n\dd x \\
 &\le \bigl(\|\nabla c(t+\ell)\|_\infty\|\delta_\ell n\|_2
           +\|n(t)\|_\infty\|\nabla\delta_\ell c\|_2\bigr)
           \|\nabla\delta_\ell n\|_2 \\
 &\le \frac{1}{2}\|\nabla\delta_\ell n\|_2^2
      +C\bigl(\|\delta_\ell n\|_2^2+\|\nabla\delta_\ell c\|_2^2\bigr),
\end{aligned}
\]
where we used Young's inequality and the uniform bounds for $n$
and $\nabla c$. Then, by absorbing the gradient term and integrating over
$(\tau/2,T)$, we obtain
\begin{align} \label{eq:strong-cell}
     \int_{\tau/2}^{T}\|\nabla\delta_\ell n(t)\|_2^2\dd t
 \le \|\delta_\ell n(\tau/2)\|_2^2
 +C\int_{\tau/2}^{T}
   \bigl(\|\delta_\ell n(t)\|_2^2
        +\|\nabla\delta_\ell c(t)\|_2^2\bigr)\dd t
 \le C ,
\end{align}
where the last inequality follows from \eqref{eq:strong-signal}
and the uniform $L^\infty$ bound for $\delta_\ell n$.
For each $f\in\{n,c\}$, \eqref{eq:strong-signal} and \eqref{eq:strong-cell} give
\[
 \int_\tau^T\|\delta_\ell f(t)\|_{H^1(\Omega)}^2\dd t\le C
\]
with $C$ independent of $\ell$. By continuity of $f_t$ and
$\delta_\ell f(t)=\int_0^1 f_t(t+\theta\ell)\dd\theta$, we have
$\delta_\ell f\to f_t$ uniformly on $[\tau,T]\times\overline\Omega$.
It follows by weak compactness in $L^2(\tau,T;H^1(\Omega))$ that
\[
 n_t,c_t\in L^2(\tau,T;H^1(\Omega)).
\]
By \eqref{eq:system}, we have 
\[
 \Delta c=c_t+nc, \quad \Delta n=n_t+\nabla n\cdot\nabla c+n(c_t+nc).
\]
Then, using the uniform $W^{2,\infty}(\Omega)$ bounds for $n$ and $c$
on $[\tau,T]$, we obtain
\[
 \|\Delta c(t)\|_{H^1}+\|\Delta n(t)\|_{H^1}
 \le C\bigl(1+\|c_t(t)\|_{H^1}+\|n_t(t)\|_{H^1}\bigr)
\]
for almost every $t\in(\tau,T)$. Hence
$\Delta n,\Delta c\in L^2(\tau,T;H^1(\Omega))$. For $f\in\{n,c\}$, the homogeneous Neumann condition gives the
elliptic estimate
\[
 \|f(t)\|_{H^3(\Omega)}
 \le C_\Omega\bigl(\|\Delta f(t)\|_{H^1(\Omega)}
                  +\|f(t)\|_{H^1(\Omega)}\bigr),
\]
which implies
$n,c\in L^2(\tau,T;H^3(\Omega))$. The uniform $W^{2,\infty}(\Omega)$
bounds also give $n,c\in L^\infty(\tau,T;H^2(\Omega))$.

For smooth compatible data, Theorem~\ref{thm:main} gives smoothness
for $t>0$. Finally, iterating \eqref{eq:difference} as in the proof
of Lemma~\ref{lem:local} gives continuous dependence on the initial
data in $C(\overline\Omega)\times C^1(\overline\Omega)$, uniformly
on $[0,T]$.
\end{proof}

\appendix
\section{Local solvability and the continuation criterion}\label{app:local}
We record the local construction and the continuation criterion
used in Section~\ref{sec:global}.
The Neumann semigroup gives a lifespan controlled by the
$C(\overline\Omega)\times C^1(\overline\Omega)$ norm of the data,
as well as uniqueness and continuous dependence in that norm.

Let $C^1_N=\{f\in C^1(\overline\Omega):\partial_\nu f=0\}$, equipped
with $\|f\|_{C^1}=\|f\|_\infty+\|\nabla f\|_\infty$. For data
$(n_*,c_*)\in C(\overline\Omega)\times C^1_N$ at a restart time, translate
that time to zero and use \eqref{eq:mild} with $(n_0,c_0)$ replaced by
$(n_*,c_*)$. The divergence in the first integral is given by
\eqref{eq:kernel-divergence}.

\begin{lemma}\label{lem:local}
Under \eqref{eq:data} there is a unique maximal classical solution on
$[0,T_{\max})$. It satisfies \eqref{eq:mild} and
\[
 \int_\Omega n(t)=\int_\Omega n_0,\qquad n(t)\ge0,\qquad
 0\le c(t)\le\|c_0\|_\infty .
\]
If $n_0\not\equiv0$, then $n>0$ on $\overline\Omega$ for $t>0$.
For initial data in $C(\overline\Omega)\times C^1_N$ the mild lifespan
has a positive lower bound depending only on the norm of the data and
$\Omega$. In particular,
\begin{equation}\label{eq:continuation}
 T_{\max}<\infty\quad\Longrightarrow\quad
 \limsup_{t\uparrow T_{\max}}(\|n(t)\|_\infty+\|c(t)\|_{C^1})=\infty .
\end{equation}
\end{lemma}
\begin{proof}
\emph{Local construction.}
For $0<t\le1$, integrating \eqref{eq:kernel} and using symmetry gives
\[
 \|e^{t\Delta_N}f\|_\infty\le\|f\|_\infty,\qquad
 \|\nabla e^{t\Delta_N}f\|_\infty+\|e^{t\Delta_N}\nabla\cdot g\|_\infty
 \le C_\Omega t^{-1/2}(\|f\|_\infty+\|g\|_\infty).
\]
Also $e^{t\Delta_N}$ is bounded and strongly continuous on $C^1_N$ for
$0\le t\le1$. For boundedness, subtract $f(x)$ inside the gradient
kernel integral, using $e^{t\Delta_N}1=1$. On a smooth bounded domain
$|f(y)-f(x)|\le C_\Omega\|f\|_{C^1}|x-y|$ by a $C^1$ extension, and
integration of \eqref{eq:kernel} gives the bound. For smooth Neumann data,
$e^{t\Delta_N}f-f=\int_0^t e^{s\Delta_N}\Delta f\dd s$ gives convergence in $C^1$ with
error at most $C(t+\sqrt t)\|\Delta f\|_\infty$. Smooth Neumann functions
are dense in $C^1_N$: localize in normal coordinates with cutoffs
constant along the normal near the boundary, extend evenly in the normal
coordinate and mollify with an even kernel. The zero normal derivative
makes the even extension $C^1$. The uniform operator bound now gives
strong continuity for every $f\in C^1_N$.

For fixed initial data, denote the right side of \eqref{eq:mild} by $\Phi(U)$, $U=(n,c)$,
and take the supremum norm in
$X_\sigma=C([0,\sigma];C(\overline\Omega)\times C^1_N)$.
For $\sigma\le1$ and $\|U\|,\|\widetilde U\|\le R$ the kernel estimates give
\begin{align}
 \|\Phi(U)\|_{X_\sigma}&\le C_0(\|n_*\|_\infty+\|c_*\|_{C^1})
                   +C_1(\sigma+\sqrt\sigma)R^2, \notag\\
 \|\Phi(U)-\Phi(\widetilde U)\|_{X_\sigma}
 &\le C_2R(\sigma+\sqrt\sigma)\|U-\widetilde U\|_{X_\sigma}.
 \label{eq:difference}
\end{align}
Indeed, $n\nabla c-\tilde n\nabla\tilde c=(n-\tilde n)\nabla c+
\tilde n\nabla(c-\tilde c)$ and $nc-\tilde n\tilde c=(n-\tilde n)c+
\tilde n(c-\tilde c)$. Integrating $(t-s)^{-1/2}$ costs $2\sqrt t$.
Both integrals in \eqref{eq:mild} vanish at zero in the indicated norms.
For continuity at positive time separate the last $\epsilon$ of the
integral, bounded by $C(\epsilon+\sqrt\epsilon)R^2$, and use continuity
of the positive-time kernel on the earlier interval. The signal convolution
has zero normal derivative. Thus $\Phi$ maps $X_\sigma$ into itself.

Take $B_*=\|n_*\|_\infty+\|c_*\|_{C^1}$ and $R=2C_0(1+B_*)$,
increasing $C_0$ to at least one. Choose $\sigma=\sigma(B_*,\Omega)>0$
so that $\max(C_1,C_2)(\sigma+\sqrt\sigma)R\le1/2$.
Equation \eqref{eq:difference} and the contraction principle give
existence and Lipschitz dependence on the data in a common ball.
Subdivision gives uniqueness among all mild solutions on their common
interval of existence.

\emph{Regularity and signs.}
On a compact positive-time strip the source $nc$ and the flux $n\nabla c$
are bounded. Apply the Neumann $W^{2,1}_u$ estimate with a time cutoff
to the signal equation for $u>d+2$. Parabolic embedding gives H\"older
continuity of $\nabla c$. Boundary H\"older estimates for the heat
equation with bounded divergence-form forcing and zero normal flux give
$n\in C^{\beta,\beta/2}$ on a smaller strip, for some $\beta>0$.
Hence $nc\in C^{\beta,\beta/2}$. Applying the Neumann Schauder estimate
first to $c$ and then to
\[
 n_t-\Delta n+\nabla c\cdot\nabla n+(\Delta c)n=0
\]
gives $c,n\in C^{2+\beta,1+\beta/2}$ on compact positive-time strips,
decreasing $\beta$ if necessary. These linear estimates follow from
\cite{LSU,Lunardi}. For \eqref{eq:data}, the compatible initial-boundary
Schauder theory gives classical regularity at the initial time.

Test the density equation with $-n_-$, where $n_-=\max(-n,0)$.
Since the normal flux vanishes, integration by parts gives
\[
 \tfrac12\tfrac{\mathrm d}{\mathrm dt}\|n_-\|_2^2+\|\nabla n_-\|_2^2
 =\int_\Omega n_-\nabla c\cdot\nabla n_- .
\]
The right side is at most $\tfrac12\|\nabla n_-\|_2^2+
\tfrac12\|\nabla c\|_\infty^2\|n_-\|_2^2$.
Absorb the first term and multiply by two to obtain
\[
 \frac{d}{dt}\|n_-\|_2^2+\|\nabla n_-\|_2^2
 \le\|\nabla c\|_\infty^2\|n_-\|_2^2 .
\]
Integration starting at a positive time and continuity at zero give
$n\ge0$. The comparison principle for $c_t-\Delta c+nc=0$ then gives
$0\le c\le\|c_0\|_\infty$. Integrating the first equation gives
$\frac{\mathrm d}{\mathrm dt}\int_\Omega n=0$. If this mass is positive, the strong maximum
principle and the boundary point lemma for the linear density equation
on positive-time strips imply $n>0$ up to the Neumann boundary.

\emph{Continuation and dependence on the data.}
If the norm in \eqref{eq:continuation} stays bounded near a finite
$T_{\max}$, the contraction construction provides a common time
$\sigma>0$ for all restarts there. Starting at
$t_*\in(T_{\max}-\sigma/2,T_{\max})$ and using uniqueness extends the
classical solution beyond $T_{\max}$. This proves \eqref{eq:continuation}.
For a solution bounded by $B$ on $[0,T]$, cover that interval by
finitely many steps of length at most $\sigma(B+1,\Omega)$. The
difference estimate for two initial data on each step has Lipschitz
constant at most $2C_0$ by absorption in \eqref{eq:difference}.
For $J$ steps, an initial difference below $(2C_0)^{-J}$ keeps the
perturbed initial norm on each step below $B+1$. Iterating \eqref{eq:difference} gives
\[
 \sup_{0\le t\le T}
 \big(\|(n-\widetilde n)(t)\|_\infty+\|(c-\widetilde c)(t)\|_{C^1}\big)
 \le (2C_0)^J\big(\|n_0-\widetilde n_0\|_\infty+
                         \|c_0-\widetilde c_0\|_{C^1}\big).
\]
\end{proof}

\section{Proofs of the Neumann estimates}\label{app:neumann}
In this appendix, we prove the geometric, heat-kernel, and parabolic estimates stated
in Section~\ref{sec:entropy}. The arguments are standard; we include
the details to track uniformity in the dilation parameter and the
center, and to verify the Neumann condition for localized tests.

\subsection{Geometric and functional estimates}\label{app:neumann-geometry}
\begin{proof}[Proof of Lemma~\ref{lem:geometry}]
Throughout the proof, $C$ depends only on $d$ and $\Omega$.

\smallskip
\noindent\textit{Step 1. Normal coordinates and the volume bound.}
Let $u^\Omega$ denote the signed distance to $\partial\Omega$, defined by
\[
u^\Omega(x)=
\begin{cases}
\operatorname{dist}(x,\partial\Omega),&x\in\Omega,\\
0,&x\in\partial\Omega,\\
-\operatorname{dist}(x,\partial\Omega),&x\in\mathbb R^d\setminus\overline\Omega.
\end{cases}
\]
By the tubular neighborhood theorem \cite[Theorem~6.24]{Lee}, since $\partial\Omega$ is smooth and compact, there exists $\delta>0$ such that the normal coordinate map
\[
\Phi(z,t)=z-t\nu^\Omega(z)
\]
is a diffeomorphism from $\partial\Omega\times(-\delta,\delta)$ onto $U_\delta=\{|u^\Omega|<\delta\}$. Consequently, every $x\in U_\delta$ has a unique nearest point $\pi^\Omega(x)\in\partial\Omega$, and the inverse map
\[
\Phi^{-1}(x)=\bigl(\pi^\Omega(x),u^\Omega(x)\bigr)
\]
is smooth. 
With $z=\pi^\Omega(x)$, we have $x=z-u^\Omega(x)\nu^\Omega(z)$. Differentiating it in an arbitrary direction $h\in\mathbb R^d$ gives
\begin{align}\label{eq:h-pi}
h=\partial_h\pi^\Omega(x)-\partial_hu^\Omega(x)\nu^\Omega(z)-u^\Omega(x)\partial_h(\nu^\Omega\circ\pi^\Omega)(x).
\end{align}
Due to $|\nu^\Omega\circ\pi^\Omega|^2=1$, we can derive
\[
\nu^\Omega(z)\cdot\partial_h(\nu^\Omega\circ\pi^\Omega)(x)=0.
\]
Taking the inner product of \eqref{eq:h-pi} with $\nu^\Omega(z)$ and using $\partial_h\pi^\Omega(x)\cdot\nu^\Omega(z)=0$ therefore gives
\[
h\cdot\nu^\Omega(z)=-\partial_hu^\Omega(x)=-\nabla u^\Omega(x)\cdot h.
\]
As $h\in\mathbb R^d$ is arbitrary, we conclude that
\begin{align}\label{eq:nabla-u^Omega}
\nabla u^\Omega(x)=-\nu^\Omega(z).
\end{align}

Choose $0<r_g\le1$ with $4r_g<\delta$, and let $0<r\le r_g$. The map $x\mapsto x_*+rx$ sends $\partial\Omega_r$ onto $\partial\Omega$ and multiplies distances by $r$. Thus, whenever $\operatorname{dist}(x,\partial\Omega_r)<4$,
\[
\begin{aligned}
\operatorname{dist}(x_*+rx,\partial\Omega)
&=\inf_{z\in\partial\Omega_r}|(x_*+rx)-(x_*+rz)|\\
&=\inf_{z\in\partial\Omega_r}r|x-z|
=r\operatorname{dist}(x,\partial\Omega_r)<\delta.
\end{aligned}
\]
The signed distance and the nearest point therefore satisfy
\begin{equation}\label{eq:scale264}
u^{\Omega_r}(x)=r^{-1}u^\Omega(x_*+rx),\qquad
\pi^{\Omega_r}(x)=r^{-1}\bigl(\pi^\Omega(x_*+rx)-x_*\bigr).
\end{equation}
For $x$ with $|u^{\Omega_r}(x)|<4$, set $z:=\pi^{\Omega_r}(x)\in\partial\Omega_r$ and $t:=u^{\Omega_r}(x)\in(-4,4)$. By \eqref{eq:scale264},
\[
\pi^\Omega(x_*+rx)=x_*+rz,\qquad
u^\Omega(x_*+rx)=rt.
\]
The normal representation in the original coordinates therefore gives
\[
\begin{aligned}
x_*+rx
&=\pi^\Omega(x_*+rx)-u^\Omega(x_*+rx)\nu^\Omega(\pi^\Omega(x_*+rx))\\
&=x_*+rz-rt\,\nu^\Omega(x_*+rz).
\end{aligned}
\]
Subtracting $x_*$ and dividing by $r$, and using $\nu^{\Omega_r}(z)=\nu^\Omega(x_*+rz)$, we obtain the normal coordinates
\begin{equation}\label{eq:geom-normal}
x=\Phi(z,t):=z-t\nu^{\Omega_r}(z).
\end{equation}

For $d\ge2$, fix $z\in\partial\Omega_r$ and consider the linear map $A_z:T_z\partial\Omega_r\to T_z\partial\Omega_r$ defined by $A_zX:=\nabla_X\nu^{\Omega_r}(z)$. By the symmetry of the second fundamental form, $A_z$ is self-adjoint. Hence, by the spectral theorem, there exists an orthonormal basis $e_1,\ldots,e_{d-1}$ of $T_z\partial\Omega_r$ consisting of eigenvectors of $A_z$, with corresponding eigenvalues $\kappa_i^{\Omega_r}(z)$. Thus
\[
\nabla_{e_i}\nu^{\Omega_r}(z)
=A_ze_i=\kappa_i^{\Omega_r}(z)e_i,\qquad i=1,\ldots,d-1.
\]
Differentiating $\Phi$ gives
\[
\partial_{e_i}\Phi
=\bigl(1-t\kappa_i^{\Omega_r}(z)\bigr)e_i,\qquad
\partial_t\Phi=-\nu^{\Omega_r}(z).
\]
These vectors are mutually orthogonal, so the volume Jacobian of $\Phi$ is $\prod_{i=1}^{d-1}|1-t\kappa_i^{\Omega_r}(z)|$. By \eqref{eq:geom-curvature-scaling}, for $|t|<4$ we have
\[
|t\kappa_i^{\Omega_r}(z)|
=\left|t\right|r\left|\kappa_i^\Omega(x_*+rz)\right|
\le4r_g\max_{\substack{p\in\partial\Omega\\1\le j\le d-1}}
|\kappa_j^\Omega(p)|.
\]
The maximum is finite since $\partial\Omega$ is smooth and compact. Thus, by decreasing $r_g$, one may make all $d-1$ factors uniformly close enough to one that
\begin{equation}\label{eq:geom-jacobian}
\frac12\le\prod_{i=1}^{d-1}\bigl(1-t\kappa_i^{\Omega_r}(z)\bigr)\le2,
\qquad z\in\partial\Omega_r,\quad |t|<4.
\end{equation}
For $d=1$, the empty product equals one.
From \eqref{eq:scale264}, we obtain
\[
\begin{aligned}
\nabla u^{\Omega_r}(x)
&=\nabla u^\Omega(x_*+rx),&
\nabla^2u^{\Omega_r}(x)
&=r\nabla^2u^\Omega(x_*+rx),\\
\nabla\pi^{\Omega_r}(x)
&=\nabla\pi^\Omega(x_*+rx),&
\nabla^2\pi^{\Omega_r}(x)
&=r\nabla^2\pi^\Omega(x_*+rx).
\end{aligned}
\]
For $|u^{\Omega_r}(x)|<4$, the point $x_*+rx$ lies in the compact set $\{|u^\Omega|\le4r_g\}\Subset\{|u^\Omega|<\delta\}$, where the first and second derivatives of $u^\Omega$ and $\pi^\Omega$ are bounded. By \eqref{eq:nabla-u^Omega}, it follows that
\begin{equation}\label{eq:geom-collar-derivatives}
|\nabla u^{\Omega_r}|=1,\qquad
|\nabla\pi^{\Omega_r}|\le C,\qquad
|\nabla^2u^{\Omega_r}|+|\nabla^2\pi^{\Omega_r}|\le Cr
\qquad\text{on }\{|u^{\Omega_r}|<4\},
\end{equation}
where $C$ depends only on $\Omega$.

Since $\Omega$ is a bounded Lipschitz domain, the uniform
interior cone property gives (see \cite[Appendix~A]{CK})
constants $c_\Omega,r_0>0$ such that
\[
|\Omega\cap B_\rho(x)|\ge c_\Omega\rho^d,\qquad
x\in\overline\Omega,\quad 0<\rho\le r_0.
\]
Taking $r_g\le r_0$, the scaling relation gives, for
$y\in\overline{\Omega_r}$ and $0<\rho\le1$,
\[
\begin{aligned}
|B_\rho^{\Omega_r}(y)|
&=r^{-d}|\Omega\cap B_{r\rho}(x_*+ry)|\ge c_\Omega r^{-d}(r\rho)^d
=c_\Omega\rho^d.
\end{aligned}
\]
This proves \eqref{eq:volume bound}.

\smallskip
\noindent\textit{Step 2. Construction of the Neumann cutoff.}
Fix $y\in\overline{\Omega_r}$ and $0<a<b\le2$. We first construct a cutoff on $\mathbb R^d$ and then modify it near $\partial\Omega_r$ so that it is constant along the normal lines. Choose a nonnegative $\varphi\in C_c^\infty(B_1(0))$ with $\int_{\mathbb R^d}\varphi=1$. Write $\varphi_\sigma(x)=\sigma^{-d}\varphi(x/\sigma)$ for $\sigma>0$, and let
\[
\eta_0(x)=\int_{\mathbb R^d}\varphi_{(b-a)/8}(w)
\mathbf 1_{B_{(a+b)/2}(y)}(x-w)\,dw.
\]
By the standard support properties of convolution and Young's inequality, $\eta_0$ satisfies
\begin{equation}\label{eq:geom-initial-cutoff}
\begin{gathered}
0\le\eta_0\le1,\qquad
\eta_0=1\quad\text{on }B_{a+3(b-a)/8}(y),\qquad
\operatorname{supp}\eta_0\subset\overline B_{a+5(b-a)/8}(y),\\
\|\nabla^j\eta_0\|_{L^\infty(\mathbb R^d)}
\le C(b-a)^{-j},\qquad j=1,2.
\end{gathered}
\end{equation}
Choose $\zeta\in C^\infty([0,\infty))$ with $0\le\zeta\le1$, $\zeta=1$ on $[0,1/16]$, and $\zeta=0$ on $[1/8,\infty)$. Define
\begin{equation}\label{eq:geom-neumann-cutoff}
\eta(x)=
\begin{cases}
\displaystyle
\left(1-\zeta\!\left(\frac{u^{\Omega_r}(x)}{b-a}\right)\right)\eta_0(x)
+\zeta\!\left(\frac{u^{\Omega_r}(x)}{b-a}\right)\eta_0(\pi^{\Omega_r}(x)),
&0\le u^{\Omega_r}(x)<4,\\[6pt]
\eta_0(x),&u^{\Omega_r}(x)\ge4,
\end{cases}
\qquad x\in\overline{\Omega_r}.
\end{equation}
Since $\zeta=0$ on $[1/8,\infty)$, we have
\begin{align}\label{eq:phi-x}
\eta(x)=\eta_0(x)\qquad\text{whenever }u^{\Omega_r}(x)\ge\frac{b-a}{8}.
\end{align}
Together with the smoothness of $u^{\Omega_r}$ and $\pi^{\Omega_r}$ in the tube, this gives $\eta\in C^\infty(\overline{\Omega_r})$. Moreover, since $0\le\zeta,\eta_0\le1$, we conclude that $0\le\eta\le1$ throughout $\overline{\Omega_r}$.

We now verify the Neumann boundary condition, the region where $\eta=1$, the support of $\eta$, and its derivative bounds.

First, we verify the Neumann boundary condition. For $z\in\partial\Omega_r$ and $0\le t\le(b-a)/16<4$, the point $x=z-t\nu^{\Omega_r}(z)$ satisfies $\pi^{\Omega_r}(x)=z$ and $u^{\Omega_r}(x)=t$ by \eqref{eq:geom-normal}. Since $\zeta(t/(b-a))=1$, it follows from \eqref{eq:geom-neumann-cutoff} that
\[
\eta(z-t\nu^{\Omega_r}(z))=\eta_0(z).
\]
Thus $\eta$ is constant along these normal segments, and hence
\[
\partial_{\nu^{\Omega_r}}\eta(z)
=-\left.\frac{\mathrm d}{\mathrm dt}\eta(z-t\nu^{\Omega_r}(z))\right|_{t=0^+}=0.
\]

Next, we show that $\eta=1$ on $\overline{\Omega_r}\cap B_a(y)$. Fix $x\in\overline{\Omega_r}\cap B_a(y)$. By \eqref{eq:geom-initial-cutoff}, $\eta_0(x)=1$. If $u^{\Omega_r}(x)\ge(b-a)/8$, then $\eta(x)=\eta_0(x)=1$ by \eqref{eq:phi-x}. Otherwise, if $u^{\Omega_r}(x)<(b-a)/8$, we have
\[
|z-y|\le |z-x|+|x-y|
<a+\frac{b-a}{8}<a+\frac{3(b-a)}{8}.
\]
Hence $\eta_0(z)=1$ by \eqref{eq:geom-initial-cutoff}. Substituting $\eta_0(z)=\eta_0(x)=1$ into \eqref{eq:geom-neumann-cutoff} yields $\eta(x)=1$.

Then, we show that the modification near the boundary preserves the required support condition $\operatorname{supp}_{\overline{\Omega_r}}\eta\subset\overline{\Omega_r}\cap B_b(y)$. Take $x\in\overline{\Omega_r}$ with $|x-y|>a+3(b-a)/4$. By \eqref{eq:geom-initial-cutoff}, we have $\eta_0(x)=0$. If $u^{\Omega_r}(x)\ge(b-a)/8$, then $\eta(x)=\eta_0(x)=0$. Otherwise, if $u^{\Omega_r}(x)<(b-a)/8$, we obtain
\[
|z-y|\ge |x-y|-|x-z|
>a+\frac{3(b-a)}4-\frac{b-a}{8}
=a+\frac{5(b-a)}8.
\]
Thus $\eta_0(z)=0$ by \eqref{eq:geom-initial-cutoff}, which implies $\eta(x)=0$ by \eqref{eq:geom-neumann-cutoff}. Since $a+3(b-a)/4<b$, it follows that
\[
\operatorname{supp}_{\overline{\Omega_r}}\eta
\subset\overline{\Omega_r}\cap\overline B_{a+3(b-a)/4}(y)
\subset\overline{\Omega_r}\cap B_b(y).
\]

Finally, we derive the uniform bounds for the first and second derivatives of $\eta$. Since $\eta=\eta_0$ whenever $u^{\Omega_r}\ge(b-a)/8$, it suffices to estimate the derivatives in the tubular neighborhood. By the chain rule, \eqref{eq:geom-initial-cutoff}, and \eqref{eq:geom-collar-derivatives}, we have
\[
|\nabla(\eta_0\circ\pi^{\Omega_r})|
+\left|\nabla\!\left(\zeta\!\left(\frac{u^{\Omega_r}}{b-a}\right)\right)\right|
\le\frac{C}{b-a}.
\]
Similarly, for the second derivatives, we obtain
\[
\begin{aligned}
|\nabla^2(\eta_0\circ\pi^{\Omega_r})|
&\le C\|\nabla^2\eta_0\|_\infty|\nabla\pi^{\Omega_r}|^2
+C\|\nabla\eta_0\|_\infty|\nabla^2\pi^{\Omega_r}|\\
&\le\frac{C}{(b-a)^2}+\frac{Cr}{b-a},\\
\left|\nabla^2\!\left(\zeta\!\left(\frac{u^{\Omega_r}}{b-a}\right)\right)\right|
&\le\frac{\|\zeta''\|_\infty}{(b-a)^2}|\nabla u^{\Omega_r}|^2
+\frac{\|\zeta'\|_\infty}{b-a}|\nabla^2u^{\Omega_r}|\\
&\le\frac{C}{(b-a)^2}+\frac{Cr}{b-a}.
\end{aligned}
\]
Since $r\le1$ and $b-a\le2$, both right-hand sides are bounded by $C(b-a)^{-2}$. Combining these estimates with \eqref{eq:geom-initial-cutoff} and applying the product rule to \eqref{eq:geom-neumann-cutoff}, we conclude that
\[
\|\nabla^j\eta\|_{L^\infty(\Omega_r)}
\le C(b-a)^{-j},\qquad j=1,2,
\]
where $C$ is independent of $a$, $b$, $r$, and $y$. This completes the construction of the Neumann cutoff.

\smallskip
\noindent\textit{Step 3. Local and global trace estimates.}
Choose $\chi\in C^\infty([0,\infty))$ with $0\le\chi\le1$, $\chi=1$ near $0$, and $\chi=0$ on $[2,\infty)$. For $x\in\overline{\Omega_r}$, define
\[
X(x)=
\begin{cases}
-\chi\!\left(u^{\Omega_r}(x)/\rho\right)\nabla u^{\Omega_r}(x),
&0\le u^{\Omega_r}(x)<4,\\
0,&u^{\Omega_r}(x)\ge4.
\end{cases}
\]
Since $0<\rho\le1$, the first formula gives $X(x)=0$ whenever $2\rho\le u^{\Omega_r}(x)<4$. As $2\rho\le2<4$, $X$ vanishes in a neighborhood of $\{u^{\Omega_r}=4\}$ and is therefore smooth on $\overline{\Omega_r}$.
Since $\nabla u^{\Omega_r}=-\nu^{\Omega_r}$ on $\partial\Omega_r$ by \eqref{eq:nabla-u^Omega}, \eqref{eq:geom-collar-derivatives} gives
\begin{equation}\label{eq:geom-trace-field}
X\cdot\nu^{\Omega_r}=1\quad\text{on }\partial\Omega_r,\qquad
|X|\le1,\qquad |\operatorname{div}X|\le C\rho^{-1}.
\end{equation}
Take $\xi\in C_c^\infty(B_{2\rho}(y))$ with $0\le\xi\le1$, $\xi=1$ on $B_\rho(y)$, and $|\nabla\xi|\le C/\rho$. For smooth real-valued $f$, the divergence theorem and \eqref{eq:geom-trace-field} gives
\[
\begin{aligned}
\int_{\partial\Omega_r\cap B_\rho(y)}|f|^2
&\le\int_{\partial\Omega_r}\xi^2f^2\\
&=\int_{\Omega_r}f^2\operatorname{div}(\xi^2X)
+2\int_{\Omega_r}\xi^2 fX\cdot\nabla f\\
&\le\frac C\rho\int_{B_{2\rho}^{\Omega_r}(y)}|f|^2
+2\|f\|_{L^2(B_{2\rho}^{\Omega_r}(y))}
\|\nabla f\|_{L^2(B_{2\rho}^{\Omega_r}(y))}.
\end{aligned}
\]
This proves \eqref{eq:trace}. Taking $\rho=1$ in the definition of $X$ and applying the divergence theorem to $f^2X$ on $\Omega_r$, we obtain
\[
\begin{aligned}
\int_{\partial\Omega_r}|f|^2
&\le C\|f\|_{L^2(\Omega_r)}^2
+2\|f\|_{L^2(\Omega_r)}
\|\nabla f\|_{L^2(\Omega_r)}\\
&\le\epsilon\|\nabla f\|_{L^2(\Omega_r)}^2
+(C+\epsilon^{-1})\|f\|_{L^2(\Omega_r)}^2.
\end{aligned}
\]
This proves \eqref{eq:trace-global}. By density and the continuity of the trace operator, both trace estimates hold for every $f\in H^1(\Omega_r)$. Fixing $r=r_g$ and scaling \eqref{eq:trace-global} back to the original domain $\Omega$, we also obtain
\begin{equation}\label{eq:trace-original}
\int_{\partial\Omega}|f|^2
\le\epsilon\|\nabla f\|_{L^2(\Omega)}^2
+C_{\epsilon,\Omega}\|f\|_{L^2(\Omega)}^2,
\qquad f\in H^1(\Omega).
\end{equation}

\smallskip
\noindent\textit{Step 4. Local parabolic Sobolev estimate.}
For $-1<u^{\Omega_r}(x)<0$, we define the reflection of $x$ across $\partial\Omega_r$ by $x^*:=2\pi^{\Omega_r}(x)-x$. By \eqref{eq:geom-normal}, we have
\[
x=z-t\nu^{\Omega_r}(z),\qquad
x^*=2z-x=z+t\nu^{\Omega_r}(z)=\Phi(z,-t).
\]
Since $0<-t<1$, we have $x^*\in\Omega_r$. Thus the reflection sends the normal coordinates $(z,t)$ to $(z,-t)$, with
\[
\pi^{\Omega_r}(x^*)=\pi^{\Omega_r}(x),\qquad
u^{\Omega_r}(x^*)=-u^{\Omega_r}(x).
\]
By the change of variables formula,
\[
\mathrm dx=J_r(z,t)\,\mathrm dS_z\mathrm dt,\qquad
\mathrm dx^*=J_r(z,-t)\,\mathrm dS_z\mathrm dt
=\left|\det\frac{\partial x^*}{\partial x}\right|\mathrm dx.
\]
Since $|t|<1<4$, it follows from \eqref{eq:geom-jacobian} that
\begin{align}\label{ineq:det-J}
\frac14\le
\left|\det\frac{\partial x^*}{\partial x}\right|
=\frac{J_r(z,-t)}{J_r(z,t)}
\le4.
\end{align}
Moreover, differentiating the definition of $x^*$ and using \eqref{eq:geom-collar-derivatives}, we obtain
\[
|\nabla x^*|
=|2\nabla\pi^{\Omega_r}(x)-I_d|
\le2|\nabla\pi^{\Omega_r}(x)|+|I_d|
\le C.
\]

Choose $\theta\in C_c^\infty([0,1))$ equal to one near zero. For $g\in H^1(\Omega_r)$, define
\[
Eg(x):=
\begin{cases}
g(x),&x\in\Omega_r,\\
\theta(-u^{\Omega_r}(x))g(x^*),&-1<u^{\Omega_r}(x)<0,\\
0,&\text{elsewhere}.
\end{cases}
\]
The interior and exterior traces agree on $\partial\Omega_r$. By the change of variables from $x$ to $x^*$ in the exterior collar, the Jacobian bounds in \eqref{ineq:det-J}, and the chain rule with $|\nabla x^*|\le C$ and $|\nabla u^{\Omega_r}|=1$, we obtain
\begin{equation}\label{eq:geom-extension}
\|Eg\|_{L^2(\mathbb R^d)}\le C\|g\|_{L^2(\Omega_r)},\qquad
\|\nabla Eg\|_{L^2(\mathbb R^d)}
\le C\bigl(\|\nabla g\|_{L^2(\Omega_r)}+\|g\|_{L^2(\Omega_r)}\bigr).
\end{equation}
Let $\xi\in C_c^\infty(B_{2\rho}(y))$ satisfy $0\le\xi\le1$, $\xi=1$ on $B_\rho(y)$, and $|\nabla\xi|\le C/\rho$. For almost every $t$, extend $\xi f(t)$ by zero from $B_{2\rho}^{\Omega_r}(y)$ to $\Omega_r$. Since $\xi$ is compactly supported in $B_{2\rho}(y)$, this extension belongs to $H^1(\Omega_r)$. Applying the standard Gagliardo--Nirenberg inequality on $\mathbb R^d$ (see \cite[\S5.6]{Evans}),
\[
\|h\|_{L^{2q_d}(\mathbb R^d)}^{2q_d}
\le C_d\|h\|_{L^2(\mathbb R^d)}^{4/d}
\|\nabla h\|_{L^2(\mathbb R^d)}^2,
\qquad q_d=1+\frac2d,
\]
to $h=E(\xi f(t))$ and using \eqref{eq:geom-extension}, we obtain

\[
\begin{aligned}
\int_{B_\rho^{\Omega_r}(y)}|f(t)|^{2q_d}
&\le C_d\|E(\xi f(t))\|_{L^2(\mathbb R^d)}^{4/d}
\|\nabla E(\xi f(t))\|_{L^2(\mathbb R^d)}^2\\
&\le C\|\xi f(t)\|_{L^2(\Omega_r)}^{4/d}
\left(\|\nabla(\xi f(t))\|_{L^2(\Omega_r)}^2
+\|\xi f(t)\|_{L^2(\Omega_r)}^2\right)\\
&\le C\left(\int_{B_{2\rho}^{\Omega_r}(y)}|f(t)|^2\right)^{2/d}
\int_{B_{2\rho}^{\Omega_r}(y)}
\left(\xi^2|\nabla f(t)|^2+(|\nabla\xi|^2+\xi^2)|f(t)|^2\right)\\
&\le C\left(\int_{B_{2\rho}^{\Omega_r}(y)}|f(t)|^2\right)^{2/d}
\int_{B_{2\rho}^{\Omega_r}(y)}
\bigl(|\nabla f(t)|^2+\rho^{-2}|f(t)|^2\bigr).
\end{aligned}
\]
Integrating over $(s-\rho^2,s)$ and taking the essential supremum of the spatial $L^2$ norm over $(s-4\rho^2,s)$, we obtain \eqref{eq:sob}.
\end{proof}

\subsection{Heat-kernel estimates}\label{app:neumann-kernel}
\begin{proof}[Proof of Lemma~\ref{lem:neumann-kernel}]
Throughout the proof, $C,c>0$ may change from line to line and depend only on $d$ and $\Omega$, unless a dependence on $\sigma$ is indicated. We use the standard positive-time regularity of the Neumann heat kernel on a smooth bounded domain, in particular the continuity of $G_\Omega$ and its spatial derivatives up to the boundary.

\smallskip
\noindent\textit{Step 1. Symmetry, positivity and conservation.}
Write $P_t=e^{t\Delta_N}$. By \cite[Theorem~1.1(1)]{CKO}, $P_t$ is a symmetric Markov semigroup. Consequently, its kernel satisfies
\[
G_\Omega(t,x,y)=G_\Omega(t,y,x)\ge0,\qquad
\int_\Omega G_\Omega(t,x,z)\dd z=1.
\]
These identities initially hold for interior points and extend to $\overline\Omega$ by continuity. Moreover, the operator identity
\[
P_t=P_\tau P_{t-\tau},
\qquad 0<\tau<t,
\]
together with the integral representation of $P_t$, gives
\eqref{eq:kernel-semigroup} for interior points.
Since $\Omega$ is smooth and bounded, the kernels at the two
positive times $\tau$ and $t-\tau$ are continuous on
$\overline{\Omega}\times\overline{\Omega}$.
Thus the identity extends to $x,y\in\overline{\Omega}$ by
dominated convergence (see also \cite[Section~3]{CK}).

\smallskip
\noindent\textit{Step 2. Gaussian upper and lower bounds.}
By \cite[Corollary~1.2]{CKO}, the Neumann heat kernel satisfies
\[
G_\Omega(t,x,y)
\le \frac{C\exp(-|x-y|^2/(8t))}
{\bigl(|\Omega\cap B_{\sqrt t}(x)|\,|\Omega\cap B_{\sqrt t}(y)|\bigr)^{1/2}}.
\]
We first derive a uniform volume lower bound on $\Omega$. Fix $x_*\in\overline\Omega$ and set $r=r_g$. For
$x\in\overline\Omega$, let $y=(x-x_*)/r_g$. By
\eqref{eq:volume bound}, for $0<\rho\le r_g$, we have
\[
\begin{aligned}
|\Omega\cap B_\rho(x)|
&=r_g^d|B_{\rho/r_g}^{\Omega_{r_g}}(y)|\ge c_\Omega r_g^d
\left(\frac{\rho}{r_g}\right)^d
=c_\Omega\rho^d.
\end{aligned}
\]
For $r_g<\rho\le1$, monotonicity gives
\[
|\Omega\cap B_\rho(x)|
\ge|\Omega\cap B_{r_g}(x)|
\ge c_\Omega r_g^d
\ge c_\Omega r_g^d\rho^d.
\]
Thus, after adjusting the constant, it follows that
\[
|\Omega\cap B_\rho(x)|
\ge c_\Omega\rho^d,\qquad
x\in\overline\Omega,\quad 0<\rho\le1.
\]
Consequently,
\[
G_\Omega(t,x,y)
\le Ct^{-d/2}\exp\left(-\frac{|x-y|^2}{Ct}\right),
\qquad 0<t\le1.
\]
Moreover, by \cite[Proposition~2.3]{MS}, we have
\[
|\nabla_xG_\Omega(t,x,y)|
\le Ct^{-(d+1)/2}
\exp\left(-\frac{c|x-y|^2}{t}\right),
\qquad t>0,\quad x,y\in\Omega.
\]
By the positive-time boundary regularity of the Neumann heat kernel (see \cite{LSU}), this estimate extends to $x,y\in\overline\Omega$ by continuity. Combining the two estimates yields \eqref{eq:kernel}.

For the lower bound, since $\Omega$ is a bounded connected smooth domain, it is quasiconvex and hence satisfies the chain condition in \cite{CK}. Applying \cite[Corollary~3.1, (3.26)]{CK} with $L=\Delta-\partial_t$ and $T=1$, we obtain
\[
G_\Omega(t,x,y)\ge ct^{-d/2}
\exp\left(-\frac{C|x-y|^2}{t}\right),
\qquad 0<t\le1,\quad x,y\in\overline\Omega.
\]
Thus, whenever $|x-y|\le r\le r_g$ and $\sigma r^2\le t\le r^2$, we have
\[
\begin{aligned}
G_\Omega(t,x,y)
&\ge ct^{-d/2}\exp\left(-\frac{Cr^2}{t}\right)\ge ce^{-C/\sigma}t^{-d/2}
\ge c_{\sigma,\Omega}r^{-d}.
\end{aligned}
\]
This proves \eqref{eq:lower}.

\smallskip
\noindent\textit{Step 3. Scaling.}
Given $f\in C(\overline{\Omega_r})$, let $v$ solve the Neumann heat equation on $\Omega$ with $v(0,X)=f((X-x_*)/r)$, and set $w(t,y)=v(r^2t,x_*+ry)$. The time derivative and the Laplacian both acquire the factor $r^2$, and $\partial_{\nu^{\Omega_r}}w(t,y)=r\,\partial_{\nu^\Omega}v(r^2t,x_*+ry)=0$. Thus $w$ solves the Neumann heat equation on $\Omega_r$ with initial value $f$. Changing variables $X=x_*+rz$ in the representation for $v$ gives
\[
\begin{aligned}
\int_{\Omega_r}G_{\Omega_r}(t,y,z)f(z)\dd z
&=w(t,y)\\
&=\int_\Omega G_\Omega(r^2t,x_*+ry,X)
f\left(\frac{X-x_*}{r}\right)\dd X\\
&=\int_{\Omega_r}r^dG_\Omega(r^2t,x_*+ry,x_*+rz)f(z)\dd z.
\end{aligned}
\]
Since this holds for every $f$ and both kernels are continuous up to the boundary, we obtain \eqref{eq:kernel-scaling}.
\end{proof}

\subsection{Parabolic estimates}\label{app:neumann-parabolic}
\begin{proof}[Proof of Lemma~\ref{lem:neumann-parabolic}]
\smallskip
\noindent\textit{Step 1. Maximal regularity on the fixed domain.}
For \eqref{eq:MR}, set $L=r^2(t_1-t_0)\le1$ and define
\[
v(\tau,x)
:=w\left(t_0+\frac{\tau}{r^2},
\frac{x-x_*}{r}\right),\qquad
F(\tau,x)
:=r^{-2}f\left(t_0+\frac{\tau}{r^2},
\frac{x-x_*}{r}\right).
\]
Then $v$ satisfies
\[
\begin{cases}
\partial_\tau v-\Delta_xv=F
&\text{in }(0,L)\times\Omega,\\
\partial_{\nu^\Omega}v=0
&\text{on }(0,L)\times\partial\Omega,\\
v(0,\cdot)=0&\text{in }\Omega.
\end{cases}
\]
where $\partial_\tau v=r^{-2}\partial_t w$, $\nabla_xv=r^{-1}\nabla_yw$, and $\Delta_xv=r^{-2}\Delta_yw$. Moreover, the positive homothety $x=x_*+ry$ preserves the outward unit normal: $\nu^\Omega(x)=\nu^{\Omega_r}(y)$ at corresponding boundary points. Thus the Neumann boundary condition is also preserved.

Extend $F$ by zero to $(L,1)$, and denote the resulting function by $\widetilde F$. By the classical Neumann parabolic maximal regularity theorem on the fixed smooth domain $\Omega$ (see \cite{LSU,Lunardi}), the problem on $(0,1)\times\Omega$ with forcing $\widetilde F$ and zero initial data has a unique solution $V\in W^{2,1}_u((0,1)\times\Omega)$ satisfying
\[
\|\partial_\tau V\|_{L^u((0,1)\times\Omega)}
+\|\nabla_x^2V\|_{L^u((0,1)\times\Omega)}
\le C_{u,\Omega}
\|\widetilde F\|_{L^u((0,1)\times\Omega)}.
\]
By uniqueness, $V=v$ on $(0,L)\times\Omega$. Since $d\tau\,dx=r^{d+2}\,dt\,dy$, we have
\[
\begin{aligned}
\|\partial_\tau v\|_{L^u((0,L)\times\Omega)}
&=r^{\frac{d+2}{u}-2}
\|\partial_t w\|_{L^u(I\times\Omega_r)},\\
\|\nabla_x^2v\|_{L^u((0,L)\times\Omega)}
&=r^{\frac{d+2}{u}-2}
\|\nabla_y^2w\|_{L^u(I\times\Omega_r)},\\
\|F\|_{L^u((0,L)\times\Omega)}
&=r^{\frac{d+2}{u}-2}
\|f\|_{L^u(I\times\Omega_r)}.
\end{aligned}
\]
Thus the common scaling factor cancels, yielding \eqref{eq:MR}.

\smallskip
\noindent\textit{Step 2. Uniform boundary charts.}
We next prove \eqref{eq:caloric-gradient}. Fix $p=d+3$. We first establish the uniform local estimate
\begin{equation}\label{eq:uniform-local-W21p}
\|a\|_{W^{2,1}_p(Q_{5/8}^{\Omega_r}(s,y))}
\le C_\Omega
\|a\|_{L^p(Q_{3/4}^{\Omega_r}(s,y))}.
\end{equation}
If $\operatorname{dist}(y,\partial\Omega_r)\ge3/4$, this follows directly from the standard interior $W^{2,1}_p$ estimate. We therefore consider the case $\operatorname{dist}(y,\partial\Omega_r)<3/4$.

By the smoothness and compactness of $\partial\Omega$, there exist $\rho_0>0$ and $M>0$, independent of $P\in\partial\Omega$, such that, after a translation and a rotation sending $P$ to the origin and its tangent plane to $\{z_d=0\}$, the boundary is locally represented by
\[
z_d=\varphi_P(z'),\qquad z'\in B'_{\rho_0}
\subset\mathbb R^{d-1},
\]
with
\[
\varphi_P(0)=0,\qquad
\nabla\varphi_P(0)=0,\qquad
\|D^2\varphi_P\|_{L^\infty(B'_{\rho_0})}\le M.
\]
If $\operatorname{dist}(y,\partial\Omega_r)<3/4$, choose a nearest boundary point $y_b\in\partial\Omega_r$ and set $P=x_*+ry_b$. In the corresponding orthogonal coordinates centered at $y_b$, the boundary of $\Omega_r$ is represented by
\[
z_d=\varphi_{P,r}(z'),\qquad
\varphi_{P,r}(z')=r^{-1}\varphi_P(rz').
\]
Taking $r_g$ smaller if necessary, these graphs are defined on a fixed neighborhood containing $B'_2$. Moreover,
\[
D\varphi_{P,r}(z')=D\varphi_P(rz'),\qquad
D^2\varphi_{P,r}(z')=rD^2\varphi_P(rz'),
\]
and hence, using $\nabla\varphi_P(0)=0$, we have
\[
\begin{aligned}
|\varphi_{P,r}(z')|\le Cr|z'|^2,~|D\varphi_{P,r}(z')|\le Cr|z'|,~
|D^2\varphi_{P,r}(z')|\le Cr.
\end{aligned}
\]
Consequently, $\|\varphi_{P,r}\|_{C^2(B'_2)}\le C_\Omega$, uniformly in $r$, $x_*$, and $P$. Since $B_{3/4}(y)\subset B_{3/2}(y_b)$, these uniform boundary charts cover the spatial region under consideration.

\smallskip
\noindent\textit{Step 3. Flattening the boundary and verifying uniform parabolicity.}
Let $\{e_1(P),\ldots,e_{d-1}(P)\}$ be an orthonormal basis of $T_P\partial\Omega$, and let $\nu_{\mathrm{in}}(P)$ denote the inward unit normal at $P$. Set
\[
O_P:=
\bigl(e_1(P),\ldots,e_{d-1}(P),\nu_{\mathrm{in}}(P)\bigr)
\in O(d),\qquad O_P^TO_P=I_d.
\]
Thus $z=O_P^T(y-y_b)$ and the boundary is represented by $z_d=\varphi_{P,r}(z')$, with $\Omega_r$ locally above this graph. Write $\varphi=\varphi_{P,r}$ and introduce the flattening map
\[
\Psi_{P,r}(z',z_d)
=(z',z_d+\varphi(z')).
\]
Combining it with the orthogonal coordinates in Step 2, define
\[
\Phi_{P,r}(z)
:=y_b+O_P\Psi_{P,r}(z),\qquad
A(t,z):=a(t,\Phi_{P,r}(z)).
\]
Thus $\Phi_{P,r}$ maps a flat half-neighborhood $\{z_d>0\}$ into $\Omega_r$, and the curved boundary is transformed into $\{z_d=0\}$. Since $O_P$ is orthogonal, the Laplacian is unchanged by the rotation. The chain rule gives
\[
\begin{aligned}
\Delta_y a\circ\Phi_{P,r}
={}&\Delta_{z'}A
-2\nabla\varphi\cdot\nabla_{z'}A_{z_d}
+(1+|\nabla\varphi|^2)A_{z_dz_d}
-(\Delta_{z'}\varphi)A_{z_d}.
\end{aligned}
\]
Consequently, $A$ satisfies
\[
A_t-\sum_{i,j=1}^d m_r^{ij}(z')A_{z_iz_j}
+(\Delta_{z'}\varphi)A_{z_d}=0,
\]
where
\[
M_r=(m_r^{ij})
=
\begin{pmatrix}
I_{d-1}&-\nabla\varphi\\
-(\nabla\varphi)^T&1+|\nabla\varphi|^2
\end{pmatrix}.
\]
For $\xi=(\xi',\xi_d)\in\mathbb R^d$, we have
\[
\begin{aligned}
\xi^TM_r(z')\xi
&=|\xi'|^2-2\xi_d\nabla\varphi\cdot\xi'
 +(1+|\nabla\varphi|^2)\xi_d^2\\
&=|\xi'-\xi_d\nabla\varphi|^2+\xi_d^2.
\end{aligned}
\]
Since $\|\varphi\|_{C^2(B'_2)}\le C_\Omega$, there exist $0<\lambda_\Omega\le\Lambda_\Omega<\infty$ such that
\[
\lambda_\Omega|\xi|^2
\le\xi^TM_r(z')\xi
\le\Lambda_\Omega|\xi|^2.
\]
Moreover, $\|M_r\|_{W^{1,\infty}}+\|\Delta_{z'}\varphi\|_{L^\infty}\le C_\Omega$. Thus the transformed equation is uniformly parabolic with uniformly controlled coefficients.

The homogeneous Neumann condition transforms into
\[
(1+|\nabla\varphi|^2)A_{z_d}
-\nabla\varphi\cdot\nabla_{z'}A=0
\qquad\text{on }\{z_d=0\}.
\]
Writing
\[
\beta_r=(-\nabla\varphi,1+|\nabla\varphi|^2),
\]
we have
\[
\|\beta_r\|_{W^{1,\infty}}\le C_\Omega,\qquad
\beta_r\cdot e_d=1+|\nabla\varphi|^2\ge1.
\]
Hence the transformed boundary condition has uniformly controlled coefficients and satisfies the uniform obliqueness condition. Therefore, the transformed equation and boundary condition meet the assumptions of the standard local parabolic $W^{2,1}_p$ theory.

\smallskip
\noindent\textit{Step 4. Uniform local $W^{2,1}_p$ estimate.}
The inverse images of $Q_{5/8}^{\Omega_r}(s,y)$ and
$Q_{3/4}^{\Omega_r}(s,y)$ under the flattening map need not be standard
half-cylinders. We therefore use local estimates on a covering.
The fixed spatial and temporal gaps between these cylinders, together
with the uniform bounds for $\Phi_{P,r}$ and its inverse, permit a
covering of the smaller cylinder by a uniformly bounded number of
interior cylinders and flattened boundary half-cylinders.
Their enlarged cylinders lie in the larger relative cylinder.
The radii and the number of cylinders can be chosen independently
of $r,x_*,s,y$.

On each boundary chart, the coefficients and the oblique boundary
operator have the uniform bounds established in Step~3. Apply the
local interior and homogeneous oblique boundary estimates
\cite[Chapter~VII, \S\S7--8]{Lieberman}.
Spatial localization can be chosen to preserve the Neumann condition
by Lemma~\ref{lem:geometry}; indeed,
\[
 \partial_{\nu^{\Omega_r}}(\eta a)
 =\eta\,\partial_{\nu^{\Omega_r}}a
  +a\,\partial_{\nu^{\Omega_r}}\eta=0.
\]
The local estimates are applied away from the artificial lateral
and lower faces, so no boundary data are needed there.
Since $|\det D\Phi_{P,r}|=1$ and the coordinate maps and their inverses
have uniformly bounded derivatives through order two, changing
coordinates and summing the local estimates yields
\[
 \|a\|_{W^{2,1}_p(Q_{5/8}^{\Omega_r}(s,y))}
 \le C_\Omega
 \|a\|_{L^p(Q_{3/4}^{\Omega_r}(s,y))}.
\]
This proves \eqref{eq:uniform-local-W21p} with a constant independent
of $r,x_*,s,y$.

\smallskip
\noindent\textit{Step 5. Parabolic Sobolev embedding.}
Since $p=d+3>d+2$, the local parabolic Sobolev embedding (see \cite{LSU}) gives
\[
\|\nabla a\|_{L^\infty(Q_{1/2}^{\Omega_r}(s,y))}
\le C_\Omega
\|a\|_{W^{2,1}_p(Q_{5/8}^{\Omega_r}(s,y))}.
\]
Combining this with \eqref{eq:uniform-local-W21p} and
\[
\begin{aligned}
\|a\|_{L^p(Q_{3/4}^{\Omega_r}(s,y))}
&\le |Q_{3/4}^{\Omega_r}(s,y)|^{1/p}
\|a\|_{L^\infty(Q_{3/4}^{\Omega_r}(s,y))},\\
|Q_{3/4}^{\Omega_r}(s,y)|
&=\left(\frac34\right)^2
|B_{3/4}(y)\cap\Omega_r|
\le\left(\frac34\right)^2|B_{3/4}|,
\end{aligned}
\]
we conclude that
\[
\|\nabla a\|_{L^\infty(Q_{1/2}^{\Omega_r}(s,y))}
\le C_\Omega
\|a\|_{L^\infty(Q_{3/4}^{\Omega_r}(s,y))}.
\]
This proves \eqref{eq:caloric-gradient}.
\end{proof}

\section*{Declarations}
\begin{itemize}
		\item \textbf{Acknowledgments} The authors would like to thank Professor Zhifei Zhang for some helpful communications. 
		W. Wang was supported by National Key R\&D Program of China (No.2023YFA1009200), NSFC under grant 12471219 and Natural Science
Foundation of Liaoning Province (No.2026-MS-001). 
		\item \textbf{Conflict of interest} The authors declare that they have no conflict of interest.
		\item \textbf{Data Availability} Data sharing is not applicable to this article as no datasets were generated or analyzed during the current study.
        \item \textbf{Use of artificial intelligence} During the preparation of this work, the authors used ChatGPT (OpenAI) in order to assist with language editing, manuscript organization, and checking mathematical arguments. After using this tool, the authors reviewed and edited the content as needed and take full responsibility for the content of this manuscript.
\end{itemize}

\end{document}